\documentclass[12pt]{amsart}

\usepackage[utf8]{inputenc}
\usepackage{lmodern}
\usepackage{float}
\usepackage[margin=1.1in]{geometry}
\usepackage{enumitem}
\usepackage{amscd,amsmath,amsthm,amssymb,mathrsfs}
\usepackage{verbatim}
\usepackage[all]{xy}
\usepackage{xcolor}
\usepackage[hypertexnames=false]{hyperref}
\usepackage{booktabs}
\usepackage{graphicx}
\usepackage{tikz}
\usepackage{tikz-cd}
\usetikzlibrary{patterns,calc}
\usepackage{thmtools}
\usepackage{changepage}
\usepackage{adjustbox}  
\usepackage[capitalize]{cleveref}

\newtheorem{theorem}{Theorem}[section]
\newtheorem*{theorem*}{Theorem}

\theoremstyle{definition}
\newtheorem{definition}[theorem]{Definition}

\newtheorem{example}[theorem]{Example}
\newtheorem{remark}[theorem]{Remark}
\newtheorem{question}[theorem]{Question}

\theoremstyle{plain}
\newtheorem{lemma}[theorem]{Lemma}
\newtheorem{proposition}[theorem]{Proposition}
\newtheorem{corollary}[theorem]{Corollary}
\newtheorem{conjecture}[theorem]{Conjecture}

\newtheorem{innercustomthm}{Theorem}
\newenvironment{customthm}[1]
{\renewcommand\theinnercustomthm{#1}\innercustomthm}
{\endinnercustomthm}

\newtheorem{innercustomcor}{Corollary}
\crefalias{innercustomcor}{corollary}
\newenvironment{customcor}[1]
  {\renewcommand{\theinnercustomcor}{#1}\begin{innercustomcor}}
  {\end{innercustomcor}}
\newcommand{\compactGraphRadius}{1.65}
\newcommand{\largeGraphRadius}{2.325}
\tikzset{
  graph layout/.style={font=\small, line cap=round, line join=round},
  compact graph/.style={graph layout,scale={\compactGraphRadius/#1}},
  large graph/.style={graph layout,scale={\largeGraphRadius/#1}},
  diskedge/.style={draw=black,line width=.4pt},
  webedge/.style={draw=black,line width=.65pt,line cap=round},
  doubleedge/.style={draw=black,double=white,double distance=1.6pt,line width=.5pt,line cap=round},
  interior vertex/.style={circle,draw=black,line width=.6pt,minimum size=5.8pt,inner sep=0pt},
  whitev/.style={interior vertex,fill=white},
  blackv/.style={interior vertex,fill=black},
  boundary/.style={circle,fill=black,minimum size=3.4pt,inner sep=0pt},
  open boundary/.style={boundary,draw=black,fill=white,line width=.6pt},
  graph label/.style={font=\small,inner sep=1.5pt},
  every edge/.style={draw,thick},
  mult/.style={fill=white,inner sep=1pt,font=\scriptsize}
}

\DeclareMathOperator{\Gr}{Gr}
\DeclareMathOperator{\codim}{codim}

\DeclareMathOperator{\sign}{sign}

\DeclareMathOperator{\rowspan}{rowspan}

\DeclareMathOperator{\im}{im}

\DeclareMathOperator{\Supp}{Supp}
\DeclareMathOperator{\mult}{mult}
\DeclareMathOperator{\inv}{inv}
\DeclareMathOperator{\ev}{ev}
\DeclareMathOperator{\VRC}{VRC}
\DeclareMathOperator{\GL}{GL}
\DeclareMathOperator{\Mat}{Mat}
\DeclareMathOperator{\id}{id}
\DeclareMathOperator{\Disc}{Disc}
\DeclareMathOperator{\SL}{SL}
\DeclareMathOperator{\Tr}{Tr}

\newcommand{\mJ}{\mathcal{J}}

\newcommand{\mD}{\mathcal{D}}
\newcommand{\mM}{\mathcal{M}}
\newcommand{\mP}{\mathcal{P}}

\newcommand{\mC}{\mathcal{C}}

\newcommand{\mL}{\mathcal{L}}
\newcommand{\ZZ}{\mathbb{Z}}
\newcommand{\RR}{\mathbb{R}}
\newcommand{\CC}{\mathbb{C}}
\newcommand{\PP}{\mathbb{P}}
\newcommand{\TT}{\mathbb{T}}
\newcommand{\Fl}{\mathscr{F}\!\ell}
\def\bW{{\mathbf{W}}}
\def\z{{\mathbf{z}}}
\def\a{{\mathbf{a}}}
\def\b{{\mathbf{b}}}
\def\x{{\mathbf{x}}}
\def\r{{\mathbf{r}}}
\def\v{{\mathbf{v}}} 
\def\tr{{\rm tr}}
\def\sp{{\rm span}}

\newcommand{\ch}{{\rm ch}}

\def\tF{{\tilde F}}

\def\tW{{\widetilde W}}
\def\tGamma{{\widetilde \Gamma}}

\title[Spectral discriminants and webs]{Spectral discriminants and webs}

\author{Thomas Lam}
\address{Department of Mathematics, University of Michigan, 530 Church Street, Ann Arbor, MI 48109-1043, USA}
\email{tfylam@umich.edu}

\author{Jian-Rong Li}
\address{Faculty of Mathematics, University of Seville, Calle Tarfia s/n, 41012 Seville, Spain}
\email{lijr07@gmail.com}

\author{Francesca Zaffalon}
\address{Faculty of Mathematics, University of Vienna, Oskar-Morgenstern-Platz~1, 1090~Vienna, Austria}
\email{francesca.zaffalon@univie.ac.at}

\date{}

\begin{document}
 
\begin{abstract}
We study Chow--Lam forms and Hurwitz--Lam forms of positroid varieties. 
Our results give universal formulae for boundary hypersurfaces of positroid tiles, a problem at the heart of the study of the amplituhedron.

We express our formulae in terms of $\SL(m)$-web invariants, and use the connection between webs and the dual canonical basis to resolve cases of a conjecture of one of us.  
Our main tool is a variant of the graph Laplacian whose kernel encodes vector-relation configurations.
\end{abstract} 



\maketitle

\setcounter{tocdepth}{1}
\tableofcontents

\section{Introduction}\label{sec:introduction}

Let $\Gr(k,n)$ denote the Grassmannian of $k$-planes in $\CC^n$. 
Its positroid stratification admits several combinatorial descriptions \cite{KLS13}, among which are Postnikov's plabic graphs~\cite{Postnikov}.
A reduced plabic graph $G$ parametrizes a cell in the totally nonnegative Grassmannian whose Zariski closure is the positroid variety $\Pi_G$. 
Projections of these cells arise in the study of amplituhedron tiles and their boundaries, as we discuss below.
At the same time, certain plabic graphs admit edge multiplicities that turn them into $\SL(m)$-webs. 
Each such web $W$ defines a tensor invariant $[W]$, called its \emph{web invariant}~\cite{Kup}. 
We connect these two roles of plabic graphs $G$ by expressing equations for the geometry of projected positroid varieties $\Pi_G$ in terms of web invariants $[W]$.

To describe the projections, let $Z\colon \CC^n\to\CC^{k+m}$ be a linear map, inducing a rational map $Z: \Gr(k,n) \dashrightarrow \Gr(k,k+m)$. 
We seek formulae for the projections $Z(\Pi_G)$ that are universal in the sense that the same formula applies as $Z$ varies. 
One of us first studied such formulae in~\cite{Lam16}, motivated by questions from particle physics. 
Here we consider two cases, according to whether the projection of $\Pi_G$ is a hypersurface or is full-dimensional.

The universal formulae in these two cases are examples of the \emph{Chow--Lam forms} and \emph{Hurwitz--Lam forms} introduced by Pratt and Sturmfels~\cite{PS}.
These generalize the classical Chow and Hurwitz forms by recording incidence and tangency with sub-Grassmannians.
For a general $Z$, these forms can be evaluated on the point $X=(Z^{-1}(Y))^\perp\in\Gr(m,n)$ as $Y$ varies in $\Gr(k,k+m)$.
When $\Pi_G$ has dimension $km-1$ and its image is a hypersurface, the Chow--Lam form gives a defining equation for the closure of the image. 
When $\Pi_G$ has dimension $km$ and projects dominantly, the Hurwitz--Lam form gives an equation for the branch locus. 
Both forms lie in the same homogeneous coordinate ring $\CC[\Gr(m,n)]$ as the web invariants $[W]$. 
For trees, the Chow--Lam form is a single web invariant. For the unicyclic graphs of \cref{thm:introcycle}, the discriminant of the web polynomial defines the full Hurwitz--Lam hypersurface.

\subsection{Main results}

An $\SL(m)$-graph $G$ is the underlying planar bipartite graph of an $\SL(m)$-web, with edge multiplicities forgotten, see \cref{sec:slm-graphs}.
An $\SL(m)$-tree is an $\SL(m)$-graph that is a tree.  The following is our first main result.  

\begin{customthm}{\ref{thm:maintree}}\label{thm:introtree}
    Let $\Gamma$ be an $\SL(m)$-tree with $m\ge3$, $d\ge 2$, $n=dm$, and let $W(\Gamma)$ be its unique web.  Then the Chow--Lam form $\mathrm{CL}_{\Pi_\Gamma}$ of $\Pi_\Gamma\subset\Gr(d,n)$ is the web invariant
    $[W(\Gamma)]\in\CC[\Gr(m,n)]$, up to a nonzero scalar.
\end{customthm}

\begin{example}\label{ex:introtree}
Fix $m=3,d=2$ and $n=dm =6$.
Let $\Gamma$ be the $\SL(3)$-tree on the left of~\cref{fig:gr36-degree2-web-intro}.
The associated rank two positroid has three pairs of parallel elements, corresponding to the leaves connected to the same white vertex.
Thus, the corresponding positroid variety $\Pi_\Gamma$ is the vanishing locus of $(\Delta_{12}, \Delta_{34},\Delta_{56})$ in $\Gr(2,6)$ and has dimension $5 = dm-1$.
\begin{figure}[htbp]
\centering
\begin{minipage}[c]{.35\linewidth}\centering
\begin{tikzpicture}[compact graph=2.25]
\draw[diskedge] (0,0) circle (2.25);
\foreach \lab/\ang in {1/120,2/60,3/0,4/-60,5/-120,6/180}{
  \node[boundary,label={[graph label]\ang:$\lab$}]
       (b\lab) at (\ang:2.25) {};
}
\node[whitev] (w12) at (90:1.04) {};
\node[whitev] (w34) at (-30:1.04) {};
\node[whitev] (w56) at (-150:1.04) {};
\node[blackv] (c) at (0,0) {};
\draw[webedge] (b1)--(w12)--(b2);
\draw[webedge] (b3)--(w34)--(b4);
\draw[webedge] (b5)--(w56)--(b6);
\draw[webedge] (w12)--(c);
\draw[webedge] (w34)--(c);
\draw[webedge] (w56)--(c);
\end{tikzpicture}
\end{minipage}\hspace{.04\linewidth}%
\begin{minipage}[c]{.48\linewidth}\centering
\begin{tikzpicture}[x=1cm,y=1cm,font=\small]
  \draw (-1.65,0)--(1.65,0);
  \draw (-1.29,-.99)--(1.29,.99);
  \draw (-1.17,1.13)--(1.17,-1.13);
  \foreach \i/\x/\y/\pos in
    {1/-1.28/0/above,2/1.28/0/below,3/-.98/-.752/below,
     4/.98/.752/above,5/-.91/.879/above,6/.91/-.879/below}{
    \fill (\x,\y) circle (1.3pt) node[\pos] {$v_{\i}$};
  }
  \fill (0,0) circle (1.8pt);
  \node[above] at (0,.04) {$x$};
\end{tikzpicture}
\end{minipage}
\caption{The tree $\Gamma$ and a configuration on its Chow--Lam
hypersurface. The three white vertices give the lines $12$, $34$ and
$56$. The central black vertex gives their common point $x$.}
\label{fig:gr36-degree2-web-intro}
\end{figure}
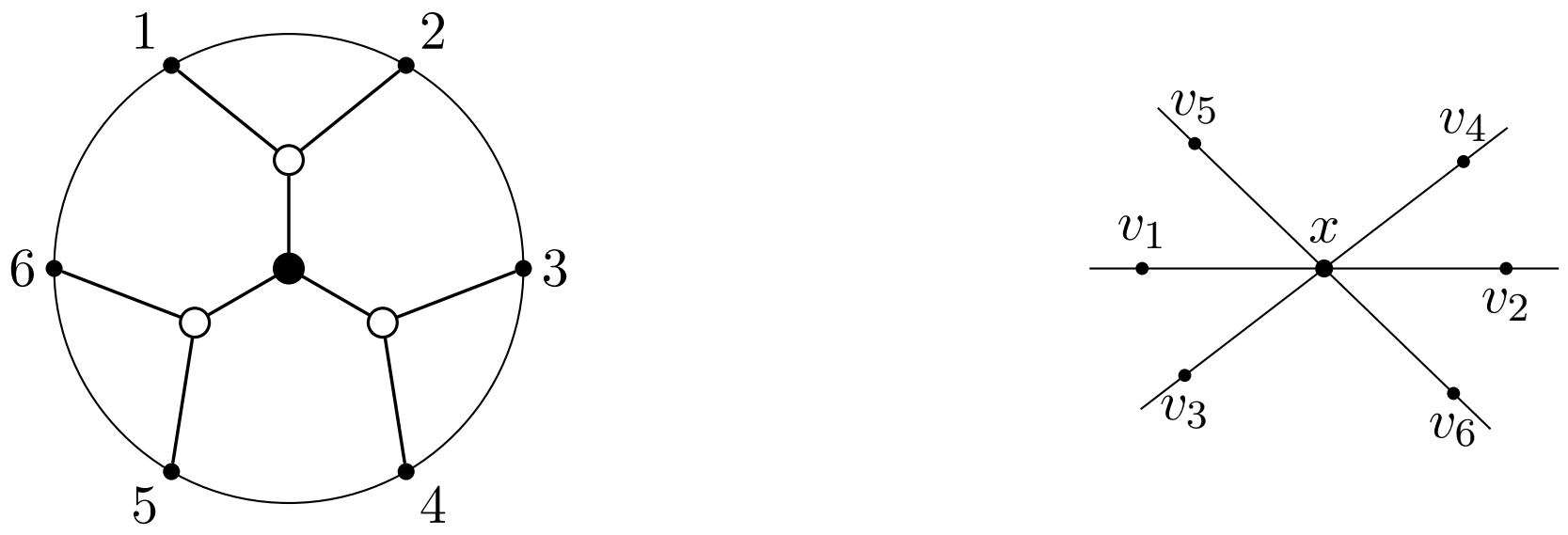

The Chow--Lam hypersurface consists of the three-planes $X\in\Gr(3,6)$ for which $X^\perp$ contains a two-plane $R\in\Pi_\Gamma$.
To see the incidence condition in the picture, choose a row basis for
a general $R\in\Pi_\Gamma$ so that its three column directions are
$(1,0)$, $(0,1)$ and $(-1,-1)$. Write $X$ as the row span of $(v_1\ \cdots\ v_6)$. The condition $R\subseteq X^\perp$ then says that the column scalings $a_i$ of the chosen representative of $R$ satisfy
\[
  a_1v_1+a_2v_2=a_3v_3+a_4v_4=a_5v_5+a_6v_6.
\]
Their common value represents a point $x$ on all three lines.
Conversely, a general configuration of three concurrent lines recovers
such an $R$ by expressing $x$ via the three pairs of spanning vectors.
Two distinct lines $\ell_{12}$ and $\ell_{56}$ already determine $x$.
Putting $\Delta_{ijk}=\det(v_i,v_j,v_k)$, a representative is
$x=\Delta_{125}v_6-\Delta_{126}v_5$. The remaining condition is
$x\in\ell_{34}$, so the Chow--Lam form is the single quadratic
\[
  \det(v_3,v_4,x)
    =\Delta_{125}\Delta_{346}-\Delta_{126}\Delta_{345}
    =[W(\Gamma)].
\]
\end{example}

Now suppose that $G$ is a connected graph with one cycle.  Then $\dim\Pi_G=km$ and, in the setting we are studying, a generic projection of $\Pi_G$ to $\Gr(k,k+m)$ is dominant and generically finite. 
The Hurwitz--Lam form describes the branch equation for this projection.
In this case, a given $\SL(m)$-graph may admit several edge multiplicity assignments that make it an $\SL(m)$-web. 
These are encoded in the lattice points of the corresponding flow
polytope $\mP_G$, which in this case is a lattice interval of length $r$.
Reading the web invariants along the interval gives a polynomial of degree $r$.
The Hurwitz--Lam form and web invariants are related as described by our second main result.

\begin{customthm}{\ref{cor:mainunicyclic}}\label{thm:introcycle}
    Let $G$ be a connected unicyclic $\SL(m)$-graph and let 
    \[
        D_G(z) = \sum_{t = 0}^{r} [W_{\a(t)}] z^t,
    \] 
    where the web invariants $[W_{\a(t)}]$ are as defined in~\eqref{eq:unicyclicDG}.  
    Suppose \eqref{eq:Theta} holds.  
    Then the Hurwitz--Lam form of $\Pi_G$ is, up to a nonzero scalar, equal to the discriminant $\Disc_z D_G(z)$ in $\CC[\Gr(m,n)]$.
\end{customthm}

For instance, \cref{thm:multiplicity-one-cycle} shows that \eqref{eq:Theta} holds when $G$ arises from a web $W(G)$ with a single cycle with perimeter $2h$ all of whose cycle edge multiplicities are equal to one, and either $m \geq 4$ or $h \geq 3$.  In this case, the discriminant of $D_G(z)$ is equal to
\[
    \Delta_G = \Disc_z D_G(z) = [W(G)]^2 - 4[W_{\a(0)}][W_{\a(2)}],
\]
where $W_{\a(0)}$ and $W_{\a(2)}$ are the cut webs at the endpoints of the flow interval. Each is obtained by deleting one of the two alternating matchings of the cycle, and its invariant factors over the resulting components.

\begin{example}
Let $m=4, d=2$ and $n=dm = 8$.
Consider the $\SL(4)$-web $W$ on the left of \cref{fig:intro-four-pairs} and let $G$ be the underlying $\SL(4)$-graph.  
The associated rank two positroid variety has four pairs of parallel elements and the corresponding positroid variety $\Pi_G$ is the vanishing locus of $(\Delta_{12},\Delta_{34},\Delta_{56},\Delta_{78})$ in $\Gr(2,8)$.
We have $\dim\Pi_G=8 = \dim \Gr(2,6)$.

For a general $X\in\Gr(4,8)$, finding the two-planes $R\in\Pi_G$ contained in $U=X^\perp$ amounts to finding the lines in $\PP(U)\cong\PP^3$ that meet four given lines. These four lines are
\[
   \ell_{ij}=\PP\bigl(U\cap\{u_i=u_j=0\}\bigr),
   \qquad ij\in\{12,34,56,78\}.
\]
For a two-plane $R\subseteq U$, the condition $\Delta_{ij}(R)=0$ says that the line $\PP(R)$ meets $\ell_{ij}$.
Our fiber therefore parametrizes the common transversals to $\ell_{12},\ell_{34},\ell_{56},\ell_{78}$.

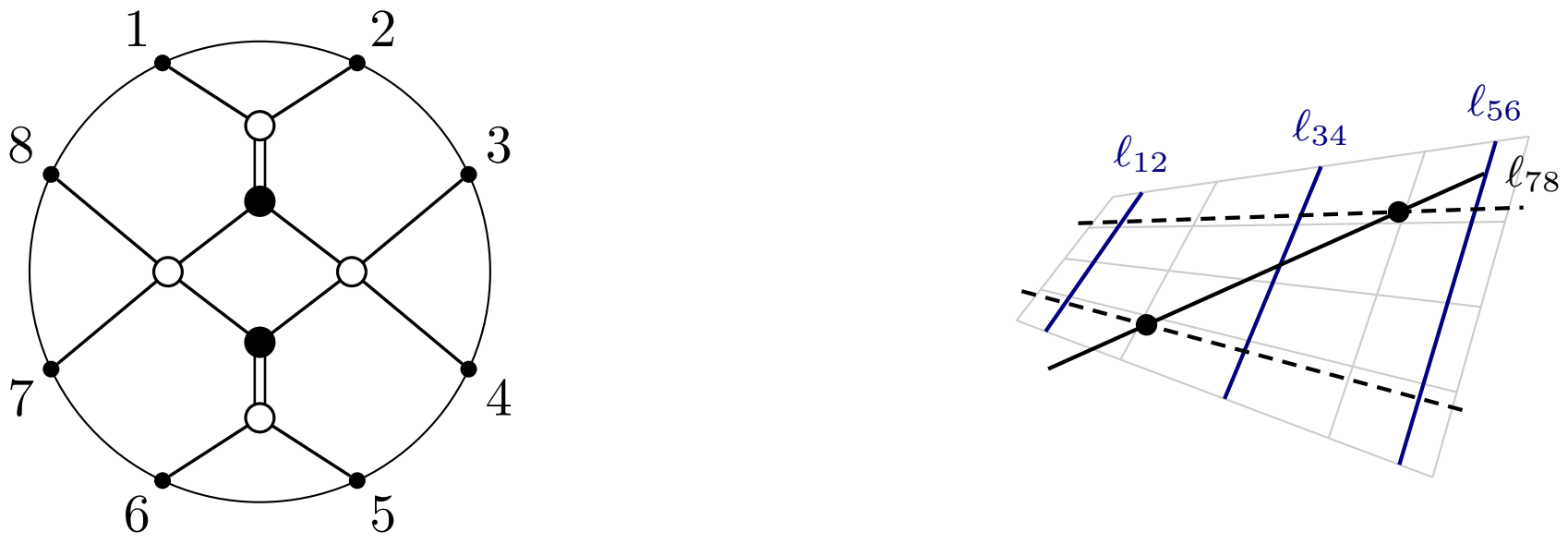
\begin{figure}[htbp]
\centering
\begin{minipage}[c]{.30\linewidth}\centering
\begin{tikzpicture}[compact graph=1.83]
  \draw[diskedge] (0,0) circle (1.83);
  \foreach \i/\a in {1/115,2/65,3/25,4/-25,5/-65,6/-115,7/-155,8/155}{
    \node[boundary,label={[graph label]\a:$\i$}] (v\i) at (\a:1.83) {};
  }
  \coordinate (b) at (0,.56); \coordinate (d) at (0,-.56);
  \coordinate (w) at (.73,0); \coordinate (y) at (-.73,0);
  \coordinate (a) at (0,1.16); \coordinate (c) at (0,-1.16);
  \draw[webedge] (b)--(w)--(d)--(y)--cycle;
  \draw[doubleedge] (b)--(a) (d)--(c);
  \draw[webedge] (v1)--(a)--(v2) (v3)--(w)--(v4)
               (v5)--(c)--(v6) (v7)--(y)--(v8);
  \foreach \n in {b,d}{\node[blackv] at (\n) {};}
  \foreach \n in {a,c,w,y}{\node[whitev] at (\n) {};}
\end{tikzpicture}
\end{minipage}\hspace{.05\linewidth}%
\begin{minipage}[c]{.53\linewidth}\centering
\begin{tikzpicture}[scale=1.08,font=\scriptsize,
  point/.style={circle,inner sep=1.55pt,fill=black},
  declare function={qx(\s,\t)=1.38*\s+.32*\t;
                    qy(\s,\t)=.77*\t+.36*\s*\t-.16*\s;}]
  \foreach \s in {-1,-.5,0,.5,1}{
    \draw[gray!40] ({qx(\s,-1)},{qy(\s,-1)})--({qx(\s,1)},{qy(\s,1)});}
  \foreach \t in {-1,-.5,0,.5,1}{
    \draw[gray!40] ({qx(-1,\t)},{qy(-1,\t)})--({qx(1,\t)},{qy(1,\t)});}
  \foreach \s/\lab in {-.86/12,0/34,.84/56}{
    \draw[blue!50!black,thick] ({qx(\s,-1)},{qy(\s,-1)})--
      ({qx(\s,1)},{qy(\s,1)}) node[above] {$\ell_{\lab}$};}
  \foreach \t in {-.59,.58}{
    \draw[black,densely dashed,thick] ({qx(-1.07,\t)},{qy(-1.07,\t)})--
      ({qx(1.07,\t)},{qy(1.07,\t)});}
  \coordinate (p) at ({qx(-.47,-.59)},{qy(-.47,-.59)});
  \coordinate (q) at ({qx(.47,.58)},{qy(.47,.58)});
  \draw[black,thick] ($(p)!-.39!(q)$)--($(p)!1.34!(q)$)
     node[right] {$\ell_{78}$};
  \node[point] at (p) {}; \node[point] at (q) {};
\end{tikzpicture}
\end{minipage}
\caption{Left: the four mass box web, with double edges of multiplicity two.
Right: the first three lines lie in one ruling of a smooth quadric.
The fourth line meets the quadric at the two marked points. 
The dashed lines are the two common transversals.}\label{fig:intro-four-pairs}
\end{figure}

Three pairwise skew lines lie on a unique smooth quadric surface, in one of its two rulings. 
The lines of the other ruling meet all three. 
A general fourth line meets the quadric at two points, and through each passes exactly one line of the other ruling. 
This gives the two points of the general fiber. 
When the fourth line becomes tangent to the quadric, the two points coalesce. 
The corresponding $X$ lies on the Hurwitz--Lam hypersurface $\mathcal{HL}(\Pi_G)$.

The flow interval $\mP_G$ of $G$ has three lattice points. Its endpoints
give the cut webs and its midpoint gives the web $W(G)$ in the figure.
In the Pl\"ucker coordinates of $X$, write
\[
 A=\Delta_{1234}\Delta_{5678},\qquad
 B=\Delta_{1256}\Delta_{3478},\qquad
 C=\Delta_{1278}\Delta_{3456}.
\]
The two endpoint coefficients are $A$ and $C$, and the middle one is $[W(G)]=A+C-B$ (\cref{ex:unicyclic-sl4-square}). 
Thus, the web polynomial and the Hurwitz--Lam form are
\[
  D_G(z)=A+(A+C-B)z+Cz^2,\qquad
  \mathrm{HL}_{\Pi_G}=(A+C-B)^2-4AC.
\]
The discriminant expresses the collision of the two transversals.
This recovers the Hurwitz--Lam equation of Pratt and Sturmfels~\cite[Proposition~5.5]{PS} in $\Gr(4,8)$. 
\end{example}

\subsection{Motivation: amplituhedron tiles and their boundaries}

Consider the rational map $Z: \Gr(k,n) \dashrightarrow \Gr(k,k+m)$, given by $V \mapsto Z(V)$, where $Z: \CC^n \to \CC^{k+m}$ is a linear map.
The \emph{amplituhedron}, introduced in \cite{AT14} to study super Yang-Mills amplitudes, is defined to be the image $Z(\Gr(k,n)_{\geq 0})$ of the totally nonnegative Grassmannian $\Gr(k,n)_{\geq 0} \subset \Gr(k,n)$ for a choice of ``positive" linear map $Z$, i.e. a linear map defined by a matrix $Z$ with positive maximal minors. 
Images under more general linear maps are referred to as \emph{Grassmann polytopes}~\cite{Lam16}, or simply \emph{Grasstopes}, as they are natural generalizations of polytopes inside the Grassmannian.
Indeed, if $k=1$ Grasstopes are classical polytopes, and amplituhedra are cyclic polytopes~\cite{S88}.
To study tilings of the amplituhedron, one considers the images $Z(\Pi_G)$ of positroid varieties and $Z(\Pi^{>0}_G)$ of positroid cells under such rational maps $Z: \Gr(k,n) \to \Gr(k,k+m)$.  
In the analogy between the totally nonnegative Grassmannian and the simplex, positroid varieties play the role of the coordinate subspaces supporting faces of the simplex.

In order to describe such images in a uniform way for varying $Z$, we work inside the twistor embedding $\Gr(k,k+m) \hookrightarrow \Gr(m,n)$. 
The composition of the rational map induced by $Z$ with the twistor embedding defines the map
\[ \Phi_Z: \Gr(k,n) \dashrightarrow \Gr(m,n), \quad C \mapsto C^{\perp}\cap W, \]
where $W$ is the column span of the matrix $Z$.
As $Z$ varies over complex linear maps of full rank, the union of the images $\Phi_Z(\Pi_G)$ is
\[
  \{X\in\Gr(m,n)\mid R\subseteq X^\perp \text{ for some } R\in\Pi_G\}.
\]
When $\dim\Pi_G=km-1$, this is the Chow--Lam locus $\mathcal{CL}(\Pi_G)$. If it is a hypersurface, its defining equation is the Chow--Lam form $\mathrm{CL}_{\Pi_G}$.

In the coordinates $U=X^\perp$, the same incidence condition defines the sphericoid variety $\Pi_{G,\id}\subseteq\Gr(n-m,n)$ of~\cref{subsec:prelim-sphericoid-varieties}.
This is the convention in the conjecture that motivated our investigation.\footnote{We note that a counterexample to \cref{conj:sphericoid-dual-canonical} has recently been announced in \cite{LOT26}. 
It would be interesting to determine under what additional combinatorial or geometric conditions the conjecture holds.}

\begin{conjecture}[{\cite[Conjecture~19.8]{Lam16}}]\label{conj:sphericoid-dual-canonical}
The homogeneous ideal of $\Pi_{G,\id}$ is generated by
elements of the dual canonical basis of the homogeneous coordinate
ring of the ambient Grassmannian.
\end{conjecture}

Combining with the results of \cite{CDFL20,DGL26,GPP25,KKOP24,LWW26,Qin17}, \cref{thm:introtree} settles \cref{conj:sphericoid-dual-canonical} affirmatively in the case where $G = T$ for an $\SL(m)$-tree $T$ (with $n = dm$), where $d = 2$, or $m = 3$ or $m = 4$, see \cref{thm:dual-canonical-sphericoid-tree}.

\begin{example}
Consider the tree $\Gamma$ of~\cref{fig:gr36-degree2-web-intro} and \cref{ex:introtree}. 
By the Pl\"ucker relation, its Chow--Lam form can be written as
\[
  [W(\Gamma)]
  = \Delta_{125}\Delta_{346}-\Delta_{126}\Delta_{345}
  = \Delta_{124}\Delta_{356}-\Delta_{123}\Delta_{456}.
\]
In the tableau indexing of~\cite{CDFL20}, this is equal to  the dual canonical basis element $\ch(T)$ where
\[
  T=\begin{array}{|c|c|}\hline
    1 & 3 \\ \hline
    2 & 5 \\ \hline
    4 & 6 \\ \hline
  \end{array}.
\]
\end{example}

Branching can also contribute to the algebraic boundary of a projected positroid cell. 
The four-mass box gives a related motivation from scattering amplitudes.
Starting at eight particles, amplitude symbols in planar $\mathcal N=4$ super Yang--Mills theory contain algebraic letters involving square roots.
The question of how these roots arise from the geometry of positive kinematic space motivated the construction in~\cite{ALS21}. 
In the eight-particle case, a quadratic associated with a facet of the resulting kinematic polytope yields the four-mass-box square root.
In the notation of \cref{ex:unicyclic-sl4-square}, its radicand is, up to an overall factor of $B^2$, equal to $(A+C-B)^2-4AC$, the Hurwitz--Lam form of the four-mass-box $\SL(4)$-graph.
At a general point of its zero locus, the two common transversals to the four lines in $\PP^3$ coalesce. 
More generally, for the unicyclic graphs of \cref{thm:introcycle}, the discriminant of the web polynomial is the Hurwitz--Lam form in $\Gr(m,n)$. 

A closely related proposal is that of Mago, Schreiber, Spradlin, 
and Volovich~\cite{MSSV20}, who propose that the (rational) symbol 
alphabet of $N=4$ SYM amplitudes could be obtained from plabic graphs.  
A variant of this proposal is the conjecture (for instance explored in~\cite{EPS26}) that certain facets of 
amplituhedron tiles are cut out by cluster variables in twistor coordinates.  

Ren, Spradlin, and Volovich\cite{RSV21} associate web series to certain $\SL(3)$ and $\SL(4)$ webs with a single internal cycle.
In their eight- and nine-particle examples, these series recover the square roots appearing in known algebraic symbol letters.
Our results give a related geometric interpretation: for the unicyclic $\SL(m)$-graphs satisfying the hypotheses of Theorem 7.8, the discriminant of the web polynomial is the Hurwitz--Lam form of the associated positroid variety.

\subsection{Vector-relation configurations}

We turn now to the construction that allows us to connect web invariants and positroid varieties. 
To a bipartite graph $G$, Affolter--Glick--Pylyavskyy--Ramassamy~\cite{AGPR24} associate \emph{vector-relation configurations}, generalized subsequently in~\cite{EPS26} (see also a precursor~\cite[Section 14]{Lam16}).  
An $m$-vector-relation configuration associates to each black vertex $b$ in $G$ a vector $v_b \in V \cong \CC^m$, and to each white vertex a linear relation between the neighboring black vectors.

Our results are deduced from an analogue of the Laplacian for vector-relation configurations on an $\SL(m)$-graph $G$.  
The \emph{vector-relation Laplacian} $\mL_G(\z)$, defined in \cref{sec:Laplacian}, is a linear map 
\[
    \mL_G(\z): \left(\bigoplus_{b\in \mathsf{B}^\circ(G)} V \right)\oplus\CC^n \longrightarrow \bigoplus_{w\in \mathsf{W}(G)}V
\]
where $\mathsf{B}^\circ(G)$ (resp. $\mathsf{W}(G)$) denotes the set of interior black (resp.\ white) vertices of $G$. 
For connected $G$ and fixed boundary vectors, an $m$-VRC with nonzero edge coefficients determines, up to gauge, a spectral parameter $\z$ and a kernel line of $\mL_G(\z)$ with every boundary coefficient nonzero, see~\cref{prop:kernelL}.
The number of variables $z_1,z_2,\ldots,z_\beta$ is equal to the Betti number $\beta(G)$ of $G$. 

\begin{customthm}{\ref{thm:maindet}}\label{thm:Laplacian}
    With a suitable choice of edge signs, the determinant of the vector-relation Laplacian satisfies
    \[
        \varepsilon\det \mL_G(\z) = D_G(\z) := \sum_{\a \in \mP_G(\ZZ)} [W_\a] \z^\a,
    \]
    where $\varepsilon\in\{1,-1\}$ is a single overall sign, $W_\a$ denotes the diagram obtained by adding edge multiplicities to $G$, and $\mP_G(\ZZ)$ denotes the set of lattice flows on $G$, see~\cref{sec:flow}.
\end{customthm}

In the case where $G = T$ is a tree, $D_G$ is equal to the web invariant $[W(T)]$ in \cref{thm:introtree}.  In the case where $G$ is a connected unicyclic graph, $D_G(z)$ is the polynomial in \cref{thm:introcycle}.

\begin{example}
Let $G$ be the $\SL(3)$-graph in \cref{fig:twosquares}. 
Choosing one chord for each interior square face gives two spectral parameters $z_1,z_2$. 
In the corresponding chord coordinates, the flow polytope is the pentagon
\[
  \mP_G=\{(s,t)\in[0,2]^2:s+t\leq 3\}.
\]
Thus, $D_G(z_1,z_2)$ has eight terms, one for each lattice point of the pentagon. 
Its unique interior lattice point is $(1,1)$, so the coefficient of $z_1z_2$ is the web invariant of the unique web supported on all of $G$.
The other seven coefficients are cut web invariants.

Explicitly, put $P=\Delta_{123}\Delta_{456}$,
$Q=\Delta_{124}\Delta_{356}$, and $S=1+z_1+z_2$.
The calculation in \cref{ex:spectral-two-squares} gives
\[
  D_G(z_1,z_2)=-P S^2+(Q-P)z_1z_2 S.
\]
Reading off the coefficient of $z_1z_2$ gives $[W(G)]=Q-3P$.
\end{example}

\begin{remark}
The polynomial $\det \mL_G(\z)$ has Newton polytope given by the flow polytope $\mP_G$.  
Let $A = \mP_G(\ZZ)$ be the set of lattice points of $\mP_G$.  
We expect the $A$-discriminant of Gelfand--Kapranov--Zelevinsky \cite{GKZ94} to appear in the study of higher Chow--Lam forms of positroid varieties $\Pi_G$ of $\SL(m)$-graphs $G$ with many cycles.  
Note that the Newton polytope of the $A$-discriminant is a Minkowski summand of the secondary polytope of $A$.
\end{remark}

\begin{remark}
We expect that \cref{thm:Laplacian} can be connected to higher-rank dimer models.  
For example, we expect a close connection to \cite[Theorem 3]{KO}.
\end{remark}

\subsection{Clasped webs}

To streamline our exposition, in the majority of the text we assume 
that boundary vertices of webs have degree one.  
Our main results generalize to the setting of clasped webs where 
this condition is relaxed. 
The clasped versions of our main results \cref{thm:introtree} and \cref{thm:introcycle} appear as \cref{thm:maintreeclasped,thm:maincycleclasped}.

\begin{example}
Clasp the first two leaves of the nine-leaf $\SL(3)$-tree in \cref{fig:cubic-clasping}(a) of \cref{sec:clasped}, giving both the label $1$. 
The resulting graph $G$ is drawn in \cref{fig:cubic-clasping}(b). 
Its positroid variety $\Pi_G\subset\Gr(3,8)$ has dimension $8=3\cdot3-1$, so we seek the equation for the three-planes $X$ such that $X^\perp$ contains a point of $\Pi_G$.

Represent $X$ by the row span of $(v_1\,\cdots\,v_8)$, and let $\ell_{ij}$ be the line through $[v_i]$ and $[v_j]$ in $\PP^2$.  Consider a $m$-VRC for $G$ with general boundary vectors.  The four outer white vertices determine two points
\[
   x=\ell_{18}\cap\ell_{67},\qquad y=\ell_{12}\cap\ell_{34}.
\]
The shared vector $v_1$ appears in both constructions due to the clasp. 
The last white vertex imposes collinearity of $x,y,[v_5]$.
Writing $P_{ijk}=\Delta_{ijk}=\det(v_i,v_j,v_k)$, we may represent the two points by $x=P_{167}v_8-P_{678}v_1$ and $y=P_{134}v_2-P_{234}v_1$.
Expanding $\det(x,y,v_5)$ gives the Chow--Lam form
\[
  \mathrm{CL}_{\Pi_G}
  =P_{134}P_{258}P_{167}-P_{134}P_{678}P_{125}
   -P_{158}P_{234}P_{167}.
\]
This is the cubic cluster variable of \eqref{eq:cubic}. 
It is quadratic in the clasped vector $v_1$ and linear in each of $v_2,\ldots,v_8$.
Up to cyclic rotation, there are $3$ cubic cluster variables in $\Gr(3,8)$.
However, only this one appears as a Chow-Lam form of a positroid.
\end{example}

\subsection{Affine Stanley symmetric functions} 

The \emph{intersection number} of a positroid variety $\Pi_f$ of dimension $km$ is the degree of the map $Z|_{\Pi_f}$, assuming the map is dominant. 
This intersection number can be computed using symmetric function theory.  
In \cite{KLS13} it was shown that the affine Stanley symmetric functions $\tF_f$ of \cite{LamAff} represent the classes $[\Pi_f]$ of positroid varieties in the cohomology of the Grassmannian. 
The intersection number of $\Pi_f$ is a rectangular Schur-function coefficient of $\tF_f$, see~\cite{LamAS}.

Our methods give a new formula of the intersection number for unicyclic $\SL(m)$-graphs.

\begin{customcor}{\ref{cor:trueStanley}}
Let $G$ be a connected $\SL(m)$-graph arising from a web $W$ with a single cycle of length $2h \geq 4$ and cycle edge multiplicities $p_i,q_i$ as in \cref{sec:unicyclic-theory}.  If \eqref{eq:Theta} holds, then the intersection number of $G$ is given by 
$$[s_{((n-k-m)^k)}]\widetilde F_{f_G} =\min_i p_i + \min_i q_i.$$  
In particular, this coefficient is equal to two if all cycle edge multiplicities are one (i.e., $p_i=1=q_i$) and either $m \geq 4$ or $h \geq 3$.
\end{customcor}

\begin{example}
Return to the $\SL(4)$-graph in \cref{fig:intro-four-pairs}.
Here $(k,n,m)=(2,8,4)$, so the rectangle $(n-k-m)^k$ is $(2,2)$.
Both alternating matchings have multiplicity one on every edge, and $\Theta(G)=2(4-1-1)=4$. 
Thus, \cref{cor:trueStanley} gives
\[
  [s_{(2,2)}]\widetilde F_{f_G} = 1 + 1 = 2.
\]
This coefficient two counts the two common transversals to four general lines in $\PP^3$.
\end{example}

\subsection*{AI Disclosure}
The authors used ChatGPT Astra to help generalize their approach to the spectral determinant of the vector-relation Laplacian, carry out computations, and revise the exposition. 
The authors take full responsibility for the mathematical results and the final text.

\subsection*{Acknowledgments}
TL was supported by the National Science Foundation under grant DMS-2348799.
JL was supported by the Beatriz Galindo Senior grant BG24/\allowbreak00114 from the Spanish Ministry of Science, Innovation and Universities.  

\section{Preliminaries}\label{sec:webs-vrc}

In this section we introduce the language and notions used throughout the paper.
The main ingredients are $\SL(m)$-webs, which will be studied from different points of view. 
We follow the sign conventions of~\cite{FLL19}.

\begin{definition}
Fix an integer $m\geq2$.  
An \emph{$\SL(m)$-web} $W=((V,E),\mult_W)$ is a pair given by a bipartite graph $(V,E)$ embedded in a disk, together with a multiplicity function $\mult_W:E\longrightarrow\{1,\ldots,m-1\}$. 
The boundary vertices are black and lie on the boundary of the disk, all other vertices are interior and are colored black or white.  
We denote the sets of black, interior black, and white vertices by $\mathsf{B}$, $\mathsf{B}^\circ$, and $\mathsf{W}$, respectively.
The multiplicity function is such that at every interior vertex $v$, $\sum_{e\ni v}\mult_W(e)=m$. 

The web is \emph{standard} if every boundary vertex has degree one, every boundary edge has multiplicity one, and there is no interior vertex of degree two.
\end{definition}

Unless stated otherwise, all webs in this paper are standard.  
If a standard web has $n$ boundary vertices, then $m\mid n$.
We write $n=dm$ and call $d$ the \emph{degree} of the web.

\subsection{Web invariants}

We begin with the combinatorial definition of the web invariant that will serve as the basic algebraic object throughout the paper.

Let $[n]=\{1,\ldots,n\}$ label the boundary vertices cyclically in clockwise order.

\begin{definition}
    A \emph{consistent labeling} $\ell$ of an $\SL(m)$-web $W$ is a choice of a subset $\ell(e)\subseteq[m]$ for every edge $e$, with $|\ell(e)|=\mult_W(e)$, such that at every interior vertex the labels on the incident edges form a partition of $[m]$.
\end{definition}

For a standard web, the boundary edge attached to $i\in[n]$ has a singleton label $\{w_i\}$.
Thus, a consistent labeling determines a word $w(\ell)=w_1\cdots w_n$. 
Each letter $1,\ldots,m$ appears $d$ times.
Set $a(W,w)=\#\{\ell:\ell\text{ is a consistent labeling of }W \text{ with }w(\ell)=w\}$. 
Consider the ordered alphabet $A_{m,d}=\{1_1<\cdots<1_d<2_1<\cdots<m_1<\cdots<m_d\}$. 
We write $\sign(w)$ for the sign of the permutation in $A_{m,d}$ obtained from $w$ by decorating repeated occurrences of each letter in $w$ from left to right.

Identify $\CC[\Gr(m,n)]$ with the algebra of $\SL(m)$-invariant polynomial functions on $n$ vectors in $\CC^m$, and let $e_1,\ldots,e_m$ be the standard basis.

\begin{definition}\label{def:web}
    Given an $\SL(m)$-web $W$ of degree $d$ with $n=dm$ boundary vertices, its \emph{web invariant} $[W]\in{\CC[\Gr(m,n)]}_{(d)}$ is the homogeneous multilinear invariant that vanishes on unbalanced basis words and, if each letter occurs $d$ times in the word, is defined by 
    \[
        [W](e_{i_1}\otimes\cdots\otimes e_{i_n}) =\sign(w)a(W,w), \qquad w=i_1\cdots i_n.
    \]
\end{definition}

\begin{example}\label[example]{ex:gr36-web}
Consider the $\SL(3)$-web in~\Cref{fig:gr36-degree2-web-intro}. 
Its associated web invariant is one of the two non-Pl\"ucker cluster variables in $\CC[\Gr(3,6)]$. 
Indeed, a direct computation of the labelings shows $[W]=\Delta_{125}\Delta_{346}-\Delta_{126}\Delta_{345}$. 

\end{example}

Web invariants associated with different webs need not be linearly independent. 
In particular, they satisfy \emph{skein relations}.

\subsection{Tensor contraction definition}\label{ssec:tensor}

\begin{figure}[htbp]
\centering
\begin{tikzpicture}[compact graph=2.2]
\begin{scope}
  \draw[diskedge] (0,0) circle (2.2);
  \node[whitev,label=below:$w$] (w) at (0,0) {};
  \node[boundary,label=above left:$b_1$] (b1) at (130:2.2) {};
  \node[boundary,label=left:$b_2$] (b2) at (160:2.2) {};
  \node at (180:2.0) {$\vdots$};
  \node[boundary,label=below left:$b_a$] (ba) at (230:2.2) {};
  \draw[webedge] (w)--(b1);
  \draw[webedge] (w)--(b2);
  \draw[webedge] (w)--(-1.5,-0.5);
  \draw[webedge] (w)--(ba);
  \draw[webedge] (w)--(1.6,0.9);
  \draw[webedge] (w)--(1.8,-0.7);
  \node at (0,-3.3) {$a$ boundary leaves attached to $w$};
\end{scope}
\node at (4.5,0) {$\Longleftrightarrow$};
\begin{scope}[xshift=9cm]
  \draw[diskedge] (0,0) circle (2.2);
  \node[whitev,label=below:$w$] (w2) at (0,0) {};
  \node[boundary,label=left:$b$] (b) at (180:2.2) {};
  \draw[line width=1.2pt] (w2)--(b);
  \node at (-1.0,0.3) {$a$};
  \draw[webedge] (w2)--(1.6,0.9);
  \draw[webedge] (w2)--(1.8,-0.7);
  \node[align=center] at (0,-2.9)
  {$v_{b_1}\wedge\cdots\wedge v_{b_a}$\\as one input in $\bigwedge^aV$};
\end{scope}
\end{tikzpicture}
\caption{Grouping $a$ boundary leaves into one exterior-power input.}\label{fig:external-degree-disk}
\end{figure}
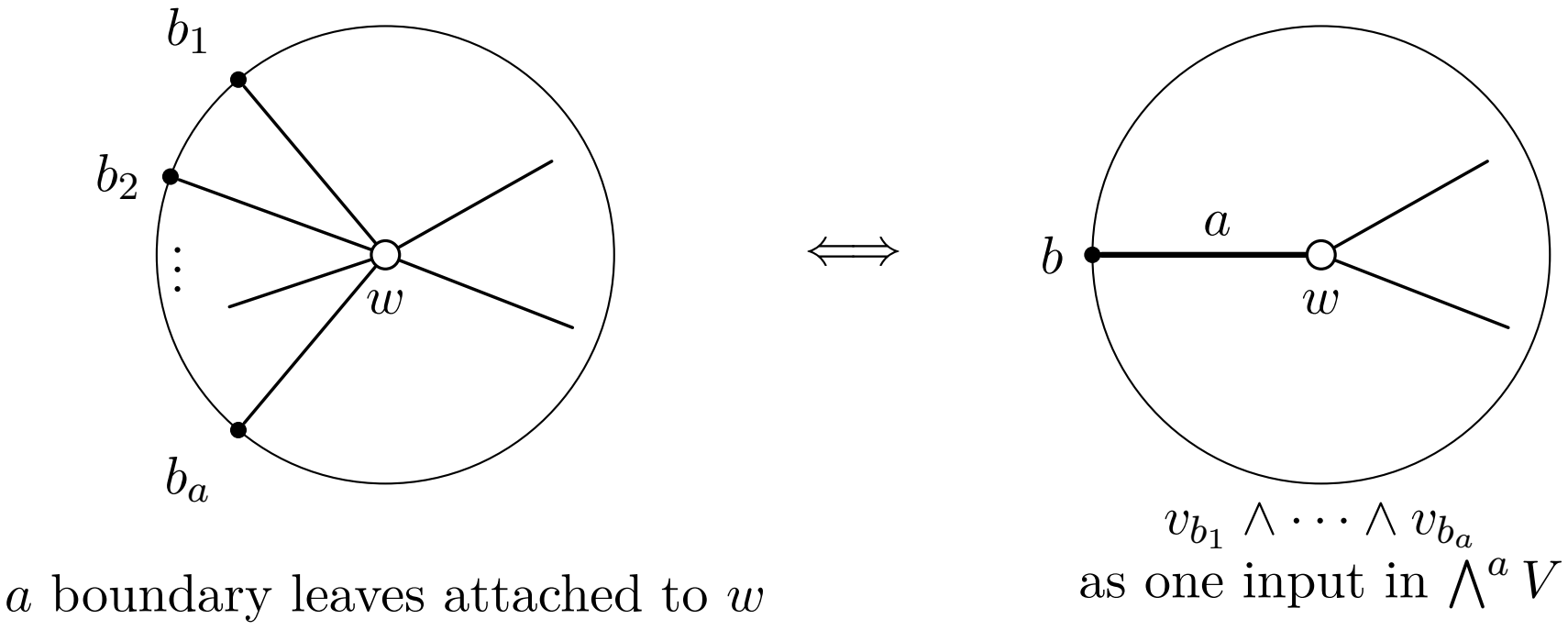

The web invariant can equivalently be computed via tensor contractions of rooted components.  Assume that black boundary leaves $b_1,\ldots,b_a$ are incident to a single white vertex $w$. 
We may group these $a$-tuple of multiplicity-one boundary edges into a single auxiliary input in $\bigwedge^a V$, see~\Cref{fig:external-degree-disk}.

With all other boundary vectors fixed, $[W]$ may be viewed either as a linear function of one boundary vector or as a linear functional on $v_{b_1}\wedge\cdots\wedge v_{b_a}\in\bigwedge^a V$.  Let $V=\CC^m$ and fix $\omega=e_1\wedge\cdots\wedge e_m\in\bigwedge^m V$.
An edge of multiplicity $a$ represents $\bigwedge^a V$.  
For $a_1 + \cdots + a_s = m$, let
\[
    \mu_{a_1, \ldots, a_s}:
    \bigwedge^{a_1} V \otimes \cdots \otimes \bigwedge^{a_s}V
    \longrightarrow \bigwedge^m V
\]
be the exterior multiplication, and let
\[
    \delta_{a_1, \ldots, a_s}:
    \bigwedge^m V \longrightarrow
    \bigwedge^{a_1} V \otimes \cdots \otimes \bigwedge^{a_s} V
\]
be the corresponding unnormalised shuffle coproduct, so that every shuffle occurs with coefficient equal to its sign.
At white vertices we place $\mu$, at black vertices $\delta$, with tensor factors ordered by the cyclic order of incident edges.  
Using $\omega$, we identify $\bigwedge^m V\cong\CC$, and contraction along interior edges gives $\ev_W(v_1,\ldots,v_n)$.
Up to an overall sign, 
\[
    \ev_W(v_1,\ldots,v_n)=[W](v_1,\ldots,v_n).
\] 
See~\cite[Section~3]{FLL19} for more details.

\subsection{Positroids}\label{subsec:positroids}

We write $\Gr(k,n)$ for the Grassmannian of $k$-dimensional subspaces of $\CC^n$. 
The open Grassmannian ${\Gr(k,n)}^\circ \subset \Gr(k,n)$ is the very affine variety where all Pl\"ucker coordinates are non-zero.  The kernel isomorphism
\begin{equation}\label{eq:kernel-duality-map}    
   \ker : \Gr(k,n)\xrightarrow{\sim}\Gr(n-k,n),
    \qquad X=\rowspan(V)\longmapsto\ker(V).
\end{equation}
provides an isomorphism from $\Gr(k,n)$ to $\Gr(n-k,n)$.

\begin{definition}\label{def:plabic-graph}
A \emph{plabic graph} is a planar graph embedded in a disk whose interior vertices are colored black or white and whose boundary vertices have degree one and are labeled $1,\ldots,n$ in clockwise order.
\end{definition}

\begin{definition}\label{def:perfect-orientation}
A \emph{perfect orientation} $\mathcal O$ of a plabic graph $G$ is an orientation of its edges in which each black interior vertex has exactly one outgoing edge and each white interior vertex has exactly one incoming edge. 
Write $I_{\mathcal O}\subseteq [n]$ for the set of boundary sources.
Its cardinality $k$ is independent of the perfect orientation, and we call $(k,n)$ the \emph{type} of $G$.
\end{definition}

For a perfectly orientable graph $G$ of type $(k,n)$, the boundary source sets are the bases of its positroid $\mM_G$:
\[
    \mathcal{B}(\mM_G) = \{I_{\mathcal O} : \mathcal O \text{ is a perfect orientation of } G\}.
\]
In particular, to read the positroid of a standard web, we forget its edge multiplicities and the colors of its boundary vertices.  All the plabic graphs in our work are assumed to be perfectly orientable.

\begin{definition}\label{def:plabic-trips}
A \emph{trip} in $G$ follows the edges, turning maximally right at each black vertex and maximally left at each white vertex. 
The \emph{trip permutation} $\pi_G$ sends a boundary label $i$ to the endpoint of the trip starting at $i$. 
A \emph{round trip} is a closed trip that never reaches the boundary.
\end{definition}

An \emph{essential self-intersection} occurs when a trip traverses an edge joining vertices of opposite colors in both directions.
Two distinct trips have a \emph{bad double crossing} if they traverse two such edges $e_1,e_2$ in opposite directions to one another at each edge, and both encounter $e_1$ before $e_2$.
By Postnikov's criterion \cite[Theorem~13.2]{Postnikov}, a leafless\footnote{Here, ``leafless'' allows boundary vertices connected to interior leaves.} plabic graph without isolated components is \emph{reduced} if and only if it has no round trips, essential self-intersections, or bad double crossings, and every fixed point $\pi_G(i)=i$ comes from a degree-one interior vertex attached to boundary vertex $i$.

We also index positroids by bounded affine permutations.
\begin{definition}
    A \emph{bounded affine permutation} $f$ of type $(k,n)$ is a bijection $f:\ZZ \to \ZZ$ such that 
    \[
      f(i+n)=f(i)+n,\qquad i\leq f(i)\leq i+n
      \qquad\text{for all }i\in\ZZ,
    \]
    and $\sum_{i=1}^{n}\bigl(f(i)-i\bigr)=kn$.
    Write $B(k,n)$ for the set of such permutations~\cite{KLS13}.
\end{definition}

Given a plabic graph $G$ with trip permutation $\pi_G$, let $f_G\in B(k,n)$ be defined as follows. 
At a nonfixed point $i$, take $f_G(i)$ to be the unique representative of $\pi_G(i)$ in $(i,i+n)$. 
At a loop (that is, a black interior leaf connected to the boundary), set $f_G(i)=i$, and at a coloop (that is, a white interior leaf connected to the boundary) set $f_G(i)=i+n$. 
Extend periodically by $f_G(i+n)=f_G(i)+n$.

For a positroid $\mM_G$, a plabic graph $G$ and $f\in B(k,n)$, write $\Pi_f$ or $\Pi_G$ for the \emph{positroid variety}, defined to be the Zariski closure in $\Gr(k,n)$ of the locus of points that have matroid equal to $\mM_G = \mM_f$.

\begin{remark}
The totally nonnegative Grassmannian ${\Gr(k,n)}_{\geq 0}$ consists of the real points admitting Pl\"ucker coordinates that are all nonnegative~\cite{Postnikov, Lus90}.  Positroids are exactly the matroids of points in the totally nonnegative Grassmannian.  In \cite{Postnikov}, plabic graphs $G$ are used to parametrize the positroid cell $\Pi_G^{>0}:= \Pi^\circ_G \cap \Gr(k,n)_{\geq 0}$, where $\Pi^\circ_G$ denotes an open positroid variety \cite{KLS13}. The positroid variety can also be defined as the Zariski closure of the positroid cell $\Pi_G^{>0}$ .
\end{remark} 

\begin{remark}\label{rmk:inversion-positroid}
    In the following we will frequently apply the $\ker$ map on subvarieties of Grassmannians.  This map sends positroid varieties to positroid varieties.  For $f \in B(k,n)$, define $f^\perp \in B(n-k,n)$ by $f^{\perp}(i)=f^{-1}(i)+n$.
    Similarly, for a reduced plabic graph $G$, define $G^\perp$ to be the plabic graph obtained from $G$ by swapping the colors of the internal vertices.
    Then, $\ker(\Pi_f) = \Pi_{f^{\perp}}$ and $\ker(\Pi_G) = \Pi_{G^{\perp}}$.
\end{remark}

\subsection{Sphericoid varieties}\label{subsec:prelim-sphericoid-varieties}

Fix $n,m,d$ with $d+m\leq n$, and let $\ell = n-m-d$.
Following~\cite[Section~19]{Lam16}, for $f\in B(d,n)$ and $f'\in B(\ell,n)$ define the \emph{sphericoid variety}
\begin{equation}\label{eq:prelim-sphericoid-direct-sum}
  \Pi_{f,f'}:=\overline{\bigl\{R\oplus K: R\in\Pi_f,\ K\in\Pi_{f'},\ R\cap K=\{0\}\bigr\}} \ \subseteq\ \Gr(d+\ell,n),
\end{equation}
provided the locus of such pairs is nonempty. 
Equivalently, this is the closure of the image of the rational direct-sum map on $\Pi_f\times\Pi_{f'}$.
We focus on sphericoid varieties of type $\Pi_{f,\id}$, where $\id\in B(\ell,n)$ is the bounded affine permutation corresponding to the top cell in $\Gr(\ell,n)$.
This special case has a useful incidence description.
Set
\begin{equation}\label{eq:prelim-sphericoid-incidence}
    \mJ_f := \bigl\{(R,U)\in\Pi_f\times\Gr(n-m,n) \mid R\subseteq U\bigr\} \subseteq \Fl(d,d+\ell;n).
\end{equation}
The sphericoid variety $\Pi_{f,\id}$ equals $\pi_2(\mJ_f)$, where $\pi_2$ denotes the projection to the second coordinate of $\mJ_f$.
Indeed, any inclusion $R\subseteq U$ admits a complementary $\ell$-plane $K$, and conversely $R\subseteq R\oplus K$.

\begin{definition}\label{def:intersectionnumber}
    A positroid $\mM_f$ has \emph{intersection number} $r$ if, for general $U\in\Gr(n-m,n)$, the fiber $\pi_2^{-1}(U)$ consists of $r$ distinct points $(R_i,U)$ with $R_i\in\Pi_f$.
    If the sphericoid variety $\Pi_{f,\id}$ is a proper subvariety of $\Gr(n-m,n)$, then $\mM_f$ has intersection number $0$.
\end{definition}

For $r>0$ this definition requires $\pi_2$ to be dominant and generically finite. 
In that case $r$ is also the degree of the restriction of a generic amplituhedron map $Z$ to $\Pi_f$~\cite[Proposition 6.1]{EPS26}. 

Let $X\in\Gr(m,n)$ and write $X^\perp=\ker(X)$.
Then
\begin{align}\label{eq:prelim-sphericoid-kernel}
  X^\perp\in\Pi_{f,\id}
  \quad &\Longleftrightarrow\quad
  \text{there exists } R\in\Pi_f \text{ with } R\subseteq X^\perp \\ &\Longleftrightarrow\quad
  \text{there exists } V \in\Pi_{f^\perp} \text{ with } X\subseteq V.
\end{align}
Conjecture~\ref{conj:sphericoid-dual-canonical} asks whether $I(\Pi_{f,\id})$ is generated by dual canonical basis elements of $\CC[\Gr(n-m,n)]$~\cite[Conjecture~19.8]{Lam16}.


\begin{remark}
The incidence geometry of the totally nonnegative Grassmannian is studied in the work~\cite{TZ} via special families of sphericoid cells (the positive parts of sphericoid varieties), in the cases where the corresponding Grassmannian is of finite type.
A more general study requires a full understanding of the algebraic boundaries of sphericoid cells. 
In the coordinates $X=U^\perp$, a boundary positroid stratum of dimension $dm-1$ whose incidence image is a hypersurface contributes its Chow--Lam form as a candidate boundary equation.
Branching of a generically finite incidence map gives a second source of candidate equations, described by the Hurwitz--Lam form in \cref{subsec:prelim-lam-forms}.
One of the first examples of this phenomenon is the case of the four-mass box \cref{fig:intro-four-pairs}, whose Hurwitz--Lam form lives in $\Gr(4,8)$.
See~\cite[Section 7]{TZ} for more details.
\end{remark}

\subsection{Chow--Lam and Hurwitz--Lam forms}\label{subsec:prelim-lam-forms}

Fix a positroid variety $\Pi_f\subseteq\Gr(d,n)$. For $X\in\Gr(m,n)$, consider the intersection
\[
  \Pi_f\cap\Gr(d,X^\perp)=\{R\in\Pi_f\mid R\subseteq X^\perp\}.
\]
This is the fiber of the incidence map $\pi_2$ in~\eqref{eq:prelim-sphericoid-incidence} over $X^\perp$.
The Chow--Lam and Hurwitz--Lam forms describe how this intersection varies with $X$.
They generalize the classical Chow and Hurwitz forms.

\begin{definition}\label{def:prelim-chow-lam}
    Suppose $\dim\Pi_f=dm-1$. The \emph{Chow--Lam locus} of $\Pi_f$ is
    \[
      \mathcal{CL}(\Pi_f) := \{X\in\Gr(m,n)\mid R\subseteq X^\perp
           \text{ for some }R\in\Pi_f\}.
    \]
    When this locus is a hypersurface, its \emph{Chow--Lam form}
    $\mathrm{CL}_{\Pi_f}\in\CC[\Gr(m,n)]$ is the irreducible homogeneous
    polynomial defining it, unique up to a nonzero scalar.
    If the locus has higher codimension, we set $\mathrm{CL}_{\Pi_f}=1$.
\end{definition}

By \eqref{eq:prelim-sphericoid-kernel}, $\mathcal{CL}(\Pi_f)=\ker(\Pi_{f,\id})$.

\begin{definition}\label{def:prelim-hurwitz-lam}
    Suppose $\dim\Pi_f=dm$. 
    The \emph{Hurwitz--Lam locus} of $\Pi_f$ is
    \[
      \mathcal{HL}(\Pi_f)
      :=\{X\in\Gr(m,n)\mid \Pi_f \text{ and } \Gr(d,X^\perp)
          \text{ fail to meet transversely in }\Gr(d,n)\}.
    \]
    When this locus is a hypersurface, its \emph{Hurwitz--Lam form}
    $\mathrm{HL}_{\Pi_f}\in\CC[\Gr(m,n)]$ is the homogeneous polynomial
    defining the reduced hypersurface, unique up to a nonzero scalar.
    Otherwise, we set $\mathrm{HL}_{\Pi_f}=1$, following~\cite[Section~5]{PS}.  See also \cite{PrattConormal} where different terminology is used.
\end{definition}

Pratt and Sturmfels parametrize both loci by the containing plane $U\in\Gr(n-m,n)$, testing whether $\Pi_f\cap\Gr(d,U)$ is nonempty in the Chow--Lam case and whether the intersection fails to be transverse in the Hurwitz--Lam case~\cite[eqs.~(12) and~(21)]{PS}.
Our forms are the pullbacks of theirs under the isomorphism $\Gr(m,n)\to\Gr(n-m,n)$, $X\mapsto X^\perp$, so they lie in the same coordinate ring as the web invariants.

On the open set where the incidence is finite and all intersection points are smooth in $\Pi_f$,
$X\in\mathcal{HL}(\Pi_f)$ precisely when the fiber over $X^\perp$ has a point of multiplicity greater than one.
Equivalently, $X^\perp$ lies in the branch locus of $\pi_2$.
Throughout, identities for Chow--Lam and Hurwitz--Lam forms are understood up to a nonzero scalar.

\subsection{Vector-relation configurations}\label{ssec:vrc}

Vector-relation configurations were introduced by Affolter, Glick, Pylyavskyy, and Ramassamy~\cite{AGPR24}.
We use the color-reversed, $m$-dimensional formulation of~\cite{EPS26}.

\vspace{5pt}
Let $V=\CC^m$, and let $G=(\mathsf{B}\sqcup \mathsf{W},E)$ be a bipartite graph embedded in a disk. 
All boundary vertices are black of degree one and are labeled $1,\ldots,n$ clockwise, all white vertices are interior.  
Write $\mathsf{B}=\mathsf{B}^\circ\sqcup[n]$. 
For $w\in \mathsf{W}$, let $E(w)$ denote the incident edges and $b(e)$ the black endpoint of $e$.

\begin{definition}\label[definition]{def:vrc}
    An \emph{$m$-vector-relation configuration}, or \emph{$m$-VRC}, $(\mathbf v,\mathbf r)$ on $G$ is a choice of \emph{vertex vectors} $v_b\in V$ for $b\in \mathsf{B}$ and \emph{edge coefficients} $r_e\in\CC$ for $e\in E$, such that for every white vertex $w$, $\sum_{e\in E(w)}r_e v_{b(e)}=0$.  
    An $m$-VRC is \emph{vertex generic} if all interior black vertex vectors $v_b$ are nonzero, for $b\in \mathsf{B}^\circ$.  
    An $m$-VRC is \emph{nondegenerate} if it is vertex generic, and in addition, $r_e \neq 0$ for all $e \in E$.
\end{definition}

Given an $m$-VRC for $G$, a different one can be constructed via gauge moves.
\begin{definition}\label[definition]{def:vrc-gauge}
    \emph{Gauge equivalence} is generated by the following operations, with $c\in\CC^*$:
    \begin{enumerate}[label=\textup{(\roman*)}]
    \item at a white vertex $w$, replace $r_e$ by $cr_e$ for all $e\in E(w)$;
    \item at an interior black vertex $b$, replace $v_b\mapsto cv_b$ and $r_e\mapsto c^{-1}r_e$ for $e\ni b$. 
    \end{enumerate}
    Boundary vectors are not changed by gauge moves.
\end{definition}

The \emph{boundary matrix} of a VRC $(\mathbf v,\mathbf r)$ records the vectors assigned to boundary vertices:
\[
    \partial(\mathbf v,\mathbf r)=[v_1\ \cdots\ v_n] \in\Mat_{m,n}.
\]
Let $\VRC^{\mathrm{fr}}_m(G)$ be the locus where the boundary matrices are full-rank.
Let $\mC_G^m$ denote the full-rank locus modulo gauge equivalence and $\GL(V)$-action:
\[
    \mC_G^m
    =
    \VRC^{\mathrm{fr}}_m(G)
    /\bigl(\text{gauge}\times\GL(V)\bigr).
\]
We obtain a well-defined boundary map
\[
    \partial:\mathcal C_G^m\longrightarrow\Gr(m,n),
    \qquad
    [\mathbf v,\mathbf r] \longmapsto \rowspan \partial(\mathbf v,\mathbf r).
\]
For $X\in\Gr(m,n)$, write $\mathcal C_G^m(X)=\partial^{-1}(X)$.

Note that in~\cite{EPS26}, the definition of $m$-VRCs imposes that the vectors associated to the leaves span $\CC^m$. 
For technical conditions, we find it convenient to also consider VRCs where this is not the case, see~\Cref{lem:rooted-tree-tensor}.
We require the boundary vectors to span $\CC^m$ only when their row span is viewed as a point of $\Gr(m,n)$.

\begin{remark}
Suppose that an $m$-VRC $(\mathbf v,\mathbf r)$ exists with $v_b = 0$ for some interior black vertex $b$.  
Then there exists an $m$-VRC $(\mathbf v',\mathbf r')$ with the same boundary such that $v'_b \neq 0 $ and $r'_e = 0$ for all $e = (b,w)$ incident to $b$.  
Thus every boundary matrix realized by an $m$-VRC also occurs for a vertex-generic $m$-VRC. 
The two configurations may represent different gauge classes.
\end{remark}

The following results relate vector-relation configurations with fixed boundary row space $X$ to the fiber of $\pi_2$ over $X^\perp$~\cite[Theorems~6.7--6.8 and Corollaries~6.10,~6.14]{EPS26}.

\begin{theorem}\label{thm:results-on-vrcs}
   Let $G$ be a reduced plabic graph of type $(k,n)$.
   \begin{enumerate}[label=\textup{(\roman*)}]
        \item Suppose the incidence map $\pi_2$ is generically finite onto its image. 
        For $X\in\Gr(m,n)$ with $X^\perp$ general in $\pi_2(\mJ_G)$, there is a well-defined bijection 
        \[\{[\mathbf v, \mathbf r] \in \mC^m_G(X) \mid (\mathbf v, \mathbf r) \text{ is nondegenerate}\} \longrightarrow \pi_2^{-1}(X^\perp).\]
        \item If $\dim(\Pi_G) = km$, for a generic $X\in \Gr(m,n)$, every $m$-VRC with non-zero edge coefficients in $\mC^m_G(X)$ is non-degenerate.
        \item In particular, if $\dim\Pi_G=km$, then for generic $X\in\Gr(m,n)$, the number of nondegenerate $m$-VRCs in $\mC_G^m(X)$ equals the intersection number of $\mM_G$.
   \end{enumerate}
\end{theorem}

In~\cite[Proposition 6.15]{EPS26}, the authors show that if a positroid has intersection number one, then the unique nondegenerate VRC with generic boundary data $X\in\Gr(m,n)$ admits a representative whose relation coefficients depend rationally on the boundary data.  For higher intersection number, the reconstruction need not be rational.

\section{\texorpdfstring{$\SL(m)$}{SL(m)}-graphs and their positroids}\label{sec:slm-graphs}

Whenever an $\SL(m)$-graph is planar, we can consider the underlying  plabic graph and positroid associated to it.

\begin{definition}
    An \emph{$\SL(m)$-graph} is a bipartite graph $G$ for which there is a multiplicity function $\mult_G:E(G)\longrightarrow\{1,\ldots,m-1\}$  such that $(G,\mult_G)$ is a standard $\SL(m)$-web.  
\end{definition}

Thus, an $\SL(m)$-graph is obtained from a web by forgetting edge multiplicities.  
An $\SL(m)$-graph may support several multiplicity functions.

\begin{lemma}\label{lem:SLm}
   Suppose that $G$ is an $\SL(m)$-graph.  
   Then $n = m(|\mathsf{W}| - |\mathsf{B}^\circ|)$.
\end{lemma}

Write $\bW(G)$ for the webs supported on $G$. 
When this set is a singleton, denote its element by $W(G)$. 
In~\cref{sec:flow} we identify these webs with the relative interior lattice points of a polytope.

Every planar $\SL(m)$-graph becomes a bipartite plabic graph after forgetting the colors of its boundary vertices.  
Thus,
\[
  \{\SL(m)\text{-webs}\}\longrightarrow
  \{\SL(m)\text{-graphs}\}\longrightarrow
  \{\text{plabic graphs}\}.
\]
We call an $\SL(m)$-graph \emph{reduced} if it is reduced as a plabic graph.

\begin{definition}
    The \emph{codimension} of a planar connected $\SL(m)$-graph is $\codim(G)=1-\#\{\text{interior faces of }G\}$. 
\end{definition}

\subsection{Type and reducedness of \texorpdfstring{$\SL(m)$}{SL(m)}-graphs}

We now apply the plabic-graph conventions of~\cref{subsec:positroids} to determine the type of an $\SL(m)$-graph from its web degree and to establish reducedness for trees and graphs with a single cycle.

\begin{lemma}\label[lemma]{lem:slm-perfectly-orientable}
    Every planar $\SL(m)$-graph is perfectly orientable.
\end{lemma}
\begin{proof}
Choose a multiplicity function making $G$ an $\SL(m)$-web and put $x_e=\frac{\mult(e)}{m}$. 
At every interior vertex the incident $x_e$ sum to $1$, while at a boundary vertex the unique incident edge has weight $1/m\leq1$.
Thus, $(x_e)$ is a fractional almost-perfect matching: every interior vertex is saturated and every boundary vertex has capacity at most one. 
Since the bipartite matching polytope is integral, it contains an integral point with the same saturation constraints.  
Hence $G$ has an almost-perfect matching $M$ covering every interior vertex.
Orient the edges of $M$ from black to white and all other edges from white to black.  
Then each interior black vertex has exactly one outgoing edge and each interior white vertex exactly one incoming edge, so this is a perfect orientation.
\end{proof}

We shall use the following criteria for reducedness.

\begin{lemma}\label{lem:tree-plabic-reduced}
    Let $\Gamma$ be an $\SL(m)$-tree.
    The underlying plabic graph of $\Gamma$ is reduced.
\end{lemma}
\begin{proof}
Every leaf is on the boundary: an interior leaf would have to carry an edge of multiplicity $m$.
At an interior vertex the trip rule takes the next edge in cyclic order in the direction prescribed by its color, so a trip never immediately retraces an edge.
In a finite tree such a walk is a simple path and, extended in both directions, ends at two distinct leaves.
Thus there are no round trips, essential self-intersections, or fixed points of the trip permutation.

Two simple paths in a tree intersect in a single path if they meet at all.
Distinct trips traverse each common edge in opposite directions, since a directed edge determines both the preceding and the following steps of its trip.
They therefore encounter their common edges in reverse order, which excludes a bad double crossing.
Postnikov's trip criterion~\cite[Theorem~13.2]{Postnikov} now gives reducedness.
\end{proof}

\begin{proposition}\label[proposition]{prop:unicyclic-reducedness}
    Let $G$ be a planar $\SL(m)$-graph with a single cycle of length at least four.  
    If every interior vertex has degree at least three, then $G$ is reduced as a plabic graph.
\end{proposition}
\begin{proof}
We may and will assume that $G$ is connected, and we let $C$ denote the unique cycle.  Deleting the edges of $C$ leaves a tree rooted at each cycle vertex, and all these trees lie outside $C$.

It follows that a trip using a cycle edge of $C$ intersects $C$ at exactly two consecutive cycle edges.  At either end of these two edges, the trip follows the corresponding rooted tree to a boundary leaf, without backtracking.  Trips that use no cycle edge are simple paths in a tree. Hence every trip is simple with distinct boundary endpoints.

It remains to exclude bad double crossings. If the union of two trips omits a cycle edge, their union is acyclic and the common-path argument of \cref{lem:tree-plabic-reduced} applies.
Otherwise their two-edge portions cover $C$, so $C$ is a square and the portions are complementary.  In this case, a direct check shows that the two trips do not contain a bad double-crossing.  We conclude that $G$ is reduced.
\end{proof}

\begin{proposition}\label[proposition]{prop:type-dn}
    Let $G$ be an $\SL(m)$-graph with $n=dm$ boundary vertices.  
    Regarded as a plabic graph, $G$ has type $(d,n)$.
\end{proposition}
\begin{proof}
Write $|\mathsf{B}^\circ|$ and $|\mathsf{W}|$ for the numbers of interior black and white vertices, respectively.
Choose any multiplicity function making $G$ an $\SL(m)$-web.  
Summing multiplicities over white and black interior vertices gives $m|\mathsf{W}|=\sum_{e\in E_{\rm int}}\mult(e)+n$, and $m|\mathsf{B}^\circ|=\sum_{e\in E_{\rm int}}\mult(e)$. 
Hence $|\mathsf{W}|-|\mathsf{B}^\circ|=d$.

By~\Cref{lem:slm-perfectly-orientable}, choose a perfect orientation $\mathcal O$, and let $k$ be its number of boundary sources.  
Let $q$ be the number of internal edges oriented from black to white.  
Every interior black vertex has one outgoing edge, so $q=|\mathsf{B}^\circ|$.  
Every interior white vertex has one incoming edge, and its incoming edge is either one of these $q$ internal edges or a boundary edge directed from a boundary source.  
Therefore, $|\mathsf{W}|=q+k=|\mathsf{B}^\circ|+k$. Thus, $k=|\mathsf{W}|-|\mathsf{B}^\circ|=d$, as claimed.
\end{proof}

In particular, a plabic graph can be an $\SL(m)$-graph for a unique $m$.

Let $Z:\Gr(k,n)\dashrightarrow\Gr(k,k+m)$ be induced by a generic linear map $Z:\CC^n\to\CC^{k+m}$.

\begin{proposition}\label{prop:codim-projection}
    Let $G$ be a connected planar $\SL(m)$-graph whose underlying plabic graph is reduced, and let $\Pi_G\subset\Gr(k,n)$ be its positroid variety.  
    Then $\codim(G)=km-\dim\Pi_G$. 
    If $Z$ is generically injective on $\Pi_G$, then $\codim(G)=\codim\bigl(Z(\Pi_G)\bigr)$. 
\end{proposition}
\begin{proof}
Let $f$ be the number of all faces of $G$.  
Reducedness gives $f=\dim\Pi_G+1$.  
By~\Cref{prop:type-dn}, $n=km$.  
Since $G$ has $n$ boundary faces, the number of interior faces is $f-n$, and hence $\codim(G)=1-(f-n)=n-\dim\Pi_G=km-\dim\Pi_G$. 
The second statement follows when the projection preserves dimension.
\end{proof}

\section{Flow polytopes and web multiplicities}\label{sec:flow}

In this section, we assume $m\geq3$. We introduce the
flow polytope of an $\SL(m)$-graph and study its
combinatorial properties, with particular emphasis on
trees and unicyclic graphs. We also investigate the
relation between interior lattice points of flow polytopes
and the dual canonical basis.

\subsection{Flow polytopes}

We encode the possible multiplicity functions making an $\SL(m)$-graph $G$ into a web as lattice points of a polytope.

\begin{definition}
  A \emph{flow} on $G$ is a function
$\a:E(G)\to\RR_{\geq0}$, with $a_e=\a(e)$,
satisfying:
    \begin{enumerate}
    \item For an interior vertex $v$, we have $\sum_{v \in e} a(e) = m$.
    \item For a boundary edge $e$, we have $a(e) = 1$.
    \end{enumerate}
    The \emph{flow polytope} $\mP_G \subset \RR^{E(G)}$ of $G$ is the space of all flows on $G$.
\end{definition}

Define the support $\Supp(\a)$ of a flow $\a$ to be
\[
   \Supp(\a):= \{e \in E(G) \mid a(e) > 0 \} \subseteq E(G).
\]

\begin{proposition}
    The flow polytope $\mP_G$ is a lattice polytope.  
    The vertices of $\mP_G$ are the set of flows $\a$ whose support is a forest.  
\end{proposition}
\begin{proof}
After eliminating the boundary edges and negating all the equations for white vertices, we get a system of equations $A \x =\b$ where all the columns of $A$ have exactly one $1$ and one $-1$ and all other entries are zero.  
It is well-known that such matrices are totally unimodular, and it follows that $\mP_G$ is a lattice polytope.

If $\Supp(\a)$ contains a cycle, add and subtract a sufficiently small alternating flow around that cycle. 
This expresses $\a$ as the midpoint of two distinct flows. 
Conversely, suppose that $\Supp(\a)$ is a forest. 
Any convex decomposition of $\a$ uses flows that vanish outside that forest. 
The vertex equations determine such a flow uniquely by leaf induction, so $\a$ is a vertex.
\end{proof}

\begin{proposition}\label{prop:flowdim}
    Suppose that $G$ is an $\SL(m)$-graph and let $F$ be a nonempty face of $\mP_G$. 
    Then the dimension of $F$ is equal to $\beta(\Supp(\a))$ for any point $\a$ in the relative interior of $F$.
    In particular, the flow polytope $\mP_G$ has dimension $\dim(\mP_G) = \beta(G)$, the Betti number of $G$.  
    Thus, if $G$ is a tree, then $\mP_G$ is a single point. 
    If $G$ has a single cycle, then $\mP_G$ is an interval.
\end{proposition}
\begin{proof}
Let $\a$ lie in the relative interior of $F$, and let $H$ be the subgraph with edge set $\Supp(\a)$. 
Orient every edge from black to white. 
A vector $h$ is parallel to $F$ precisely when it vanishes outside $H$ and satisfies the homogeneous flow equations. 
Indeed, for such an $h$, both $\a+\varepsilon h$ and $\a-\varepsilon h$ remain in $F$ for sufficiently small $\varepsilon>0$, since $\a$ is positive on every edge of $H$.

The homogeneous equations say that at each interior vertex its net flow is zero, and at each boundary leaf its value on the unique incident edge is zero. 
Thus the space parallel to $F$ is the cycle space of $H$, of dimension $\beta(H)$. Since $G$ supports a web, $\mP_G$ contains a flow
with full support. Taking $F=\mP_G$ gives
$\dim\mP_G=\beta(G)$.
\end{proof}

The set $\mP_G(\ZZ) = \mP_G \cap \ZZ^{E(G)}$ of lattice points in $\mP_G$ is the set of integer flows.  
Since $G$ supports a web, some flow is positive on every edge.
The relative interior of $\mP_G$ thus consists precisely of the flows with full support. 
Consequently,
\[
  \bW(G)\ \longleftrightarrow\
  \operatorname{relint}(\mP_G)\cap\ZZ^{E(G)}.
\]
A lattice point on the relative boundary is zero on at least one edge and gives a \emph{cut web}.

\subsection{Trees and the \texorpdfstring{$m=3$}{m=3} case}

For a tree, the flow polytope is a point. 
For an arbitrary $\SL(3)$-graph, the flow polytope can have positive dimension, but it still has exactly one relative interior lattice point.

An \emph{$\SL(m)$-tree} is an $\SL(m)$-graph whose underlying graph is a tree.

\begin{proposition}\label[proposition]{prop:rigid-tree}
    The flow polytope of an $\SL(m)$-tree consists of the single lattice point corresponding to its web.
\end{proposition}
\begin{proof}
Follows from~\cref{prop:flowdim}.
\end{proof}

\begin{proposition}\label[proposition]{prop:sl3-rigid}
    For every $\SL(3)$-graph $G$, the all-ones flow is the unique relative interior lattice point of $\mP_G$.
\end{proposition}
\begin{proof}
By standardness, every interior vertex has degree three, and therefore all multiplicities of incident edges are equal to one. 
\end{proof}

\subsection{Interior lattice points and dual canonical basis}

We consider several examples illustrating the relation between interior lattice points of flow polytopes and the dual canonical basis.
We compute web invariants using consistent labelings as in~\cite[Section~5]{FLL19}, and dual canonical basis elements using the recursive algorithm based on quantum straightening and bar invariance described in~\cite[Section~5.2.1]{LOT26}, followed by specialization at $q=1$.
We begin with an $\SL(4)$-hexagon, which was studied in \cite[Table 2, Figure 16]{BCGMMW26}.

\begin{example}\label{ex:benzene}
Let $G$ be the $\SL(4)$-graph in~\Cref{fig:nonrigid-sl4-benzene}.
Every edge leaving the central hexagon has multiplicity one, so at each cycle vertex the two cycle multiplicities sum to $3$.  
They must alternate $1,2,1,2,1,2$ in one of two orders. 
If the upper-right edge has multiplicity $t$, the
multiplicities around the hexagon alternate between
$t$ and $3-t$.
Thus $t$ identifies the flow polytope with $[0,3]$,
whose two interior lattice points correspond to the
web diagrams $W_1(G)$ and $W_2(G)$ shown in
\cref{fig:nonrigid-sl4-benzene}.
\begingroup
\newcommand{\drawbenzene}[2]{%
\begin{tikzpicture}[compact graph=2.25]
    \draw[diskedge] (0,0) circle (2.25);
    \foreach \lab/\ang in {12/90,1/60,2/30,3/0,4/-30,5/-60,6/-90,7/-120,8/-150,9/180,10/150,11/120}{
        \node[boundary,label={[graph label]\ang:$\lab$}] (b\lab) at (\ang:2.25) {};
    }
    \node[blackv] (t)   at (90:0.88) {};
    \node[whitev] (ur)  at (30:0.88) {};
    \node[blackv] (lr)  at (-30:0.88) {};
    \node[whitev] (bot) at (-90:0.88) {};
    \node[blackv] (ll)  at (-150:0.88) {};
    \node[whitev] (ul)  at (150:0.88) {};
    \node[whitev] (ot)  at (90:1.50) {};
    \node[whitev] (orr) at (-30:1.50) {};
    \node[whitev] (ol)  at (-150:1.50) {};
    \draw[webedge] (t)--(ot);
    \draw[webedge] (ot)--(b11); \draw[webedge] (ot)--(b12); \draw[webedge] (ot)--(b1);
    \draw[webedge] (ur)--(b2);
    \draw[webedge] (lr)--(orr);
    \draw[webedge] (orr)--(b3); \draw[webedge] (orr)--(b4); \draw[webedge] (orr)--(b5);
    \draw[webedge] (bot)--(b6);
    \draw[webedge] (ll)--(ol);
    \draw[webedge] (ol)--(b7); \draw[webedge] (ol)--(b8); \draw[webedge] (ol)--(b9);
    \draw[webedge] (ul)--(b10);
    \ifcase#1
        \draw[webedge] (t)--(ur)--(lr)--(bot)--(ll)--(ul)--(t);
    \or
        \draw[doubleedge] (t)--(ur); \draw[webedge] (ur)--(lr);
        \draw[doubleedge] (lr)--(bot); \draw[webedge] (bot)--(ll);
        \draw[doubleedge] (ll)--(ul); \draw[webedge] (ul)--(t);
    \or
        \draw[webedge] (t)--(ur); \draw[doubleedge] (ur)--(lr);
        \draw[webedge] (lr)--(bot); \draw[doubleedge] (bot)--(ll);
        \draw[webedge] (ll)--(ul); \draw[doubleedge] (ul)--(t);
    \fi
    \node[anchor=north] at ([yshift=-3pt]current bounding box.south) {\strut#2};
\end{tikzpicture}}
\begin{figure}[ht]
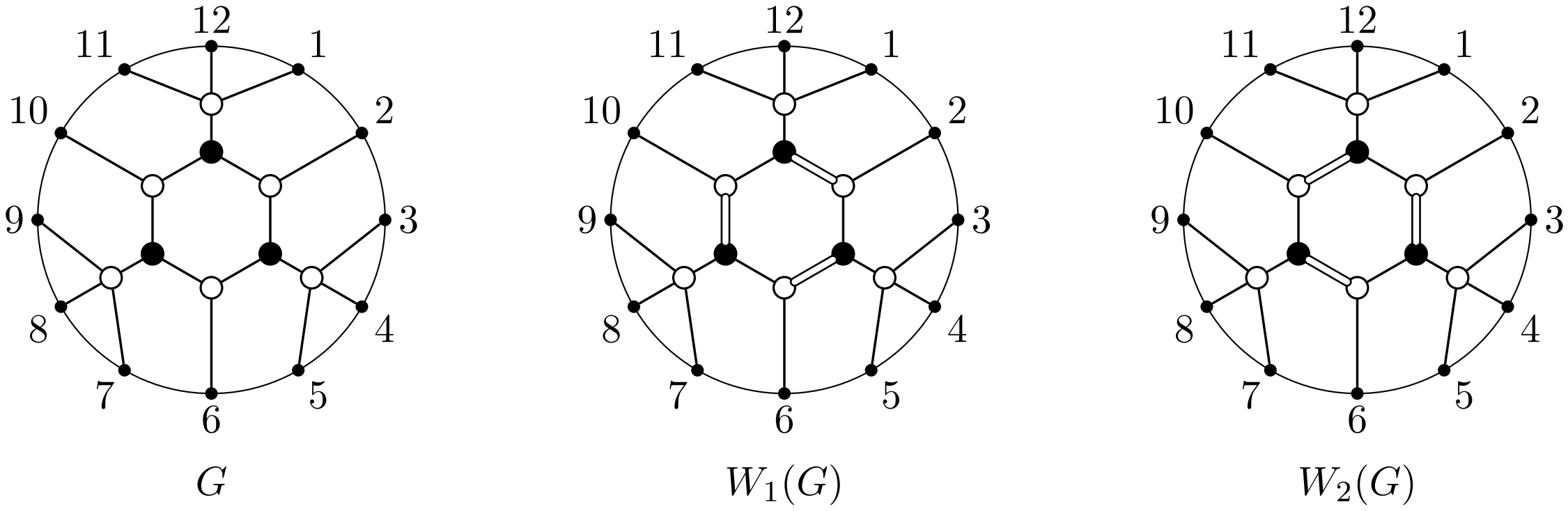

\centering
\begin{minipage}{0.32\textwidth}\centering\drawbenzene{0}{$G$}\end{minipage}\hfill
\begin{minipage}{0.32\textwidth}\centering\drawbenzene{1}{$W_1(G)$}\end{minipage}\hfill
\begin{minipage}{0.32\textwidth}\centering\drawbenzene{2}{$W_2(G)$}\end{minipage}
\caption{The two interior lattice points of the flow interval give the two benzene webs.  Double
lines have multiplicity $2$, all other edges have multiplicity $1$.}\label{fig:nonrigid-sl4-benzene}
\end{figure}
\endgroup

Expanding in the dual canonical basis gives
\[
    [W_1(G)]=b_0+b_1,\qquad [W_2(G)]=b_0+b_2,
\]
where $b_0,b_1,b_2$ are distinct basis elements. More precisely, $b_i=\ch(T_i)$ for $i=0,1,2$,
where the tableaux, written in column notation, are
\[
\begin{aligned}
T_0&=(1,4,5,9\mid 2,6,8,10\mid 3,7,11,12),\\
T_1&=(1,2,5,6\mid 3,4,9,10\mid 7,8,11,12),\\
T_2&=(1,3,4,5\mid 2,7,8,9\mid 6,10,11,12),
\end{aligned}
\]
where we write tableaux in column notation
$(C_1\mid\cdots\mid C_d)$, where each $C_i$ lists
the entries of the $i$th column from top to bottom,
and the columns are ordered from left to right.
Thus neither web invariant is itself a basis element, but the two expansions share the summand $b_0$.
Here $b_1$ and $b_2$ are the Pl\"ucker monomials  $\Delta_{1,2,11,12}\Delta_{3,4,5,6}\Delta_{7,8,9,10}$ and $\Delta_{1,10,11,12}\Delta_{2,3,4,5}\Delta_{6,7,8,9}$ respectively.
Note that these are also equal to the web invariants associated to the cut webs corresponding to the two vertices of the flow polytope of $G$. 
\end{example} 

We next consider two $\SL(5)$-graphs with the same cycle length, but whose flow intervals have different lattice lengths.

\begin{example}\label{ex:nonrigid-sl5}
The $\SL(5)$-graph $G_1$ in~\Cref{fig:nonrigid-sl5} admits the two displayed multiplicity functions, giving two distinct interior lattice points of $\mP_{G_1}$. 
The vertex-sum constraints force the three displayed multiplicity-$3$ edges in the graph $G_2$ in~\Cref{fig:rigid-sl5} and hence determine all remaining multiplicities, so $\mP_{G_2}$ has just one interior lattice point.

The web invariants $[W_1(G_1)]$, $[W_2(G_1)]$, and
$[W(G_2)]$ belong to the dual canonical basis up to sign.
More precisely,
\[
    [W_1(G_1)]=\ch(T_1),\quad
    [W_2(G_1)]=\ch(T_2),\quad
    [W(G_2)]=-\ch(T_3),
\]
where
\[
\begin{aligned}
T_1&=(1,2,3,5,8\mid 4,7,9,10,13\mid 6,11,12,14,15),\\
T_2&=(1,2,3,7,8\mid 4,5,10,12,13\mid 6,9,11,14,15),\\
T_3&=(1,2,3,5,10\mid 4,6,7,8,13\mid 9,11,12,14,15).
\end{aligned}
\]
\begingroup
\tikzset{
  wide-doubleedge/.style={draw,double=white,double distance=3.4pt,line width=0.50pt,line cap=round}
}
\newcommand{\tripleedge}[2]{%
  \draw[wide-doubleedge] (#1)--(#2);
  \draw[webedge] (#1)--(#2);
}
\newcommand{\drawfifteenboundary}{%
  \draw[diskedge] (0,0) circle (2.30);
  \foreach \lab/\ang in {
    1/165,2/141,3/117,4/93,5/69,
    6/45,7/21,8/-3,9/-27,10/-51,
    11/-75,12/-99,13/-123,14/-147,15/-171
  }{
    \node[boundary,label={[graph label]\ang:$\lab$}]
      (b\lab) at (\ang:2.30) {};
  }
}
\newcommand{\drawGone}[2]{%
\begin{tikzpicture}[compact graph=2.30]
  \drawfifteenboundary
  \node[blackv] (P1) at (141:0.82) {};
  \node[whitev] (B)  at (81:0.82) {};
  \node[blackv] (P2) at (21:0.82) {};
  \node[whitev] (E)  at (-39:0.82) {};
  \node[blackv] (P3) at (-99:0.82) {};
  \node[whitev] (C)  at (-159:0.82) {};
  \node[whitev] (A) at (141:1.38) {};
  \node[whitev] (D) at (21:1.38) {};
  \node[whitev] (F) at (-99:1.38) {};
  \foreach \i in {1,2,3}{\draw[webedge] (A)--(b\i);}
  \foreach \i in {4,5}{\draw[webedge] (B)--(b\i);}
  \foreach \i in {6,7,8}{\draw[webedge] (D)--(b\i);}
  \foreach \i in {9,10}{\draw[webedge] (E)--(b\i);}
  \foreach \i in {11,12,13}{\draw[webedge] (F)--(b\i);}
  \foreach \i in {14,15}{\draw[webedge] (C)--(b\i);}
  \ifcase#1
    \draw[webedge] (P1)--(A); \draw[webedge] (P2)--(D); \draw[webedge] (P3)--(F);
    \draw[webedge] (P1)--(B)--(P2)--(E)--(P3)--(C)--(P1);
  \or
    \draw[doubleedge] (P1)--(A); \draw[doubleedge] (P2)--(D); \draw[doubleedge] (P3)--(F);
    \draw[doubleedge] (P1)--(B); \draw[webedge] (B)--(P2);
    \draw[doubleedge] (P2)--(E); \draw[webedge] (E)--(P3);
    \draw[doubleedge] (P3)--(C); \draw[webedge] (C)--(P1);
  \or
    \draw[doubleedge] (P1)--(A); \draw[doubleedge] (P2)--(D); \draw[doubleedge] (P3)--(F);
    \draw[webedge] (P1)--(B); \draw[doubleedge] (B)--(P2);
    \draw[webedge] (P2)--(E); \draw[doubleedge] (E)--(P3);
    \draw[webedge] (P3)--(C); \draw[doubleedge] (C)--(P1);
  \fi
  \node[anchor=north] at ([yshift=-3pt]current bounding box.south) {\strut#2};
\end{tikzpicture}}

\begin{figure}[htbp]
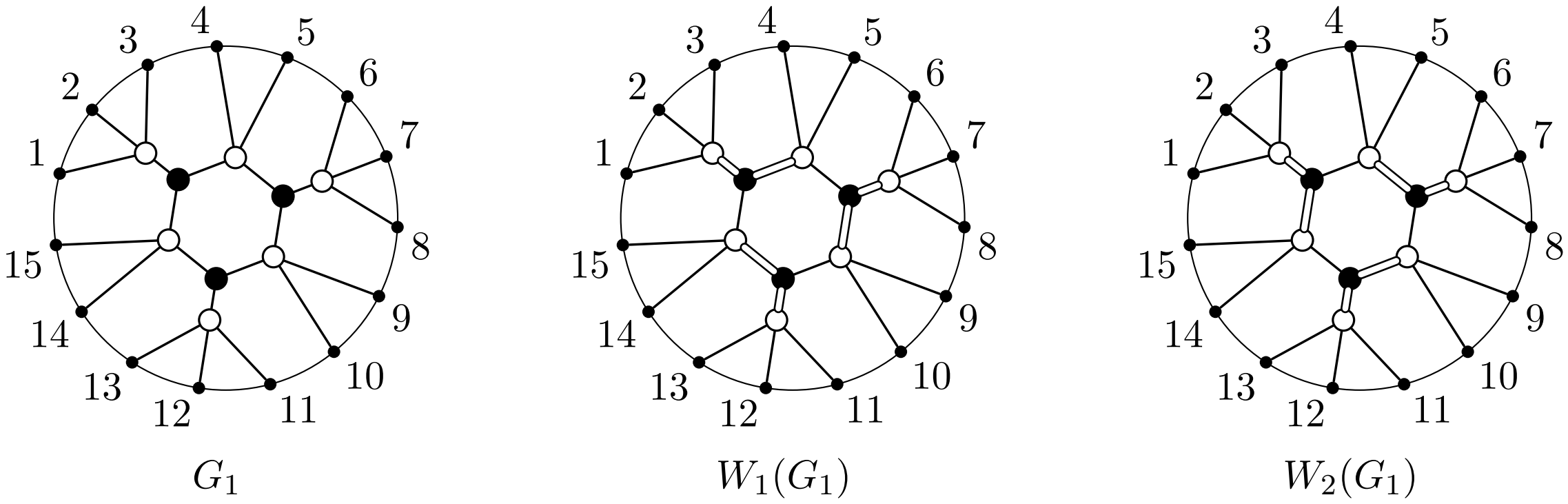

\centering
\begin{minipage}{0.32\textwidth}\centering\drawGone{0}{$G_1$}\end{minipage}\hfill
\begin{minipage}{0.32\textwidth}\centering\drawGone{1}{$W_1(G_1)$}\end{minipage}\hfill
\begin{minipage}{0.32\textwidth}\centering\drawGone{2}{$W_2(G_1)$}\end{minipage}
\caption{An $\SL(5)$-graph with two distinct interior lattice flows.  Double edges have multiplicity
$2$, all other edges have multiplicity $1$.}\label{fig:nonrigid-sl5}
\end{figure}
\newcommand{\drawGtwo}[2]{%
\begin{tikzpicture}[compact graph=2.30]
  \drawfifteenboundary
  \node[whitev] (A)    at (141:0.82) {};
  \node[blackv] (Ptop) at (81:0.82) {};
  \node[whitev] (C)    at (21:0.82) {};
  \node[blackv] (Pr)   at (-39:0.82) {};
  \node[whitev] (E)    at (-99:0.82) {};
  \node[blackv] (Pl)   at (-159:0.82) {};
  \node[whitev] (B) at (81:1.38) {};
  \node[whitev] (F) at (-39:1.38) {};
  \node[whitev] (D) at (-159:1.38) {};
  \foreach \i in {1,2,3}{\draw[webedge] (A)--(b\i);}
  \foreach \i in {4,5}{\draw[webedge] (B)--(b\i);}
  \foreach \i in {6,7,8}{\draw[webedge] (C)--(b\i);}
  \foreach \i in {9,10}{\draw[webedge] (F)--(b\i);}
  \foreach \i in {11,12,13}{\draw[webedge] (E)--(b\i);}
  \foreach \i in {14,15}{\draw[webedge] (D)--(b\i);}
  \draw[webedge] (A)--(Ptop)--(C)--(Pr)--(E)--(Pl)--(A);
  \ifcase#1
    \draw[webedge] (Ptop)--(B); \draw[webedge] (Pr)--(F); \draw[webedge] (Pl)--(D);
  \or
    \tripleedge{Ptop}{B} \tripleedge{Pr}{F} \tripleedge{Pl}{D}
  \fi
  \node[anchor=north] at ([yshift=-3pt]current bounding box.south) {\strut#2};
\end{tikzpicture}}
\begin{figure}[htbp]
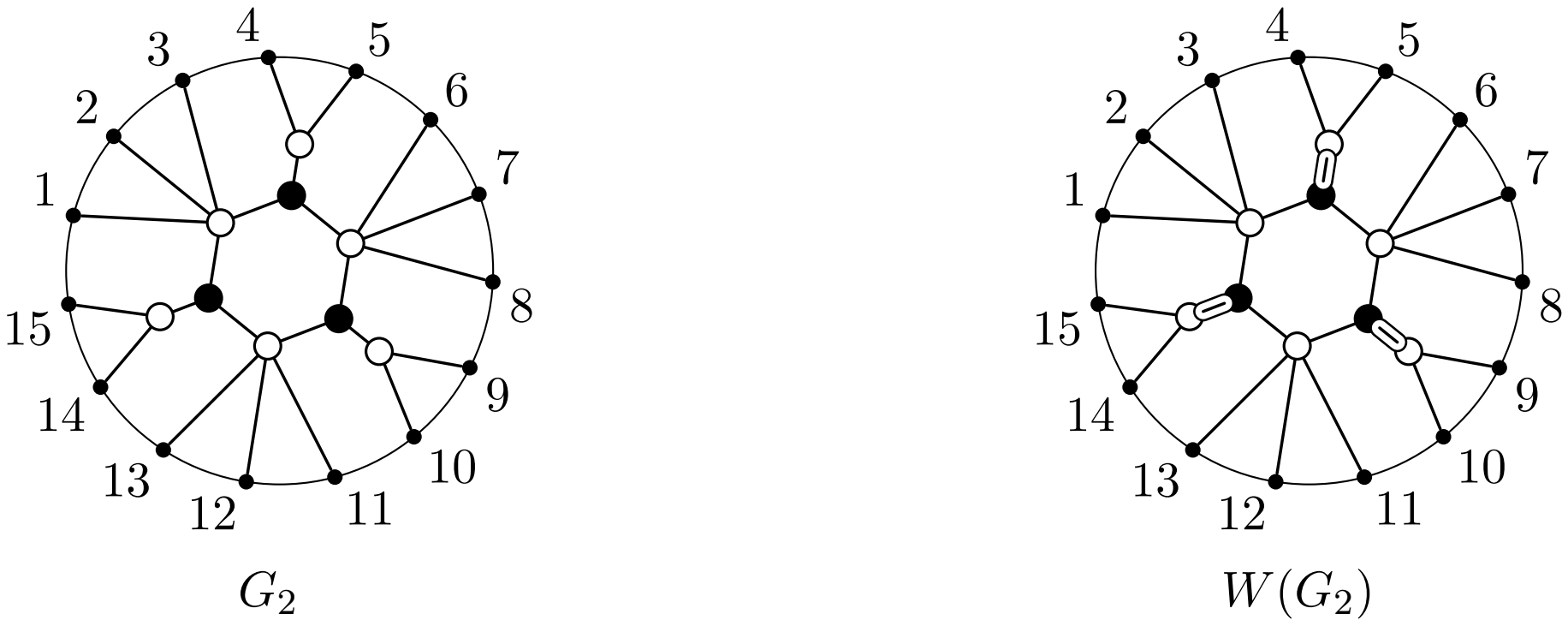

\centering
\begin{minipage}{0.42\textwidth}\centering\drawGtwo{0}{$G_2$}\end{minipage}
\hspace{0.06\textwidth}
\begin{minipage}{0.42\textwidth}\centering\drawGtwo{1}{$W(G_2)$}\end{minipage}
\caption{An $\SL(5)$-graph and the web at the unique interior lattice point of its flow interval.  Triple edges have
multiplicity $3$, all other edges have multiplicity $1$.}\label{fig:rigid-sl5}
\end{figure}
\endgroup
Note that the $\SL(4)$-hexagon $G$ from~\cref{ex:benzene} and the $\SL(5)$-graph $G_1$ have lattice equivalent flow polytopes.
However, for $G_1$, both interior lattice points give dual canonical basis elements, while for the hexagon $G$, each gives a sum of two basis elements.
\end{example}

In general, the assumption that the flow polytope of an $\SL(m)$-graph $G$ has a unique relative interior lattice point is not enough to guarantee that the corresponding web invariant belongs to the dual
canonical basis up to sign.
To obtain a non-elliptic example with all boundary vertices black, start with an alternating hexagon. 
Attach one black boundary leaf to each white cycle vertex. 
At each black cycle vertex attach a white vertex bearing two black boundary leaves. 
The resulting web $H$ has nine black leaves and a single internal face.
Let $W=\operatorname{Thick}_2(H)$ be Lamberti's fully unclasped $2$-thickening~\cite[\S\S3.2 and~6.1]{L20}. 
The graph $W$ is a standard $\SL(3)$-web with eighteen black boundary leaves.
In Lamberti's normalization, both $[B(H)]$ and $[W]-[B(H)]$ are dual canonical basis elements, where $B(H)$ is her coefficient web~\cite[\S6.1]{L20}. 
Hence, $[W]$ has two dual canonical summands up to the overall web sign, while its flow polytope has a unique relative interior lattice point by \cref{prop:sl3-rigid}.

Even for unicyclic $\SL(m)$-graphs with fixed $m$,
the flow interval alone does not determine whether
the corresponding web invariants belong to the dual
canonical basis up to sign.
For $m=3$, every such flow interval has lattice length two by \cref{prop:sl3-rigid,prop:unicyclic-rigid}.
If the cycle has at least six edges, the web is non-elliptic with a single internal face, so its invariant is dual canonical up to sign by Lamberti's single-face result~\cite[\S6.1]{L20}.
This applies, for instance, to the hexagon in \cref{ex:unicyclic-hexagon-attached}.
For the square in \cref{fig:gr36-square-web}, the two terms in the $\SL(3)$ square relation give
\[
    [W]=-\bigl(\Delta_{123}\Delta_{456}+\Delta_{126}\Delta_{345}\bigr).
\]
The two products are distinct monomials in frozen Pl\"ucker coordinates and hence are distinct dual canonical basis elements.
The common sign follows by evaluating on the boundary word $123123$, which has two consistent labelings and sign $-1$.

\begin{question} 
    Which $\SL(m)$-web diagrams have invariants that belong
    to the dual canonical basis up to sign?
    In particular, for a unicyclic web graph $G$ with $m\geq4$,
    can one characterize, in terms of the edge multiplicities
    along the cycle and the attached trees, the relative
    interior lattice points $\a$ of $\mP_G$ for which
    $[W_\a]$ belongs to the dual canonical basis up to sign?
\end{question}

\subsection{The length of a unicyclic flow interval}

Let $G$ be a unicyclic $\SL(m)$-graph with unique
cycle $C$, and let $M_0,M_1$ be the two perfect
matchings of $C$.
Fix $W\in\bW(G)$ and write
$a_j=\min_{e\in M_j}\mult_W(e)$ for $j=0,1$.

\begin{proposition}\label[proposition]{prop:unicyclic-rigid}
    The flow polytope $\mP_G$ is lattice equivalent to $[-a_0,a_1]$.
    It has $a_0+a_1-1$ interior lattice points. 
    In particular, it has exactly one if and only if each matching contains an edge of multiplicity one in $W$.
\end{proposition}
\begin{proof}
The difference of two flows vanishes off $C$ by pruning the attached trees. 
On $C$ the vertex equations force the difference to alternate between $t$ on $M_0$ and $-t$ on $M_1$.
Adding this difference to the flow of $W$ preserves nonnegativity exactly for $-a_0\le t\le a_1$.
Since a single edge coordinate changes by $t$, the resulting flow is integral exactly for $t\in\ZZ$.
\end{proof}

\section{The vector-relation Laplacian}\label{sec:Laplacian}

In this section, we introduce the vector-relation Laplacian of an $\SL(m)$-graph $G$ and show that its determinant is a generating function for the web invariants indexed by the lattice points of $\mP_G$.

\subsection{Spectral determinant}
For a given connected $\SL(m)$-graph $G$, we define a variation of the usual Laplacian matrix of a graph. 

Let $v_1,v_2,\ldots,v_n \in V = \CC^m$ denote the boundary vectors.
Choose a spanning tree $T\subset G$.  
Let $\beta = \beta(G)$ and $c_1,\ldots,c_\beta$ be the \emph{chord edges} in $G \setminus T$. 
Note that, by assumption, chord edges are not boundary edges.  
Assign coordinates $\mathbf z=(z_1,\ldots,z_\beta)\in{(\CC^*)}^\beta$ to the chord edges, and denote by $\z^e$ the monomial in $\z$ assigned to each edge.  
For example, if $e \in E(T)$, then $\z^e = 1$.
Define $\mL_G(\z): \left(\bigoplus_{b\in \mathsf{B}^\circ(G)} V \right) \oplus \CC^n  \to \bigoplus_{w\in \mathsf{W}(G)}V$ by
\[
   (\mL_G(\mathbf z)(\x, \alpha))_w
   =\sum_{e=(b,w) \mid b \in \mathsf{B}^\circ} \sigma_e \z^e x_b + \sum_{e = (i,w) \mid i \in [n]} \sigma_i \alpha_i v_i,
\]
where $\sigma_e\in\{1,-1\}$ is a sign assigned
to each edge $e$, and $\sigma_i$ denotes the sign
of the boundary edge incident to $i$.
The signs will be specified below.
By~\cref{lem:SLm}, $\mL_G(\z)$ is a linear transformation between
vector spaces of the same dimension.

\begin{proposition}\label{prop:kernelL}
    There is a canonical bijection between gauge equivalence classes of $m$-VRCs on $G$ with the prescribed boundary vectors and all edge coefficients nonzero, and pairs $(\z,\ell)$ where $\z\in(\CC^*)^\beta$ and $\ell$ is a line in $\ker\mL_G(\z)$ whose nonzero vectors satisfy $\alpha_i \ne 0$ for all $i$.
\end{proposition}
\begin{proof}
Let $E^0(G)$ denote the non-boundary edges.  
Given a vector-relation configuration $(\v,\r)$ such that $r_e \neq 0$ for all $e \in E(G)$, we may use gauge equivalences to set all coefficients $r_e = \sigma_e$ for $e \in E^0(T)$.  
By Euler's formula, this leaves a one-dimensional gauge redundancy.

For each chord $c_i$, set $z_i=r_{c_i}/\sigma_{c_i}$.
For the boundary edge $e_j$ incident to vertex $j$, set $r_{e_j}= \alpha_j\sigma_j$.
Writing $\x$ for the tuple of interior vectors, this gives a point $(\x,\alpha)$ in the domain of $\mL_G(\z)$.  
The relations at white interior vertices imply that this point is in the kernel of $\mL_G(\z)$. 
Replacing $(\x,\alpha)$ by a scalar multiple corresponds to the remaining one-dimensional gauge redundancy.
\end{proof}

Recall that $\mP_G(\ZZ)$ denotes the set of lattice points of $\mP_G$.
For each $\a\in\mP_G(\ZZ)$, let $W_\a$ be the edge-weighted graph obtained from $G$ by retaining the edges $e$ with $a_e>0$ and assigning each such edge multiplicity $a_e$.
If $\a$ has full support, then $W_\a \in \bW(G)$.
Otherwise, we call $W_\a$ a \emph{cut web} and define its invariant $[W_\a]$ by the consistent-labeling rule of \cref{def:web}.
We use the web expansion to fix the overall sign of the \emph{spectral determinant} $D_G(\z)$ for every choice of chords.

\begin{theorem}\label{thm:maindet}
    There is a choice of edge signs $\sigma_e$ and an overall sign $\varepsilon\in\{1,-1\}$ such that
    \[
        \varepsilon\det\mL_G(\z) =: D_G(\z) = \sum_{\a \in \mP_G(\ZZ)} [W_\a] \z^\a,
    \]
    where $\z^\a := \prod_{i=1}^\beta z_i^{a_{c_i}}$.
\end{theorem}

The proof is given in~\cref{sec:signs}.  
The signs are the same as the ones in Kasteleyn theory.

\begin{example}\label{ex:spectral-gr36-tree}
Let $G$ be the tree in~\cref{fig:gr36-degree2-web-intro}. 
Its unique interior black vertex $b$ is adjacent to three white vertices $w_{12},w_{34},w_{56}$, whose boundary neighbors are $(1,2)$, $(3,4)$, and $(5,6)$, respectively.
With all edge signs positive, the three projections of $\mL_G$ to $V$ are given by
\[
    x_b+\alpha_1v_1+\alpha_2v_2,\qquad
    x_b+\alpha_3v_3+\alpha_4v_4,\qquad
    x_b+\alpha_5v_5+\alpha_6v_6.
\]
Write $\lambda_{ij}\in V^*$ for the covector $x \mapsto \det(v_i,v_j,x)$. 
Expanding the determinant in the six boundary columns gives
\[
    D_G =\det \begin{pmatrix} \lambda_{12}\\\lambda_{34}\\\lambda_{56} \end{pmatrix}
    =\Delta_{134}\Delta_{256}-\Delta_{234}\Delta_{156}
    =[W(G)].
\]
Here and below $\Delta_I$ is taken on the boundary columns indexed by $I$ in increasing order. 
Recall that since $G$ is a tree, $\mP_G$ consists of a single point. 
The displayed determinant is the Chow--Lam form of the positroid defined by $G$, by~\cref{thm:maintree}.
\end{example}

\begin{example}\label{ex:spectral-sl4-square}
Let $G$ be the graph underlying the four-mass-box web of \cref{fig:intro-four-pairs}.
To compute its spectral polynomial, denote the upper and lower interior black vertices by $b_1,b_2$, the right and left white vertices by $w_1,w_2$, and the white vertices adjacent to boundary pairs $\{1,2\}$ and $\{5,6\}$ by $u_1,u_2$, respectively.
The unique interior lattice point of $\mP_G$ assigns multiplicity $2$ to $b_i u_i$ and multiplicity $1$ to every other edge.

Take $c_1=b_1w_2$ and write $z=z_1$. 
A flow $\a(t)$ in $\mP_G$ is determined by $t=a_{c_1}$:
\[
a_{b_1w_2}=a_{b_2w_1}=t,\qquad
a_{b_1w_1}=a_{b_2w_2}=2-t,\qquad 0\le t\le2.
\]
Thus, $\a(1)$ gives $W(G)$ and the two endpoints give cut webs.
Use a minus sign on $c_1$ and plus signs on the other edges.
The equations at $u_1$ and $u_2$ restrict $x_{b_1}$ and $x_{b_2}$ to $\sp(v_1,v_2)$ and $\sp(v_5,v_6)$, respectively. 
The remaining equations, after eliminating the boundary columns at $w_1$ and $w_2$, are the projections of $x_{b_1}+x_{b_2}$ and $x_{b_2}-zx_{b_1}$ to $V/\sp(v_3,v_4)$ and $V/\sp(v_7,v_8)$, respectively.
Use the volume forms $(\overline x,\overline y) \mapsto \det(v_3,v_4,x,y)$ and $(\overline x,\overline y) \mapsto \det(v_7,v_8,x,y)$ on the two quotients. 
Expansion by the first pair of rows gives, with the global sign normalized as in~\cref{thm:maindet},
\begin{align*}
    D_G(z) &=\Delta_{1234}\Delta_{5678}+[W(G)]z
      +\Delta_{1278}\Delta_{3456}z^2, \text{ with}\\
    [W(G)] &=\Delta_{1345}\Delta_{2678}-\Delta_{1346}\Delta_{2578}-\Delta_{2345}\Delta_{1678}+\Delta_{2346}\Delta_{1578}.
\end{align*}
\end{example}

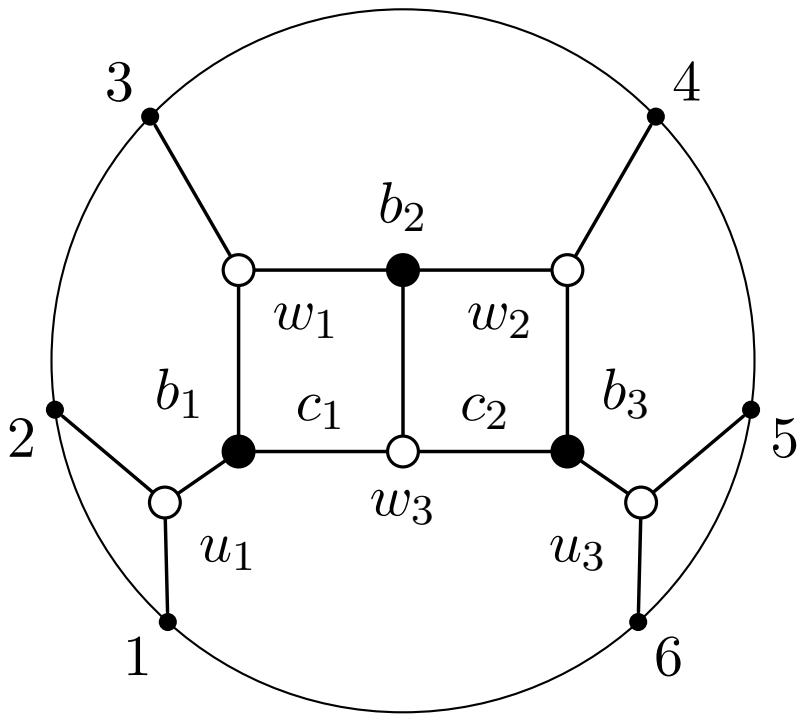
\begin{figure}[htbp]
\tikzset{spectral graph/.style={graph layout,
  execute at begin picture={\path[use as bounding box] (-2.85,-2.85) rectangle (2.85,2.85);
    \draw[diskedge] (0,0) circle (\largeGraphRadius);}}}
\centering

\begin{minipage}[b]{.48\linewidth}
\centering
\begin{tikzpicture}[spectral graph]

  \foreach \i/\ang in {1/228,2/188,3/136,4/44,5/-8,6/-48}
    \node[boundary,label={[graph label]\ang:$\i$}] (p\i) at (\ang:\largeGraphRadius) {};

  \begin{scope}[scale=.75]
    \node[blackv,label=above left:$b_1$]  (b1) at (-1.45,-0.8) {};
    \node[whitev,label=below right:$w_1$] (w1) at (-1.45, 0.8) {};
    \node[blackv,label=above:$b_2$]       (b2) at ( 0,    0.8) {};
    \node[whitev,label=below left:$w_2$]  (w2) at ( 1.45, 0.8) {};
    \node[blackv,label=above right:$b_3$] (b3) at ( 1.45,-0.8) {};
    \node[whitev,label=below:$w_3$]       (w3) at ( 0,   -0.8) {};

    \node[whitev,label=below right:$u_1$] (u1) at (-2.1,-1.25) {};
    \node[whitev,label=below left:$u_3$]  (u3) at ( 2.1,-1.25) {};

    \draw[webedge] (b1)--(w1)--(b2)--(w2)--(b3) (b2)--(w3);
    \draw[webedge] (b1)--node[above] {$c_1$} (w3)
                      --node[above] {$c_2$} (b3);
    \draw[webedge] (b1)--(u1)
                (b3)-- (u3);
    \draw[webedge] (p1)--(u1)--(p2) (p3)--(w1) (p4)--(w2)
                (p5)--(u3)--(p6);
  \end{scope}
\end{tikzpicture}
\caption{The $\SL(3)$-graph of \Cref{ex:spectral-two-squares}.} \label{fig:twosquares}
\end{minipage}
\end{figure}

\begin{example}\label{ex:spectral-two-squares}
Let $m=3$ and consider the $\SL(3)$-graph of \Cref{fig:twosquares}. 
Choose chords $c_1=(b_1,w_3)$ and $c_2=(b_3,w_3)$. 
The chord coordinates $(s,t)=(a_{c_1},a_{c_2})$ identify $\mP_G$ with
\[
\mP_G = \{(s,t) \mid 0\le s\le2,\qquad 0\le t\le2,\qquad s+t\le3\}.
\]
In particular, $(1,1)$ is the unique interior lattice point.

Use minus signs on $c_1,c_2$ and plus signs on the other edges.
The equation at $w_3$ gives $x_{b_2}=z_1x_{b_1}+z_2x_{b_3}$.
The equations at $u_1,u_3$ restrict $x_{b_1}$ and $x_{b_3}$ to $\sp(v_1,v_2)$ and $\sp(v_5,v_6)$. 
After eliminating $x_{b_2}$ and the boundary columns at $w_1,w_2$, the remaining map is
\[
    (x_{b_1},x_{b_3}) \longmapsto
    \begin{pmatrix}
     (1+z_1)x_{b_1}+z_2x_{b_3}\pmod{\sp(v_3)}\\
     z_1x_{b_1}+(1+z_2)x_{b_3}\pmod{\sp(v_4)}
    \end{pmatrix}.
\]
Put $P=\Delta_{123}\Delta_{456}$ and $Q=\Delta_{124}\Delta_{356}$.
Use the volume forms on the quotients induced by $v_3$ and $v_4$.
With $S=(1+z_1)(1+z_2)$ and $U=z_1z_2$, expansion by the first pair of rows gives $PS^2+RSU+QU^2$ for some mixed coefficient $R$.
The coefficient of $z_1^2z_2^2$ vanishes, since $(2,2)\notin\mP_G$.
Hence $R=-P-Q$. 
With the global sign normalized as in~\cref{thm:maindet}, we obtain
\begin{align*}
D_G(\z)
&=-(S-U)(PS-QU)\\
&=-(1+z_1+z_2)
   \bigl(P(1+z_1+z_2)+(P-Q)z_1z_2\bigr).
\end{align*}
To fix the sign, the cut web at $(0,0)$ has one consistent labeling on the boundary word $123123$, which has sign $-1$. 
At this flow the isolated edge $b_2w_3$ has multiplicity three and necessarily carries the full label $[3]$. 
The coefficient of $z_1z_2$ is $[W(G)]=Q-3P$.

Suppose $v_3$ and $v_4$ are linearly independent. 
On the locus $1+z_1+z_2=0$ in the spectral torus, the equations at $w_1$ and $w_2$ force $x_{b_3}-x_{b_1}$ to belong to both $\sp(v_3)$ and $\sp(v_4)$.
Thus $x_{b_1}=x_{b_3}$ and $\alpha_3=\alpha_4=0$. 
This factor of $D_G(\z)$ therefore contributes no kernel line satisfying the boundary-coefficient condition in~\cref{prop:kernelL}.

Note that the plabic graph in \Cref{fig:twosquares} is not reduced.
\end{example}

\subsection{Invariance}

Consider the homology $H_1(G,\ZZ)$ and cohomology $H^1(G,\ZZ)$.  
The chord edges $c_1,\ldots,c_\beta$ determine a basis $\kappa_1,\ldots,\kappa_\beta$ of the cohomology $H^1(G,\ZZ)$. 
Namely, for a $1$-cycle $\gamma \in H_1(G,\ZZ)$, the coefficient of $c_i$ in $\gamma$ is given by the pairing $(\kappa_i,\gamma)$.  
Let $\TT$ denote the torus with character group $H_1(G,\ZZ)$.  
The basis $\kappa_1,\ldots,\kappa_\beta$ identifies $\TT$ with ${(\CC^*)}^\beta$.
For $\gamma\in H_1(G,\ZZ)$, the corresponding character of $\TT$ is given by 
\[(z_1,\ldots,z_\beta) \mapsto \z^\gamma:= z_1^{(\kappa_1,\gamma)}\cdots z_\beta^{(\kappa_\beta,\gamma)}.\] 

A flow $\a$ can be viewed as a $1$-chain $\gamma_\a := \sum_{e \in E(G)} a_e [e]$ where edges $e$ are oriented from black vertex to white vertex.  
If $\a$ and $\a'$ are two integer flows then the difference $\gamma_{\a-\a'} = \gamma_{\a} - \gamma_{\a'}$ is a $1$-cycle, representing a point in $H_1(G, \ZZ)$.  
Thus, for a chosen integral flow $\a^0$,
\[
   \z^{-\a^0} D_G(\z) =  
   \sum_{\a \in \mP_G(\ZZ)} [W_\a] \z^{\a-\a^0} = 
   \sum_{\a \in \mP_G(\ZZ)} [W_\a] \z^{\gamma_{\a-\a^0}} 
\]
can be viewed as a finite linear combination of characters of $\TT$.  

\begin{proposition}
   As a function on $\TT$, the expression $\z^{-\a^0} D_G(\z)$ does not depend on the choice of chord edges.
\end{proposition}
\begin{proof}
   A different choice of chord edges corresponds to a different choice of basis of $H^1(G,\ZZ)$.  
   The function on $\TT$ itself is unchanged.
\end{proof}

\begin{example}
In~\cref{ex:spectral-sl4-square}, let $T'$ be the spanning tree with complementary chord $c'_1=b_1w_1$, and write $z'$ for its coordinate.
Using the same global sign normalization, the determinants for $T$ and $T'$ satisfy
\[
    D_{G,T'}(z')=(z')^2D_{G,T}\bigl((z')^{-1}\bigr),
\]
because $a_{c'_1}=2-a_{c_1}$. 
With reference flow $\a^0=\a(1)$, the two Laurent polynomials $z^{-1}D_{G,T}(z)$ and $(z')^{-1}D_{G,T'}(z')$ agree under the change of torus coordinates $z'=z^{-1}$.
\end{example}

\section{Tree Chow--Lam forms and dual canonical bases}\label{sec:trees}

We identify the Chow--Lam form of a tree positroid variety with its web invariant and show that, in the cases of \cref{thm:dual-canonical-sphericoid-tree}, this invariant is a dual canonical basis element up to sign.

\subsection{The Chow--Lam form of a tree}
For trees, the determinant formula of~\cref{thm:maindet} specializes to a single web invariant. 
Indeed, the flow polytope of an $\SL(m)$-tree $\Gamma$ consists of one point, corresponding to its unique web $W(\Gamma)$. 
Moreover, $\beta(\Gamma)=0$, so there are no spectral parameters. 
Consequently,
\[
  \det\mL_\Gamma=\pm[W(\Gamma)].
\]
Thus, the web invariant has a determinantal expression, and its vanishing is equivalent to the existence of a nonzero kernel vector of $\mL_\Gamma$.

\begin{theorem}\label{thm:maintree}
    Let $\Gamma$ be an $\SL(m)$-tree with $m\ge3$, $d\ge2$, and $n=dm$, and let $W(\Gamma)$ denote the unique $\SL(m)$-web $W$ with underlying graph $\Gamma$.  
    The Chow--Lam form is, up to a scalar, the web invariant $\mathrm{CL}_{\Pi_\Gamma} = [W(\Gamma)]\in\CC[\Gr(m,n)]$ and has Pl\"ucker degree $d$.

    Moreover, $V([W(\Gamma)])\subseteq\Gr(m,n)$ is the Zariski closure of the boundary row spaces of nondegenerate $m$-VRCs on $\Gamma$ with full-rank boundary matrix.
\end{theorem}

By \cref{lem:tree-vrc-closure}, the boundary row spaces of nondegenerate $m$-VRCs are dense in $\mathcal{CL}(\Pi_\Gamma)$. 
Each such VRC gives a nonzero kernel vector of $\mL_\Gamma$, so \cref{thm:maindet} gives
\[
  \mathcal{CL}(\Pi_\Gamma)\subseteq V([W(\Gamma)]).
\]
We prove the reverse inclusion and identify the defining ideal in \cref{subsec:proof-tree}.

\subsection{Cluster variables and dual canonical bases}\label{ssec:tree-sphericoids-dcb}

To apply the tree theorem to \cref{conj:sphericoid-dual-canonical}, we pull the Chow--Lam form back along $U\mapsto U^\perp$. 
The following lemma describes the effect on dual canonical basis elements.

\begin{lemma}\label[lemma]{lem:Hodge-dual-canonical}
For $\ker\colon\Gr(n-m,n)\to\Gr(m,n)$ given by kernel duality, the pullback $\ker^*$ sends each dual canonical basis element of $\CC[\Gr(m,n)]$ to a sign times a dual canonical basis element of $\CC[\Gr(n-m,n)]$.
\end{lemma}
\begin{proof}
The unsigned complementation isomorphism
\[
  c:\CC[\Gr(m,n)]\xrightarrow{\sim}\CC[\Gr(n-m,n)],
  \qquad \Delta_I\longmapsto\Delta_{I^c},
\]
preserves the dual canonical bases by compatibility with Chevalley duality, see~\cite[Proposition~21.1.2]{Lusztig93}.
The pullback $\ker^*$ differs from $c$ by the diagonal sign change
\[
  \Delta_J\longmapsto(-1)^{\inv(J,J^c)}\Delta_J.
\]
For fixed $|J|=n-m$, we have $\inv(J,J^c)=\sum_{j\in J}j-\binom{n-m+1}{2}$.
Consequently, the sign of a homogeneous Pl\"ucker monomial depends only on its torus weight. 
This sign change therefore acts by a single sign on each weight space. 
Since dual canonical basis elements are weight vectors, the assertion follows.
\end{proof}

Up to sign, the web invariant is an element of the dual canonical basis.  Therefore Conjecture~\ref{conj:sphericoid-dual-canonical} holds in the families of cases described below.

\begin{theorem}\label{thm:dual-canonical-sphericoid-tree}
  Let $m\geq3$, and let $\Gamma$ be an $\SL(m)$-tree.
  Then $[W(\Gamma)]\in {\CC[\Gr(m,dm)]}_{(d)}$ is, up to sign, an element of the dual canonical basis in the following cases:
  \begin{enumerate}[label=\textup{(\roman*)}]
    \item if $d=2$,~i.e. $n = 2m$;
    \item if $m=3$,~i.e. $n = 3d$;
    \item if $m=4$, i.e. $n = 4d$.
  \end{enumerate}
  In particular, in all these cases, Conjecture~\ref{conj:sphericoid-dual-canonical} holds.
\end{theorem}
\begin{proof}[Proof of (i) in~\Cref{thm:dual-canonical-sphericoid-tree}]
Regard $\Gamma$ as an $m$-hourglass plabic graph $G_\Gamma$ by replacing an edge of multiplicity $a$ by an $a$-hourglass.  
This is exactly the web/hourglass correspondence of \cite[Section~2.3]{GPP25}.
Because $\Gamma$ is standard, no interior vertex has simple degree two.
An interior leaf is impossible since every edge has multiplicity at most $m-1$ whereas the total multiplicity at an interior vertex is $m$.  
Hence, every interior vertex has simple degree at least three, so $G_\Gamma$ is contracted in the terminology of that paper.

The underlying simple plabic graph $\widehat G_\Gamma$ is the underlying plabic graph of $\Gamma$.  
It is reduced by \Cref{lem:tree-plabic-reduced}.  
Moreover, since $\Gamma$ is a tree, $G_\Gamma$ has no interior faces at all.  
Thus, the square-face condition used in the proof of~\cite[Theorem~6.1]{GPP25} is vacuous.  
By~\cite[Remark~6.6]{GPP25}, the proof of that theorem uses full reducedness only through reducedness of the underlying plabic graph and the condition that every square face has the allowed multiplicity.  
Therefore the same proof applies to $G_\Gamma$ and shows that $G_\Gamma$ is a Fraser graph.

For a tableau $S\in\operatorname{SYT}(m\times2)$, Fraser proves that the web produced by his tableau-to-web construction is dual to the corresponding noncrossing monomial, and in the proof of Theorem~A he identifies its invariant, up to an explicit sign, with the corresponding web immanant and hence with a dual canonical basis element, see
\cite[Theorem~3.5 and the proof of Theorem~A]{Fra23}.  
Since $G_\Gamma$ is a Fraser graph, its invariant is therefore, up to our global web-sign convention, a dual canonical basis element of $\CC[\Gr(m,2m)]_{(2)}$.
\end{proof}

\begin{proof}[Proof of (ii) in~\Cref{thm:dual-canonical-sphericoid-tree}]
By~\cite[Corollary~8.10]{FP16}, the invariant of every planar tree tensor diagram in dimension three is a cluster or coefficient variable.  
The tensor convention used there and our clockwise boundary convention can differ only by one global sign, so $[W(\Gamma)]$ is, up to sign, such a variable in $\CC[\Gr(3,n)]$.  
A coefficient variable is a Pl\"ucker coordinate and hence is in the dual canonical basis. 
Write $\CC[\Gr(3,n,\sim)]$ for the specialization of $\CC[\Gr(3,n)]$ in which the consecutive minors $\Delta_{i,i+1,i+2}$, $1\le i\le n-2$, are set to one~\cite[(2.4)]{CDFL20}. 
Mutable cluster variables in this specialization belong to its dual canonical basis~\cite{KKOP24,Qin17,CDFL20}. 
Theorem~3.3 in \cite{DGL26} identifies the homogeneous lift of a dual canonical basis element in $\CC[\Gr(3,n,\sim)]$ with a dual canonical basis element in $\CC[\Gr(3,n)]$. 
Thus, $[W(\Gamma)]$ is a dual canonical basis element (up to a global sign).
\end{proof}

\begin{proof}[Proof of (iii) in~\Cref{thm:dual-canonical-sphericoid-tree}]
By~\cite[Theorem~5.7]{LWW26}, the invariant of every planar $\SL(4)$-tree web is a cluster or frozen variable in $\CC[\Gr(4,n)]$. 
The web convention used there and ours can differ only by the global sign fixed by the boundary orientation.  
The homogeneous-lift argument above, using~\cite[Theorem~3.25]{CDFL20} for the specialized tableau label and~\cite[Theorem~3.3]{DGL26} for the full-ring dual canonical basis, therefore shows that $[W(\Gamma)]$ is, up to sign, dual canonical.
\end{proof}

\subsection{Cut trees}

Let $\Gamma$ be a standard $\SL(m)$-tree with unique supported web $W$. 
Cut an internal edge $e=(b,w)$ of multiplicity $a$ in $W$. 
Denote the components containing its black and white endpoints by $\Gamma_b$ and $\Gamma_w$, respectively. 
Contracting their boundary inputs gives
\[
  Y_e\in\bigwedge^a V, \qquad \eta_e\in\bigl{(\bigwedge^a V\bigr)}^*.
\]
On $\Gamma_b$, the root vector is the vector at the black endpoint of $e$. 
On $\Gamma_w$, we adjoin a black vertex at the open edge and call its vector the root vector.
In either case, extensions are considered modulo gauge transformations fixing the prescribed boundary and root vectors.
For nonzero decomposable tensors $Y_e=u_1\wedge\cdots\wedge u_a$, and $\eta_e=\lambda_1\wedge\cdots\wedge\lambda_a$, set
\[
  B_e:=\operatorname{span}(u_1,\ldots,u_a),
  \qquad
  W_e:=\bigcap_{j=1}^a\ker(\lambda_j).
\]
These subspaces are independent of the chosen decompositions.  
In the following, ``boundary data'' refers to the boundary of the original graph $\Gamma$.

\begin{lemma}\label[lemma]{lem:rooted-tree-tensor}
    For a rooted component as above, the following hold.
    \begin{enumerate}[label=\textup{(\roman*)}]
        \item The tensors $Y_e$ and $\eta_e$ are always decomposable or zero.
        For generic boundary data they are non-zero and $\dim(B_e)=a$, $\dim(W_e)= m-a$.
        
        \item For general boundary data on each component, the nonzero root vectors admitting a nondegenerate extension form a dense Zariski-open subset $B_e^\circ\subset B_e$ on the black side and $W_e^\circ\subset W_e$ on the white side. 
        These subsets are invariant under nonzero scalar multiplication. 
        We call their elements \emph{admissible root vectors}.

        \item Each admissible root vector has a unique nondegenerate extension up to gauge fixing the boundary and root vectors.
        
        \item As the boundary vectors vary, the support maps to $\Gr(a,V)$ on the black side and to $\Gr(m-a,V)$ on the white side are dominant.
    \end{enumerate}
\end{lemma}

\begin{proof}
We prove the four assertions together by induction. 
At a boundary leaf with prescribed vector $v_j\ne0$, the outgoing tensor is $v_j$. 
Its contribution to the adjacent white relation ranges over $\CC^*v_j$, and each such contribution determines the edge coefficient uniquely. 
Varying $v_j$ gives every support line.

Suppose first that the root vertex is white, the root edge has multiplicity $a$, and the remaining incident edges have multiplicities $a_1,\ldots,a_s$, with $a+a_1+\cdots+a_s=m$. 
By induction, the black-side components on these remaining edges give decomposable tensors $Y_j\in\bigwedge^{a_j}V, \, B_j=\Supp(Y_j)$. 
The tensor contraction at the white vertex is, up to sign, 
\[
    \eta_e(\xi) = \xi\wedge Y_1\wedge\cdots\wedge Y_s \in \CC, \qquad \xi\in\bigwedge^a V,
\]
where we identify $\bigwedge^m V$ with $\CC$ using $\omega$.
Thus, $\eta_e$ is decomposable or zero.
The child subtrees have disjoint boundary data, so by inductive dominance their supports are independently general. 
Their sum is direct and equals $W_e$, of dimension $m-a$, on a dense open set. 
Normalize the root coefficient to $-1$ by white gauge. 
The relation then reads $x=\sum_j y_j$, where $y_j$ is the child vector multiplied by its incident coefficient. 
The direct sum determines each $y_j$ uniquely. 
For an internal black child, its gauge lets us set this coefficient to $1$, fixing its vector to be $y_j$. 
For a boundary child use $B_j^\circ=\CC^*v_j$ as above. 
Thus, the admissible roots are exactly
\[
  W_e^\circ=\left\{\sum_j y_j : y_j\in B_j^\circ\ \text{ for every }j\right\}.
\]
This is a dense open subset of the direct sum, stable under nonzero scalar multiplication. 
Inductive uniqueness at each child gives uniqueness in the stated gauge.

Now suppose that the root vertex is black.  
If the root edge has multiplicity $a$ and the other incident edges have multiplicities $a_1,\ldots,a_s$, then again $a+a_1+\cdots+a_s=m$. 
The white-side rooted components give decomposable forms $\eta_j\in{(\bigwedge^{a_j}V)}^*$ with $W_j=\{x\in V:\iota_x\eta_j=0\}, \, \dim W_j=m-a_j$. 
Contracting the black shuffle coproduct with these forms produces the volume-dual of the decomposable form $\eta_1 \wedge \cdots \wedge \eta_s \in \bigwedge^{m-a}V^*$. 
Hence, $Y_e$ is decomposable or zero.
On the open locus where the forms are transverse, $\Supp(Y_e)=W_1\cap\cdots\cap W_s$, which has dimension $a$.  
The black vector $x$ is shared by all the white-side components, so $B_e^\circ=\bigcap_j W_j^\circ$. 
An extension for fixed $x$ is determined up to gauge by the extensions on those components. 
To see density, fix the data of child $j$. 
The other supports vary independently and generally, so their intersection with $W_j$ is a general $a$-plane in $W_j$: the stabilizer of $W_j$ acts transitively on these planes. 
Since $a>0$, a general such plane meets $W_j^\circ$. 
This holds simultaneously for all $j$ on a dense open set of boundary data. 
Each $B_e\cap W_j^\circ$ is then dense open in $B_e$, so their intersection is dense open as well.

These openness assertions also hold in families. 
On the transverse locus the supports are vector bundles. 
At a white root the direct-sum decomposition is a bundle isomorphism, and at a black root admissibility is the intersection of the inverse images of the child opens. 
The non-emptiness of this open set in a support fiber is open in the boundary data, since a vector bundle projection is open.

Finally, the dominance assertion follows from the same recursion.
At a white root, given a general target $(m-a)$-plane $W$, choose a direct-sum decomposition $W=B_1\oplus\cdots\oplus B_s, \, \dim B_j=a_j$, and invoke induction on the mutually disjoint black-side components.
At a black root, given a general target $a$-plane $B$, choose subspaces $W_j$ of codimension $a_j$ whose annihilators form a direct-sum decomposition $B^\perp=W_1^\perp\oplus\cdots\oplus W_s^\perp$. 
Then $W_1\cap\cdots\cap W_s=B$, and induction on the mutually disjoint white-side components realizes a general such tuple.
Consequently, the support map is dominant.  
Since disjoint rooted components involve disjoint sets of boundary vectors, the product of their support maps is dominant as well. 
We will use this product form below.
\end{proof}

For boundary data in the opens of \cref{lem:rooted-tree-tensor}, a nondegenerate VRC on $\Gamma$ exists precisely when
\[
  B_e^\circ\cap W_e^\circ\ne\varnothing.
\]
Indeed, cutting a nondegenerate configuration gives the same admissible root vector on both sides. 
Conversely, extensions with the same root vector glue by identifying the added black vertex with $b$ and retaining the root-edge coefficient on the white side.
The tensor pairing detects intersection of the linear supports:
\[
  [W(\Gamma)]=\pm\eta_e(Y_e)=\pm\det\bigl(\lambda_i(u_j)\bigr),
  \qquad [W(\Gamma)]=0\ \Longleftrightarrow\ B_e\cap W_e\ne\{0\}.
\]
An intersection vector can fail to be admissible. 
For instance, at a white vertex with two independent boundary vectors $u,v$ and a root of multiplicity one in rank three, the support is $\langle u,v\rangle$. 
The roots admitting nondegenerate extensions are precisely $\alpha u+\beta v$ with $\alpha\beta\ne0$.

\begin{lemma}\label{lem:tree-leaf-hyperplane}
    Let $\Gamma$ be as in~\cref{thm:maintree}, and fix a boundary leaf $i$.
    For generic choices of the other boundary vectors, the equation $[W(\Gamma)]=0$ defines a hyperplane in the variable $v_i$, whose general point admits a nondegenerate $m$-VRC extension.
\end{lemma}
\begin{proof}
Regard the leaf $i$ as the prescribed root of the remaining white-side component. 
Its edge has multiplicity one, so for general choices of the other leaves the contraction is a nonzero covector $\eta_i$. 
Reattaching the leaf gives $[W(\Gamma)](v_1,\ldots,v_n)=\pm\eta_i(v_i)$. 
By the white-root recursion in \cref{lem:rooted-tree-tensor}, the admissible vectors form a dense open subset of the hyperplane $\ker\eta_i$. 
Therefore, every $v_i$ in that subset gives a nondegenerate extension.
\end{proof}

\subsection{Proof of the tree theorem}\label{subsec:proof-tree}

In this section, we prove the main theorem~\Cref{thm:maintree} for tree webs.

\begin{lemma}\label{lem:tree-vrc-closure}
Let $\mathcal B_\Gamma^{\mathrm{nd}}\subseteq\Gr(m,n)$ denote the row spaces of full-rank boundary matrices of nondegenerate $m$-VRCs on $\Gamma$. 
Then $\mathcal{CL}(\Pi_\Gamma)$ is irreducible and
\[
  \mathcal{CL}(\Pi_\Gamma) = \overline{\mathcal B_\Gamma^{\mathrm{nd}}}
  \subseteq V([W(\Gamma)]).
\]
\end{lemma}
\begin{proof}
Consider the incidence variety
\[
  \mathcal I_\Gamma = \{(R,X)\in\Pi_{f_\Gamma}\times\Gr(m,n): R\subseteq X^\perp \}.
\]
By \cref{lem:tree-plabic-reduced} and the face count, $\dim\Pi_{f_\Gamma}=md-1=n-1$. 
The first projection of $\mathcal I_\Gamma$ is a $\Gr(m,n-d)$-bundle, so it is irreducible, of dimension $(n-1)+m(n-d-m)=m(n-m)-1$.
Its second projection has image $\mathcal{CL}(\Pi_\Gamma)$, which is therefore closed and irreducible.

Apply \cref{thm:results-on-vrcs}(i) with $m$ replaced by
$n-d$. In this case the incidence projection is an isomorphism
onto $\Pi_\Gamma$. Thus, for general $R\in\Pi_\Gamma$, there
exists a nondegenerate $(n-d)$-VRC with boundary row space
$R^\perp$. A general projection $\CC^{n-d}\to\CC^m$ preserves
nondegeneracy and realizes a general $m$-plane in $R^\perp$.
Hence
$\mathcal{CL}(\Pi_\Gamma)\subseteq
\overline{\mathcal B_\Gamma^{\mathrm{nd}}}$.

Conversely, fix such an $(n-d)$-VRC. Since $\Gamma$ is a tree,
any two systems of nonzero edge coefficients are related by
vertex rescalings, allowing rescalings at the boundary.
Moreover, the scalar relation matrix has full row rank, since
an almost-perfect matching exists by
\cref{lem:slm-perfectly-orientable} and the corresponding
maximal minor has a unique matching term.
Its kernel therefore has dimension $n-d$, and is spanned by
the coordinate rows of the fixed VRC.
Thus every nondegenerate $m$-VRC is obtained from the fixed
one by a linear map and vertex rescalings.
Since $\Pi_\Gamma$ is invariant under the diagonal torus,
its boundary row space belongs to $\mathcal{CL}(\Pi_\Gamma)$.
Thus, a dense open subset of $\mathcal I_\Gamma$ gives nondegenerate $m$-VRCs. This proves $\mathcal{CL}(\Pi_\Gamma) = 
\overline{\mathcal B_\Gamma^{\mathrm{nd}}}$.

Finally, a nondegenerate VRC gives a nonzero kernel vector of $\mathcal L_\Gamma$. 
Since $\Gamma$ is a tree, \cref{thm:maindet} specializes to $\det\mathcal L_\Gamma=\pm[W(\Gamma)]$.
\end{proof}

We now prove the main theorem: $\mathcal{CL}(\Pi_\Gamma)$ is a hypersurface whose homogeneous ideal is generated by $[W(\Gamma)]$.

\begin{proof}[Proof of \cref{thm:maintree}]
By~\cref{lem:tree-vrc-closure} and its incidence description, $\mathcal{CL}(\Pi_\Gamma)$ is irreducible and $\dim\mathcal{CL}(\Pi_\Gamma)\le m(n-m)-1$.

Fix a boundary leaf $i$. 
By \cref{lem:tree-leaf-hyperplane}, general choices of the other $n-1$ boundary vectors give an $(m-1)$-dimensional hyperplane of choices for $v_i$, whose general point admits a nondegenerate extension.
The resulting family of boundary matrices has dimension
\[
  m(n-1)+(m-1)=mn-1.
\]
The other columns may be assumed to span $\CC^m$.
Passing to row spaces therefore gives a family of dimension $mn-1-m^2=m(n-m)-1$ contained in $\mathcal{CL}(\Pi_\Gamma)$.
Thus $\mathcal{CL}(\Pi_\Gamma)$ is an irreducible hypersurface.

Since the Pl\"ucker coordinate ring $\CC[\Gr(m,n)]$ is factorial, the homogeneous ideal of $\mathcal{CL}(\Pi_\Gamma)$ is generated by an irreducible homogeneous element $C_\Gamma$ .
The inclusion above implies $[W(\Gamma)]=C_\Gamma Q$, for some $Q \in \CC[\Gr(m,n)]$.  
The diagonal torus preserves $\mathcal{CL}(\Pi_\Gamma)$, so $C_\Gamma$ is a weight vector. 
Since $[W(\Gamma)]$ has column multidegree $(1,\ldots,1)$, the multidegree $(c_1,\ldots,c_n)$ of $C_\Gamma$ satisfies $c_i\in\{0,1\}$.

If $c_i=0$, then $C_\Gamma$ is independent of the $i$th boundary column. 
But \cref{lem:tree-leaf-hyperplane} supplies points of $\mathcal{CL}(\Pi_\Gamma)$ for general choices of all the other columns. 
Hence $C_\Gamma$ would vanish identically, a contradiction. 
Therefore $c_i=1$ for every $i$.

Hence, $C_\Gamma$ and $[W(\Gamma)]$ have the same multidegree, so $Q$ is a nonzero scalar and
\[
  I(\mathcal{CL}(\Pi_\Gamma))=([W(\Gamma)]).
\]
Finally, total column degree is $m$ times Pl\"ucker degree, so the hypersurface has Pl\"ucker degree $n/m=d$. 
By \cref{def:prelim-chow-lam}, its irreducible generator $[W(\Gamma)]$ is the Chow--Lam form of $\Pi_\Gamma$.
\end{proof}

\subsection{Examples for tree projections}\label{ssec:low-degree-rank-three-projections}

The VRC construction provides a formalism to invert the boundary measurement map associated with the positroid. 
Given external data $X\in \Gr(m,n)$, finding a VRC for a given positroid $\mM_f$ of rank $d$ on $n$ elements corresponds to finding an element $V\in \Pi_f \subseteq \Gr(d,n)$ such that $X\subseteq V^\perp$.
The local relations defining a VRC encode this compatibility.
The space $V$ is obtained as the image of the boundary measurement map on the plabic graph of $\mM_f$ with edge weights given by the nondegenerate VRC, after sign adjustments.

We illustrate this procedure in two examples with $m=3$ and one with $m=4$.
In the first two, the tensor contractions can be expressed using cross and scalar products in $\CC^3$.

\begin{example}\label[example]{ex:vrc-tree-gr36}
Consider the positroid associated to the plabic graph in~\Cref{fig:gr36-degree2-web-intro}, with associated bounded affine permutation $f = (2,5,4,7,6,9)\in B(2,6)$.
As computed in~\Cref{ex:gr36-web}, the corresponding web invariant is
\[[W]=\Delta_{125}\Delta_{346}-\Delta_{126}\Delta_{345}.\] 

Let $X = \rowspan(x_1\cdots x_6)\in \Gr(3,6)^\circ$ be such that $[W](X)=0$.
The linear relations at the three white vertices have the form
\begin{align*}
a_1 x_1 + a_2 x_2+a_b x_b&=0,\\
a_3 x_3 + a_4 x_4+b_b x_b&=0,\\
a_5 x_5 + a_6 x_6+c_b x_b&=0,
\end{align*}
for some $x_b\in \CC^3$ assigned to the unique internal black vertex.
By assumption, $(x_1,x_2)$, $(x_3,x_4)$, and $(x_5,x_6)$ are linearly independent.  
A nondegenerate VRC exists exactly when $\sp(x_1,x_2), \sp(x_3,x_4)$ and $\sp(x_5,x_6)$ have a nonzero common vector. 
Writing $x_b = \alpha x_1+\beta x_2$, the latter two incidence conditions are $\alpha\Delta_{134}(X)+\beta\Delta_{234}(X)=0$, and $\alpha\Delta_{156}(X)+\beta\Delta_{256}(X)=0$. 
Hence, a nonzero $(\alpha,\beta)$ exists if and only if $\Delta_{134}\Delta_{256}-\Delta_{234}\Delta_{156}=0$. 
By the Pl\"ucker relations this equals the web invariant $[W]$.

The space $V\in \Pi_f$ perpendicular to the given $X$ is the rowspan of the matrix
\[ 
    \begin{pmatrix} \Delta_{256} & -\Delta_{156} & 0 & 0 & \Delta_{126} & -\Delta_{125} \\
    0 & 0 & \Delta_{456} & -\Delta_{356} & \Delta_{346} & -\Delta_{345} \end{pmatrix}. 
\]
Note that the vanishing of the web invariant is needed to impose that columns $5$ and $6$ are parallel in the matrix above and therefore that the point $V$ lies in the correct positroid variety.
\end{example}

\begin{figure}[htbp]
\centering
\begin{minipage}[c]{0.48\textwidth}
\centering
\begin{tikzpicture}[compact graph=2.25]
\draw[diskedge] (0,0) circle (2.25);
\foreach \lab/\ang in {
  1/160,2/120,3/80,4/40,5/0,
  6/-40,7/-80,8/-120,9/-160
}{
  \node[boundary,label={[graph label]\ang:$\lab$}]
       (b\lab) at (\ang:2.25) {};
}
\node[whitev] (w12) at (-0.99, 1.07) {};
\node[whitev] (w34) at ( 0.78, 1.45) {};
\node[whitev] (w5)  at ( 0.95, 0.00) {};
\node[whitev] (w67) at ( 0.78,-1.45) {};
\node[whitev] (w89) at (-0.99,-1.07) {};
\node[blackv] (c1) at (0.16, 0.79) {};
\node[blackv] (c2) at (0.16,-0.79) {};
\draw[webedge] (b1)--(w12)--(b2);
\draw[webedge] (b3)--(w34)--(b4);
\draw[webedge] (b5)--(w5);
\draw[webedge] (b6)--(w67)--(b7);
\draw[webedge] (b8)--(w89)--(b9);
\draw[webedge] (w12)--(c1)--(w34);
\draw[webedge] (c1)--(w5)--(c2);
\draw[webedge] (w89)--(c2)--(w67);
\end{tikzpicture}\par
\smallskip
(a)
\end{minipage}
\hfill
\begin{minipage}[c]{0.48\textwidth}
\centering
\begin{tikzpicture}[compact graph=2.25]
\draw[diskedge] (0,0) circle (2.25);
\foreach \lab/\ang in {
  1/112.5,2/67.5,3/22.5,4/-22.5,
  5/-67.5,6/-112.5,7/-157.5,8/157.5
}{
  \node[boundary,label={[graph label]\ang:$\lab$}]
       (b\lab) at (\ang:2.25) {};
}
\coordinate (c) at (0,0);
\coordinate (w12) at (90:1.10);
\coordinate (w345) at (-22.5:1.10);
\coordinate (w678) at (-157.5:1.10);
\draw[webedge] (b1)--(w12)--(b2);
\draw[webedge] (b3)--(w345)--(b4);
\draw[webedge] (b5)--(w345);
\draw[webedge] (b6)--(w678)--(b7);
\draw[webedge] (b8)--(w678);
\draw[doubleedge] (c)--(w12);
\draw[webedge] (c)--(w345);
\draw[webedge] (c)--(w678);
\node[whitev] at (w12) {};
\node[whitev] at (w345) {};
\node[whitev] at (w678) {};
\node[blackv] at (c) {};
\end{tikzpicture}\par
\smallskip
(b)
\end{minipage}

\caption{(a) A degree-three $\SL(3)$-web with nine boundary vertices.
\\ (b) An $\mathrm{SL}(4)$-tree web with eight boundary vertices.}
\label{fig:web-examples}
\end{figure}
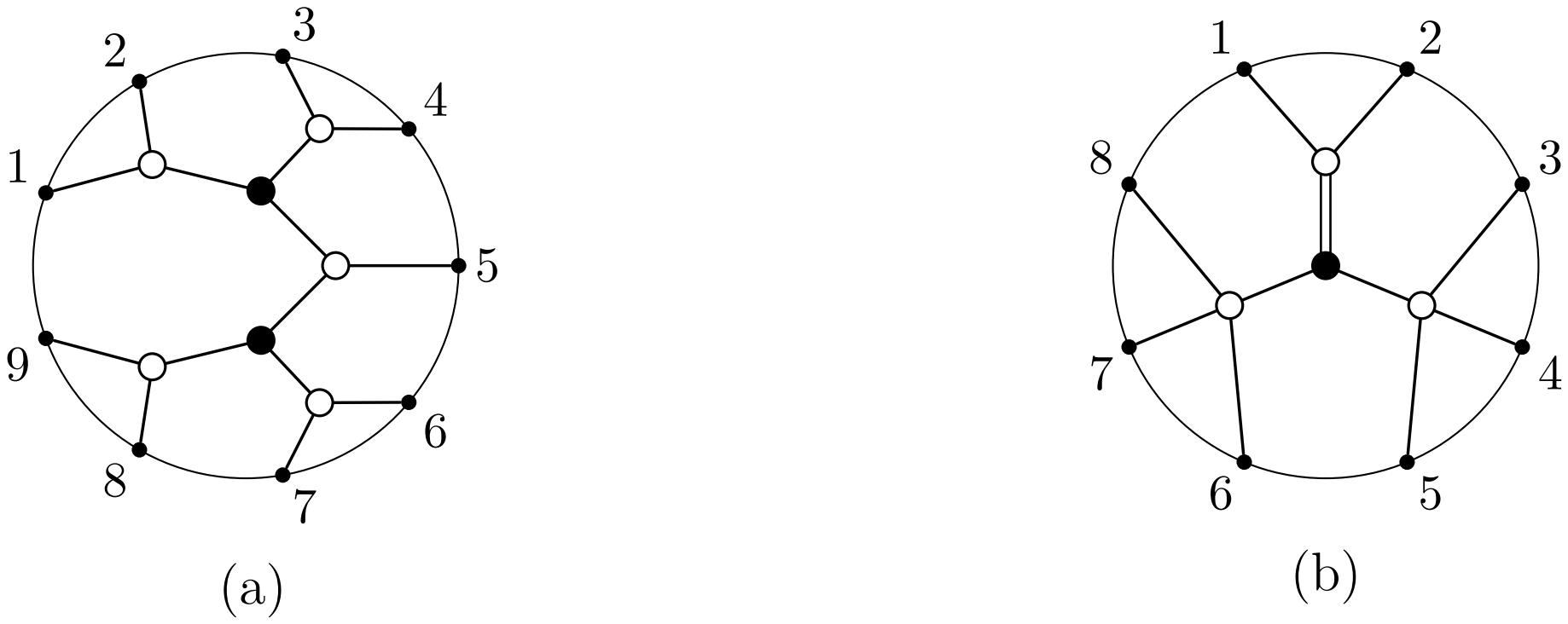

\begin{example}\label[example]{ex:vrc-tree-gr39}
Consider the positroid associated to the bounded affine permutation $f = (2,5,4,10,8,7,12,9,15) \in B(3,9)$ and whose plabic graph is given in Figure \ref{fig:web-examples}(a). 
Here $d=3$ and the web invariant is equal to 
\[
    [W] = -\Delta_{345}\Delta_{678}\Delta_{129} + \Delta_{345}\Delta_{679}\Delta_{128} + \Delta_{346}\Delta_{125}\Delta_{789}
    - \Delta_{347}\Delta_{125}\Delta_{689}.
\]
Let $b_1$ and $b_2$ denote the two internal black vertices in the plabic graph. 
For $X=\rowspan(x_1\cdots x_9)\in\Gr(3,9)^\circ$, the four outer white vertices determine the root lines $\sp(x_1,x_2)\cap\sp(x_3,x_4)$ and $\sp(x_6,x_7)\cap\sp(x_8,x_9)$. Choose nonzero representatives $x_{b_1},x_{b_2}$. On the open set where $x_{b_1},x_5,x_{b_2}$ are pairwise nonproportional, a relation among them has all three coefficients nonzero whenever they are linearly dependent. Writing $x_{b_1}=\alpha x_1+\beta x_2$ and $x_{b_2}=\gamma x_8+\delta x_9$, the two root-line conditions and the dependence at the middle white vertex become
\[
    \alpha \Delta_{134}+\beta \Delta_{234} = \gamma \Delta_{678} + \delta \Delta_{679} = \alpha\gamma \Delta_{158} + \alpha\delta \Delta_{159} + \beta\gamma \Delta_{258} + \beta\delta \Delta_{259} = 0
\]
Such non-zero $\alpha,\beta,\gamma,\delta$ exist precisely when the web invariant $[W]$ vanishes. 
The candidate plane $V\subset X^\perp$ is the row span of the matrix
{\footnotesize\[
\begin{pmatrix}
\substack{\Delta_{258}\Delta_{679}\\-\Delta_{259}\Delta_{678}}
&
\substack{\Delta_{159}\Delta_{678}\\-\Delta_{158}\Delta_{679}}
&0&0&
\substack{\Delta_{128}\Delta_{679}\\-\Delta_{129}\Delta_{678}}
&0&0&
-\Delta_{125}\Delta_{679}
&
\Delta_{125}\Delta_{678}
\\[6pt]
0&0&
\substack{\Delta_{458}\Delta_{679}\\-\Delta_{459}\Delta_{678}}
&
\substack{\Delta_{359}\Delta_{678}\\-\Delta_{358}\Delta_{679}}
&
\substack{\Delta_{348}\Delta_{679}\\-\Delta_{349}\Delta_{678}}
&0&0&
-\Delta_{345}\Delta_{679}
&
\Delta_{345}\Delta_{678}
\\[6pt]
0&0&0&0&0&
\Delta_{789}&-\Delta_{689}&\Delta_{679}&-\Delta_{678}
\end{pmatrix}.
\]}
By the Pl\"ucker relations, $\Delta_{568}(V) =\Delta_{679}(X)\Delta_{789}(X)\,[W](X)$.  
Since $\{5,6,8\}$ is a non-basis of the positroid $\mM_f$, for a generic $X\in \Gr(3,9)^\circ$, the space $V$ lies in $\Pi_f$ if and only if $[W](X) = 0$.
\end{example}

\begin{example}
Consider the planar $\SL(4)$-web $\Gamma$ appearing in Figure \ref{fig:web-examples}(b) whose underlying plabic graph has bounded affine permutation $f=(2,6,4,5,9,7,8,11)\in B(2,8)$. 
Its web invariant is the quadric
\[
    [W] = \Delta_{1345}\Delta_{2678} - \Delta_{2345}\Delta_{1678}.
\]

Let $X=\rowspan(x_1\cdots x_8)\in\Gr(4,8)^\circ$.
A nondegenerate VRC with boundary $X$ amounts to choosing a nonzero vector $y\in\CC^4$ at $b$ such that $y\in \sp(x_1,x_2) \cap\sp(x_3,x_4,x_5) \cap\sp(x_6,x_7,x_8)$.
Thus, the plane spanned by $x_1,x_2$ must meet the other two hyperplanes in a common line.
Writing $y=\alpha x_1+\beta x_2$, the two hyperplane conditions become
\begin{align*}
    \alpha\Delta_{1345}+\beta\Delta_{2345}=0,\quad 
    \alpha\Delta_{1678}+\beta\Delta_{2678}=0.
\end{align*}
A nonzero solution exists precisely when $[W](X)=0$.
A candidate plane $V\subseteq X^\perp$ is the row span of the matrix
\[
    \begin{pmatrix}
    \Delta_{2345}&-\Delta_{1345}&
    \Delta_{1245}&-\Delta_{1235}&\Delta_{1234}&0&0&0\\
    \Delta_{2678}&-\Delta_{1678}&0&0&0&
    \Delta_{1278}&-\Delta_{1268}&\Delta_{1267}
    \end{pmatrix}.
\]
In particular, $\Delta_{12}(V) = [W](X)$ has to vanish in order for $V$ to lie in the correct positroid variety.
\end{example}

\section{Unicyclic incidence and the Hurwitz--Lam locus}\label{sec:unicyclic-theory}

In this section, we consider unicyclic $\SL(m)$-graphs and the Hurwitz--Lam forms of the positroid varieties they define.

\subsection{Unicyclic vector-relation Laplacian}

Let $G$ be a connected $\SL(m)$-graph with a unique cycle $C=(b_1,w_1,b_2,w_2,\ldots,b_h,w_h,b_1)$ of length $2h$, where $h \geq 2$ and indices are taken modulo $h$ in the sequel.  

In this case, the flow polytope $\mP_G$ is a lattice interval.  
We use the lattice coordinate from \cref{prop:unicyclic-rigid}.  
Fix $W\in\bW(G)$.  
Write $p_i:=\mult(b_iw_i), \, q_i:=\mult(w_ib_{i+1})$. 
Then the lattice points $\a\in\mP_G(\ZZ)$ are given by setting
\[
    p'_i = p_i + u, \qquad q'_i = q_i - u, \qquad \mbox{for $u \in \{-\min_i p_i, -\min_i p_i + 1, \ldots, \min_i q_i\}$.}
\]
In particular, setting $r:= \min_i p_i + \min_i q_i$, we have $|\mP_G(\ZZ)| = r + 1$.
The $r-1$ interior points index the webs in $\bW(G)$. 
The endpoints index cut webs.  
Reindex so that $q_h=\min_i q_i$, and take $c_1=w_hb_1$ as the chord.
Write $\a(t)$ for the flow with chord coordinate $t=\min_i q_i -u$.
We fix the global sign of the determinant by \cref{thm:maindet}, so
\begin{equation}\label{eq:unicyclicDG}
    D_G(z)=\sum_{t=0}^{r}[W_{\a(t)}]z^t.
\end{equation}
In this formula, $W_{\a(0)}$ and $W_{\a(r)}$ are cut webs.

\subsection{Unicyclic \texorpdfstring{$m$}{m}-VRCs}\label{ssec:unicycleVRC}

Group the attached trees at each cycle vertex, treating its two cycle edges as one root edge of their combined multiplicity. 
For general boundary data, the black-root recursion of \cref{lem:rooted-tree-tensor} gives a support $B_i\subset V$ of dimension $\beta_i=p_i+q_{i-1}$ and an admissible open $B_i^\circ$ for the vector $x_i$ at $b_i$. 
At $w_i$ the white-root recursion gives a support $W_i$ of dimension $m-p_i-q_i$ and an admissible open $W_i^\circ$ for the sum of the off-cycle contributions. 
Set $A_i:=V/W_i$, $\alpha_i:=\dim A_i=p_i+q_i$, and let $\rho_i:V\to A_i$ denote the quotient map.

A nondegenerate relation at $w_i$ requires that the images of
$x_i$ and $x_{i+1}$ in $A_i$ are linearly dependent.  
We projectivize this condition.  
Define the \emph{compactified local incidence locus} $D_i$ as the rank (at most) one degeneracy locus of the bundle map $\mathcal O(-1,0)\oplus\mathcal O(0,-1) \longrightarrow A_i\otimes\mathcal O$ on $\PP(B_i)\times\PP(B_{i+1})$, induced by the map $(\rho_i,\rho_i)$.  
Here, $\mathcal O(-1,0)\oplus\mathcal O(0,-1)$ denotes the direct sum of the tautological bundles of $\PP(B_i)$ and $\PP(B_{i+1})$ pulled back to the product $\PP(B_i)\times\PP(B_{i+1})$.

\begin{lemma}\label[lemma]{lem:local-incidence-class}
For generic boundary data, the compactified local incidence locus $D_i$ has codimension $\alpha_i-1$, and its cohomology class is $[D_i] =\sum_{j=0}^{\alpha_i-1} H_i^jH_{i+1}^{\alpha_i-1-j}$, where $H_i$ and $H_{i+1}$ are the hyperplane classes in $H^*(\PP(B_i))$ and $H^*(\PP(B_{i+1}))$.
\end{lemma}
\begin{proof}
By the dominance statement in~\Cref{lem:rooted-tree-tensor}(iv), and because the trees attached at different cycle vertices are disjoint, the subspaces $B_i,B_{i+1},W_i$ are general with the prescribed dimensions.  
Hence, the two induced maps $f:B_i\to A_i, \, g:B_{i+1}\to A_i$ have maximal ranks $t=\min(\beta_i,\alpha_i), \, s=\min(\beta_{i+1},\alpha_i)$, and their images are general subspaces of $A_i$.

On the open set where neither image vector vanishes, the rank-$\leq1$ locus is the fiber product of the two projective linear maps over the
intersection $\PP(\im f)\cap\PP(\im g)$.  
Since $\beta_i+\beta_{i+1}-\alpha_i =q_{i-1}+p_{i+1}\ge2$, one has $t+s>\alpha_i$. For general $f$ and $g$, $\dim(\im f\cap\im g)=t+s-\alpha_i$. 
The two projective fibers have dimensions $\beta_i-t$ and $\beta_{i+1}-s$, respectively.  
Hence, this open set has dimension
\[
    (t+s-\alpha_i-1)+(\beta_i-t)+(\beta_{i+1}-s)=\beta_i+\beta_{i+1}-\alpha_i-1,
\]
which is codimension $\alpha_i-1$ in $\PP(B_i)\times\PP(B_{i+1})$.

Now consider the locus where one of the image vectors vanishes.  
We have that $\ker(f)$ is nonzero only when $\beta_i>\alpha_i$, in which case $t=\alpha_i$ and the locus $\PP(\ker f)\times\PP(B_{i+1})$ has codimension $\alpha_i$.
Similarly, $\PP(B_i)\times\PP(\ker g)$ has codimension $\alpha_i$.  
Since every component of the degeneracy locus $D_i$ has codimension at most the expected codimension $\alpha_i - 1$, we conclude that $D_i$ has expected codimension.

The Thom--Porteous formula (\cite[Theorem~14.4]{Fulton1998}) holds, giving \[
    [D_i] =c_{\alpha_i-1} \!\left( A_i\otimes\mathcal O- \mathcal O(-1,0)-\mathcal O(0,-1) \right).
\]
Since $\frac{1}{(1-H_i)(1-H_{i+1})} =\sum_{r,s\ge0}H_i^rH_{i+1}^s$, the degree $(\alpha_i-1)$ part is equal to $\sum_{j=0}^{\alpha_i-1} H_i^jH_{i+1}^{\alpha_i-1-j}$.
\end{proof}

\begin{remark}
From the $m$-VRC perspective, the compactified local incidence locus includes cases where one of the images of vectors in $A_i$ vanishes, or one of the relation coefficients of the $m$-VRC is zero.
\end{remark}

\begin{definition}
Let $X_G:=\prod_{i=1}^h\PP(B_i)$. The \emph{naive intersection number} is the intersection-theoretic degree $N'_G:=\int_{X_G}\prod_{i=1}^h[D_i]$. 
\end{definition}

We refer to the intersection of the compactified local incidence loci as the \emph{compactified cycle intersection}.  
Each compactified local incidence locus has expected codimension and is cut out by maximal minors, hence is Cohen–Macaulay.  
Thus, whenever the compactified cycle intersection is proper, it is also Cohen-Macaulay, and it is zero-dimensional with $N'_G$ equal to its scheme-theoretic length.

\begin{proposition}\label[proposition]{prop:naive-intersection}
With the notation above, $N'_G=\min_i p_i+\min_i q_i$. 
\end{proposition}
\begin{proof}
By~\Cref{lem:local-incidence-class}, the naive intersection number is
the coefficient of $\prod_{i=1}^h H_i^{\beta_i-1}$ in
\[
    \prod_{i=1}^h \left( H_i^{\alpha_i-1} + H_i^{\alpha_i-2}H_{i+1} + \cdots + H_{i+1}^{\alpha_i-1} \right).
\]
Choose from the $i$-th factor the monomial $H_i^{t_i}H_{i+1}^{\alpha_i-1-t_i}$.  
The exponent of $H_i$ in the full product is $t_i+(\alpha_{i-1}-1-t_{i-1})$. 
Requiring it to be equal to $\beta_i-1$ gives $t_i-t_{i-1} =\beta_i-\alpha_{i-1} =p_i-p_{i-1}$. 
Hence $c:=t_i-p_i$ does not depend on $i$ and $N'_G$ is equal to the number of choices of $c$.  

Since $\alpha_i-1=p_i+q_i-1$, the inequalities $0\le t_i\le\alpha_i-1$ give $-p_i\le c\le q_i-1$ for every $i$.
There are $\min_i p_i+\min_i q_i$ choices for $c$, giving the desired formula.
\end{proof}

\begin{corollary}\label[corollary]{cor:rigid-naive-two}
If the flow interval of a unicyclic $\SL(m)$-graph $G$ has a unique interior lattice point, then $N'_G=2$.
\end{corollary}

\subsection{True intersection number}\label{ssec:NG}
\def\D{{\mathcal D}}

Let $G$ be a connected unicyclic $\SL(m)$-graph with cycle length at least four, as above. 
By \cref{prop:unicyclic-reducedness}, $G$ is reduced. 
Adjoining the $n$ boundary arcs gives $n+1$ faces in the disk, so $\dim\Pi_G = n = dm$ by the face count and \cref{prop:type-dn}. 
Recall that by \cref{thm:results-on-vrcs}, the intersection number $N_G$ of $\mM_G$ counts the number of gauge classes of nondegenerate $m$-VRCs. 
We therefore analyze degenerate contributions to the naive intersection number.

Set $\gamma_i:=m-\alpha_i=\dim W_i=m-p_i-q_i$. Each white cycle vertex has at least one off-cycle edge, so $\gamma_i>0$. We consider the numerical criterion
\begin{equation}\label{eq:Theta}
    \Theta(G) :=\sum_{i=1}^h\gamma_i = \sum_{i=1}^h (m-p_i-q_i) \geq m.
\end{equation}

The following criterion identifies a range in which $N_G = N'_G$.

\begin{theorem}\label{thm:boundary-avoidance}
    Let $G$ be a connected unicyclic $\SL(m)$-graph.  
    If \eqref{eq:Theta} holds, then for generic boundary data the compactified cycle intersection is proper and every point in the intersection is nondegenerate as an $m$-VRC.  
    In particular, $N_G=N'_G=\min_i p_i+\min_i q_i$. 
\end{theorem}
\begin{proof}
We first determine the cycle lines for general supports. 
We then check admissibility for the attached trees while keeping those supports fixed.

Define 
\begin{align*}
 \mathcal S&:=\{(B_i, W_i)\} = \prod_{i=1}^h\left(\Gr(\beta_i,V)
       \times \Gr(\gamma_i,V)\right), \\
\mathcal D&:= \{(L_i, B_i, W_i) \mid L_i\subset B_i,\, \dim\bigl((L_i+L_{i+1}+W_i)/W_i\bigr)\le1\} \\ & \subset \prod_{i=1}^h \left(\PP(V) \times \Gr(\beta_i,V) \times \Gr(\gamma_i,V)\right).
\end{align*}
We have a natural projection $\mathcal D \to \mathcal S$ with fiber equal to the compactified cycle intersection.  
Let $\mathcal D' \subset \mathcal D$ denote the locus where at least one of the following hold:
\begin{align}\label{eq:kerL}
& L_i\subseteq W_i \text{ or } L_{i+1}\subseteq W_i \quad \text{for some } i, \text{ or}\\
& L_i=L_j \quad \text{for some }i\ne j.
\end{align}
We first show that $\dim \D' < \dim \D$.  
We decompose the product $\PP(V)^h$ into strata according to which lines are equal. 
The strata are labeled by set partitions $\pi$ of $[h]$, and if $\pi$ has $c$ blocks, the stratum has dimension $c(m-1)$.

Suppose that $L_i \ne L_{i+1}$.  
The local condition is $W_i\cap (L_i + L_{i+1}) \ne0$, of codimension $\alpha_i-1$ in $\Gr(\gamma_i,V)$.  
Requiring $W_i$ to contain a specified one of the lines $L_i,L_{i+1}$ has codimension $\alpha_i$, and requiring it to contain both has codimension $2\alpha_i$, or is impossible.
Consequently, the locus where \eqref{eq:kerL} holds increases the local codimension by at least one.  
On the other hand, if $L_i=L_{i+1}$, the condition $\dim\bigl((L_i+L_{i+1}+W_i)/W_i\bigr)\le1$ is automatic.  
The condition \eqref{eq:kerL} then imposes a codimension $\alpha_i$ condition.

Let $F$ be the set of cycle edges with $L_i=L_{i+1}$, and put
$f=|F|$.  
Since $\sum_i\beta_i=\sum_i\alpha_i$, the locus where \eqref{eq:kerL} does not hold has dimension at most $\dim\mathcal S-\varepsilon$, where 
\[
    \varepsilon=(h-c)(m-1)-\sum_{i\in F}(\alpha_i-1),
\] 
and, as before, $c$ is the number of blocks of the set partition. 
We compute that
\begin{equation}\label{eq:varepdim}
    \varepsilon = 
    \begin{cases} (h-c-f)(m-1)+\sum_{i\in F}\gamma_i & \mbox{if not all lines are equal,} \\
    \Theta(G)-m+1 & \mbox{if all lines are equal.}
    \end{cases}
\end{equation}
In the first case $F$ is a proper subset of the edges of the cycle, so its edges form a forest within the blocks of the partition. 
Thus $f\le h-c$. 
If $F$ is nonempty, then $\sum_{i\in F}\gamma_i>0$.
If $F$ is empty and two lines coincide, then $h-c>0$. 
Hence $\varepsilon>0$ whenever two lines coincide. 
In the second case, $\varepsilon > 0$ by the assumption \eqref{eq:Theta}.  
By the previous paragraph, if \eqref{eq:kerL} holds for some $i$, the codimension increases further.

Set $U:= \D \setminus \D'$.
We have that $\dim(U) = \dim(\mD) > \dim(\mD')$.  
The locus $U \subset \D$ is an open subset consisting of configurations where the lines $L_i$ are distinct and each
$K_i:=W_i\cap (L_i + L_{i+1})$ is a line different from $L_i$ and $L_{i+1}$. 
We can see that $U$ is smooth and irreducible as follows. 
First choose distinct lines $L_i$. 
For each $i$, choose $K_i$ in $\PP(L_i+L_{i+1})\setminus\{L_i,L_{i+1}\}$, then a $\gamma_i$-plane meeting $L_i+L_{i+1}$ exactly in $K_i$, and independently a $\beta_i$-plane containing $L_i$.

By \eqref{eq:varepdim}, $\dim U = \dim \mathcal S$.  
It follows that the general fiber of $\mathcal D\to\mathcal S$ is zero-dimensional or empty.  
It cannot be empty since the naive intersection number $N'_G = \min_i p_i+\min_i q_i$ of \Cref{prop:naive-intersection} is positive.  
By generic smoothness, the general fiber is reduced and each point contributes one to the intersection number.

For a tuple in $U$, fix representatives $x_i$ of $L_i$. 
At $w_i$ the two cycle terms must sum to a vector in $K_i$. 
Choosing a nonzero vector on $K_i$ determines both cycle coefficients, which are nonzero since $K_i$ differs from both cycle lines. 
Its negative must be supplied by the off-cycle edges. 
Thus, the tuple lifts precisely when
\begin{equation}\label{eq:cycle-root-admissibility}
   L_i\in\PP(B_i^\circ),\qquad K_i\in\PP(W_i^\circ)
   \qquad\text{for all }i,
\end{equation}
where $\PP(S^\circ)$ denotes the lines represented by admissible vectors. 
The choices of representatives on $L_i$ and $K_i$ are exactly black and white gauge, respectively. 
The rooted uniqueness in \cref{lem:rooted-tree-tensor} then gives one gauge class per admissible tuple.

Fix general supports, so there are only finitely many tuples to check. 
For each attachment with support $S=B_i$ or $W_i$, its stabilizer in $\GL(V)$ acts on its boundary data and transports $S^\circ$ equivariantly. 
This stabilizer is irreducible and acts transitively on $\PP(S)$. 
For each prescribed line, the elements carrying $\PP(S^\circ)$ over that line form a nonempty open set. 
Intersect these opens for the finitely many prescribed lines and act independently at the different attachments. 
This realizes the same supports with every tuple admissible. 
The condition is open in the boundary data: over the finite locus of the projective cycle incidence map, the closed set of tuples violating \eqref{eq:cycle-root-admissibility} has closed image, by the family openness in \cref{lem:rooted-tree-tensor}. 
It follows that general boundary data admit a unique nondegenerate lift of every tuple, and hence $N_G=N'_G$.
\end{proof}

\subsection{The Hurwitz--Lam form of a unicyclic graph}

Let $G$ satisfy the hypotheses of \cref{thm:boundary-avoidance}, with $\Theta(G)\ge m$, and write
$r=\min_i p_i+\min_i q_i\ge2$.
By that theorem, the incidence map has degree $r$.
Hence its Hurwitz--Lam locus is a hypersurface, defined by the reduced polynomial $\mathrm{HL}_G$~\cite[Section~5, following equation~(21)]{PS}.
To identify this polynomial with $\Disc_z D_G$, it therefore suffices to show that the discriminant is reduced and has the same prime divisors.

\begin{lemma}\label{lem:unicyclic-discriminant-squarefree}
The discriminant $\Disc_z D_G(z)$ is a squarefree polynomial in the coordinate ring $\CC[\Gr(m,n)]$.
\end{lemma}

\begin{proof}
A generic one-variable polynomial has a squarefree discriminant.  The idea of the proof is to show that the coefficients of $D_G(z)$ are general enough that they can specialize to such a generic polynomial.

\emph{Reduction to cycle supports.}
Following \cref{ssec:unicycleVRC}, put $\delta_i=m-\beta_i$, and choose full-rank matrices
\[
 \Lambda_i:V\longrightarrow\CC^{\delta_i},\qquad
 U_i:\CC^{\gamma_i}\longrightarrow V,\qquad
 B_i=\ker\Lambda_i,\quad W_i=\im U_i.
\]
After rescaling by signs and possibly replacing $z$ by $-z$, the cycle equations have square matrix
\[
 M(z)(x,c)=\bigl((x_i-s_i x_{i+1}-U_i c_i)_i,\ (\Lambda_i x_i)_i\bigr),
 \qquad s_i=1\ (i<h),\quad s_h=z.
\]
Write $P(z)=\det M(z)$.

The support recursion of \cref{lem:rooted-tree-tensor} gives a smooth map from an open set of boundary data to the product $\mathcal S$ of support Grassmannians.  A dimension-estimate shows that the excluded locus has codimension at least two, and cannot support any repeated factors in $\Disc_z D_G(z)$.

On this open set, the same recursion eliminates invertible blocks in $\mL_G(z)$, leaving $M(z)$.
Thus $D_G(z)=uP(z)$ locally, where $u$ is a unit independent of $z$.
In particular, $P$ has degree $r$ and distinct nonzero roots for general matrices $\Lambda_i,U_i$.

\emph{Variation of one row or column.}
Transposition interchanges the roles of the $\Lambda_i$ and
$U_i$, up to signs and reversal of the cycle, replacing the
supports by their annihilators. Since
$\sum_i\delta_i=\sum_i\gamma_i=\Theta(G)$, it suffices to
consider variation of a column of $U_i$.

Fix general matrices and let $\zeta_1,\ldots,\zeta_r$ be the
roots of $P$. Choose kernel vectors $(x^{(j)},c^{(j)})$ at
$\zeta_j$. By \eqref{eq:varepdim}, adjacent cycle lines
are distinct, so $c_i^{(j)}\ne0$. Choosing general bases,
we may assume that every coordinate of these vectors is
nonzero.

For each $i$, the spectral parameter $z$ can be moved to the $i$-th equation. Let $P_u$ denote the determinant obtained by replacing the $a$-th column of
$U_i$ by $u\in V$. Since
\[
 M(z)(x^{(j)},c^{(j)})
   =(\zeta_j-z)\iota_i x_{i+1}^{(j)},
\]
where $\iota_i$ denotes inclusion into the $i$th equation
block, Cramer's rule gives
\[
 P_{x_{i+1}^{(j)}}(z)
   =c_{i,a}^{(j)}\frac{P(z)}{z-\zeta_j}.
\]
These $r$ polynomials, together with $P$ itself, form a
basis of $\CC[z]_{\le r}$. Thus $u\mapsto P_u$ is surjective.  The same surjectivity $\lambda \to P_\lambda$ holds when replcing one row of $\Lambda_i$ by $\lambda \in V^*$.

\emph{Squarefreeness and descent.}
Any repeated irreducible factor of $\Disc_z P$ would depend on some row or column, and remain a repeated nonconstant factor after fixing all other entries generally.  Since the discriminant of a degree-$r$ polynomial with independent coefficients is squarefree, this contradicting the preceding surjectivity.
Thus $\Disc_z P$ is squarefree.

The discriminant of $D_G(z)$ and $P(z)$ differ by a multiplicative factor of a unit.  Thus $\Disc_z D_G(z)$ is a squarefree polynomial.
\end{proof}

Let $K=\mathbb C(\operatorname{Gr}(m,n))$ be the function field of the Grassmannian, and let $L$ be the function field of the incidence variety.  The chord parameter $\zeta$ is a rational function on the incidence variety. On a general fiber, the configurations with a given chord parameter form an open subset of the projectivized kernel of the vector-relation Laplacian. Since the fiber is finite, each occurring parameter determines a unique configuration. Thus $\zeta$ takes $r$ distinct values on the geometric generic fiber, all roots of $D_G$. It follows that $L=K(\zeta)$ and that the monic normalization of $D_G$ is its minimal polynomial.

\begin{theorem}\label{cor:mainunicyclic}
Let $G$ be a connected unicyclic $\SL(m)$-graph as in \cref{thm:boundary-avoidance}, with $\Theta(G)\ge m$.
Then the intersection number of $\Pi_G$ is the lattice length $r$ of $\mP_G$, and, up to a nonzero scalar,
\[
  \mathrm{HL}_{G}=\Disc_z D_G(z).
\]
\end{theorem}

\begin{proof}
Since the Hurwitz--Lam locus is a hypersurface and by \cref{lem:unicyclic-discriminant-squarefree} the discriminant is reduced, it remains to compare their supports at the generic point of each prime divisor $H\subset\Gr(m,n)$.  Let $R$ be the local ring at such a point.

The incidence projection is finite over $R$, since a positive-dimensional fiber over $H$ would sweep out a proper closed subset of the incidence variety of full dimension. The incidence variety is a Grassmann bundle over $\Pi_G$, which is normal, so the locus lying over $\operatorname{Sing}(\Pi_G)$ has codimension at least two and misses the fiber over the generic point of $H$. Thus the finite incidence algebra $S$ over $R$ is normal, and $H$ belongs to the Hurwitz–Lam divisor exactly when $S/R$ fails to be étale.

By \cref{lem:unicyclic-discriminant-squarefree}, $v_H(\operatorname{Disc}D_G)\le 1$. Since the discriminant has degree $2r-2\ge 2$ in the coefficients, $D_G$ has nonzero reduction over $R$. Moving a nonroot of the reduction to infinity gives a monic representative $q\in R[z]$. The order $R[z]/(q)$ in the incidence function field has squarefree discriminant, hence is maximal by the discriminant–index formula~\cite[Ch.~III, \S2, Prop.~5]{SerreLocalFields}. It therefore equals $S$. Thus the incidence map is étale over the generic point of $H$ exactly when $\bar q$ has distinct geometric roots, equivalently when $\operatorname{Disc}D_G$ is a unit at $H$. 

This identifies the two reduced divisors.
\end{proof}

\subsection{Uniform cycle multiplicities}\label{ssec:uniform-unicyclic-monodromy}

When the cycle multiplicities are uniform, the vector-relation Laplacian has a particularly nice monodromy interpretation.  

Assume $p_i=p, q_i=q$ for $1\le i\le h$, and set $r=p+q$ as before.  
Then, with notation as in \cref{ssec:unicycleVRC}, we have $\dim B_i=\dim A_i=r$.
For generic boundary data, the quotient maps $F_i:B_i\longrightarrow A_i$ and $G_i:B_{i+1}\longrightarrow A_i$ are isomorphisms.  
Define 
\begin{equation}\label{eq:transfer}
    T_i:=G_i^{-1}F_i:B_i\longrightarrow B_{i+1}
\end{equation}
and define the \emph{spectral monodromy map}
\[
    T:=T_hT_{h-1}\cdots T_1 : B_1\longrightarrow B_1.
\]

\begin{proposition}\label{prop:uniform-multiplicity-characteristic}
We have 
\[
    D_G(z) = [W_{\a(r)}] \det(z{\rm Id}_{B_1} + T).
\]
Consequently, for $0 \leq j \leq r$, we have
\[
    [W_{\a(j)}] = [W_{\a(r)}] {\rm tr}\biggl(\, \bigwedge^{r-j} T\biggr).
\]
\end{proposition}
\begin{proof}
Let $x_i$ denote the vector at the black vertex $b_i$.  
Working modulo $W_i$, and making an appropriate choice of signs in \cref{thm:maindet}, the equations at the first $h-1$ white vertices become
\[
    F_i(x_i)-G_i(x_{i+1})=0, \qquad \text{or} \qquad x_{i+1}=T_ix_i.
\]
The equation at the last white vertex becomes
\[
   F_h(x_h)+z G_h(x_1)=0, \qquad \text{or} \qquad T_hx_h=-zx_1.
\]
Thus, a nonzero kernel vector exists
exactly when $Tx_1=-zx_1$.
More precisely, using $V=W_i\oplus B_{i+1}$ in the image of $\mL_G(z)$, the determinant is reduced to the determinant of the operator
\[
    (x_1,\ldots,x_h) \longmapsto (T_1x_1-x_2,\ldots,T_{h-1}x_{h-1}-x_h,T_hx_h+zx_1).
\]
Further, row reduction gives $D_G(z)$ as a scalar multiple of the monic polynomial $\det(z{\rm Id}_{B_1}+T)$. 
Comparing leading coefficients in \eqref{eq:unicyclicDG} gives the scalar $[W_{\a(r)}]$. Expanding the determinant gives the trace formula.
\end{proof}

\begin{corollary}\label{cor:uniform-eigenvalue-cover}
Where $T$ is defined and $[W_{\a(r)}]\ne0$, the roots of $D_G(z)$ are the eigenvalues of $-T$, counted with algebraic multiplicity. 
Under the hypotheses of \cref{cor:mainunicyclic}, we have,
up to a nonzero scalar,
\[
    \mathrm{HL}_G=\Disc_z D_G(z)
    =[W_{\a(r)}]^{2r-2}
    \Disc_z\det(z{\rm Id}_{B_1}+T).
\]
\end{corollary}

\begin{example}\label{ex:unicyclic-cubic}
Let $m=h=4$ and take $p_i=1$, $q_i=2$ on the cycle. 
Attach a white vertex $u_i$ to each $b_i$ by an edge of multiplicity one.
The boundary leaves at $u_i$ are $4i-3,4i-2,4i-1$, and the boundary leaf at $w_i$ is $4i$. 
All boundary edges have multiplicity one. 
Here $r=3$ and $\Theta(G)=4$.

Let $e_1,\ldots,e_4$ be the standard basis of $V$. 
At $u_i$ take the three basis vectors other than $e_i$ in increasing order, so $B_i=\ker(e_i^*)$. 
At $w_i$ take the boundary vector $e_i+e_{i+1}$ for $i=1,2,3$, and at $w_4$ take $e_4+e_1+a e_2+b e_3$. 
Each $T_i$ is projection onto $B_{i+1}$ along $W_i$. 
In the basis $(e_2,e_3,e_4)$ of $B_1$ one obtains
\[
  T = \begin{pmatrix}a&-1&0\\ b&0&-1\\ 1&0&0\end{pmatrix}, \qquad \frac{D_G(z)}{[W_{\a(3)}]}=z^3+az^2+bz+1.
\]
Thus $\tr(T)=a$, $\tr(\bigwedge^2T)=b$, and $\det T=1$.
\end{example}

\begin{remark} 
A cubic spectral polynomial appears in the work of Kaufman, Spradlin, Volovich, and Yan~\cite{KSVY26} on decorated $\SL(3)$-local systems on an annulus. 
If $M\in\SL(3)$ denotes the annular monodromy, their two mutation invariants
\[
    F_1=\Tr(M), \qquad F_2=\Tr(M^{-1})
\]
are the nontrivial coefficients of its characteristic polynomial, $p_M(z) = z^3 - F_1z^2 + F_2z - 1$.
The mutation sequence considered there realizes a Dehn twist and the associated algebraic letters are controlled by the three eigenvalues of $M$.

For $r=3$, our unicyclic web polynomial has the form
\[
    D_G(z)=[W_{\a(3)}]z^3+[W_{\a(2)}]z^2+[W_{\a(1)}]z+[W_{\a(0)}].
\]
Here $p_M(x)=\det(xI-M)$, so $\det(zI+M)=-p_M(-z)$. 
The determinant-one monodromy polynomial $p_M(x)$ has a similar cubic form, with its two endpoint coefficients normalized to $1$ and $-1$, respectively, and its interior coefficients given by $-F_1$ and $F_2$.
\end{remark}

\subsection{Multiplicity-one cycles}\label{sec:transfer-matrix}

Let $G$ be a unicyclic $\SL(m)$-graph and suppose that some $W\in\bW(G)$ has multiplicity one on every cycle edge.  
By~\Cref{prop:unicyclic-rigid}, its flow interval has lattice length two.  
In this case, $p=q=1$ and $\dim B_i = 2$ and $\dim W_i = m-2$.    

Since $r = 2$, $\mP_G$ is an interval with lattice points $\{\a(0),\a(1),\a(2)\}$.  
The endpoints correspond to the cut webs $W_{\a(0)}$ and $W_{\a(2)}$. 
The interior lattice point gives the unique $\SL(m)$-web $W_{\a(1)}=W$ supported on $G$.  
We have that $\Theta(G) = h(m-2)$.  
The condition \eqref{eq:Theta} holds when $m \ge 4$ or $h \ge 3$.  
In that case the $m$-VRC family is a $2$-fold cover.  
Combining equation \eqref{eq:unicyclicDG} and \cref{cor:mainunicyclic}, we obtain the following result.

\begin{corollary}\label{thm:multiplicity-one-cycle}
Let $W$ be an $\SL(m)$-web with a unique cycle of length $2h$ and suppose that all multiplicities on the cycle are equal to one.  
Let $G$ be the underlying $\SL(m)$-graph.  
Assume that $m\ge4$ or $h\ge3$.
Then $\mP_G$ has one interior lattice point and $\Pi_G$ has intersection number two. 
The Hurwitz--Lam form is, up to a nonzero scalar, the polynomial
\[
   \Delta_G = [W(G)]^2-4[W_{\a(0)}][W_{\a(2)}] \in \CC[\Gr(m,n)].
\]
\end{corollary}

\begin{remark}
The two cut web invariants $[W_{\a(0)}]$ and $[W_{\a(2)}]$ each factorize into $h$ factors:  $[W_{\a(0)}] = \prod_{i=1}^h P_i$ and $[W_{\a(2)}] = \prod_{i=1}^h Q_i$.  
The transfer maps $T_i:B_i \to B_{i+1}$ can be renormalized to $T'_i$ so that $\det(T'_i) = P_i Q_i$.  
With $T'=[W_{\a(2)}]T$, the renormalized spectral monodromy satisfies $\det(T') = [W_{\a(0)}][W_{\a(2)}]$ and $\tr(T') = [W(G)]$. 
We have 
\[
    D_G(z) = [W_{\a(2)}]\det(z{\rm Id}_{B_1} + T) = \frac{1}{[W_{\a(2)}]}\det([W_{\a(2)}]z{\rm Id}_{B_1} + T').
\]
\end{remark}

\begin{example}\label{ex:unicyclic-sl4-square}
Consider the plabic graph underlying the four-mass-box web on the left of~\Cref{fig:intro-four-pairs}, with the vertex labels introduced in~\cref{ex:spectral-sl4-square}.
Use the ordered boundary bases on $B_i=\sp(v_j:j\in I_i)$ and the quotient volumes $(\bar x,\bar y)\mapsto\det(v_{J_i},x,y)$ on $A_i$, where $v_{J_i}$ denotes the ordered pair of columns. 
We have
\[
    \begin{array}{llll}
    P_1=\Delta_{1234}, &Q_1=\Delta_{3456}, &P_2=\Delta_{5678}, &Q_2=\Delta_{1278}.
    \end{array}
\]
The matrices of $T_i'$ in the boundary bases are
\[
    T_1'=\begin{pmatrix}
    \Delta_{1346}&\Delta_{2346}\\
    -\Delta_{1345}&-\Delta_{2345}
    \end{pmatrix},
    \qquad
    T_2'=\begin{pmatrix}
    -\Delta_{2578}&-\Delta_{2678}\\
    \Delta_{1578}&\Delta_{1678}
    \end{pmatrix}.
\]
The two cut web invariants are $P_1P_2$ and $Q_1Q_2$.  
We thus have
\begin{align*}
    D_G(z) &=P_1P_2+\Tr(T_2'T_1')z+Q_1Q_2z^2,\\
    \Delta_G &=\Tr(T_2'T_1')^2 - 4\Delta_{1234}\Delta_{5678}\Delta_{3456}\Delta_{1278}.
\end{align*}

We compare this formula with the Hurwitz--Lam equation of Pratt and Sturmfels~\cite[Proposition~5.5]{PS}. 
The four pairs of leaves give the parallel classes $12,34,56,78$ of the rank-two positroid.
The locus of four parallel pairs is irreducible of dimension $8 = \dim\Pi_G$. 
Set
\[
    A=\Delta_{1234}\Delta_{5678},\qquad
    B=\Delta_{1256}\Delta_{3478},\qquad
    C=\Delta_{1278}\Delta_{3456}.
\]
Expanding the minors in \cref{ex:spectral-sl4-square} gives $[W(G)]=A+C-B$. 
Hence $\Delta_G=(A+C-B)^2-4AC$.
This is the determinant of the symmetric $4\times4$ matrix with zero diagonal and off-diagonal entries $\Delta_{I\cup J}$ for distinct pairs $I,J\in\{12,34,56,78\}$. 
By~\cite[Proposition~5.5]{PS} this determinant is $\mathrm{HL}_{\Pi_G}$ up to normalization.
\end{example}

\begin{example}\label{ex:unicyclic-hexagon-attached}
Consider the $\SL(3)$-graph in \Cref{fig:hexagon-attached}.
\begin{figure}
\begin{center}
\begin{tikzpicture}[large graph=4]
  \draw[diskedge] (0,0) circle (4);

  \foreach \k in {1,...,12}{
    \pgfmathtruncatemacro{\ang}{225-30*\k}
    \node[boundary,label={[graph label]\ang:$\k$}] (p\k) at (\ang:4) {};
  }
  \begin{scope}[yshift=-.2cm]
    \node[blackv,label=above:$b_1$] (b1) at (150:1.6) {};
    \node[whitev,label=below:$w_1$] (w1) at (90:1.6) {};
    \node[blackv,label=above:$b_2$] (b2) at (30:1.6) {};
    \node[whitev,label=right:$w_2$] (w2) at (-30:1.6) {};
    \node[blackv,label=above:$b_3$] (b3) at (-90:1.6) {};
    \node[whitev,label=left:$w_3$] (w3) at (-150:1.6) {};
  \end{scope}
  \draw[webedge] (b1)--(w1)--(b2)--(w2)--(b3)--(w3);
  \draw[webedge] (w3)--node[left] {$c_1$} (b1);
  \node[whitev,label=above:$u_1$] (u1) at (-2.9,.18) {};
  \node[whitev,label=above:$u_2$] (u2) at (2.9,.18) {};
  \node[whitev,label=right:$u_3$]      (u3) at (0,-2.8) {};
  \draw[webedge] (b1)--(u1) (p1)--(u1)--(p2)
               (b2)--(u2) (p7)--(u2)--(p8)
               (b3)--(u3) (p10)--(u3)--(p11);
  \node[blackv,label=below right:$b_*$] (bstar) at (0,2.16) {};
  \node[whitev] (q34) at (-1.55,2.96) {};
  \node[whitev] (q56) at (1.55,2.96) {};
  \draw[webedge] (w1)--(bstar) (q34)--(bstar)--(q56)
               (p3)--(q34)--(p4) (p5)--(q56)--(p6)
               (w2)--(p9) (w3)--(p12);
\end{tikzpicture}
\end{center} 
\caption{The hexagon of \Cref{ex:unicyclic-hexagon-attached}}\label{fig:hexagon-attached}
\end{figure}
We have $h=3$ and $\Theta(G) = 3$. 
Define $I_1=(1,2)$, $I_2=(7,8)$, and $I_3=(10,11)$.  
Write $(\xi_i,\eta_i)$ for the ordered pair of boundary vectors indexed by $I_i$, and choose generators $y_i$ of $W_i$ by
\[
    y_1=\Delta_{456}v_3-\Delta_{356}v_4,\qquad y_2=v_9,\qquad y_3=v_{12}.
\]
Indeed, $y_1$ spans the intersection of $\sp(v_3,v_4)$ and $\sp(v_5,v_6)$. 
Use the quotient volume form $\det(y_i,-,-)$ and put
\begin{align*}
    & P_i = \det(y_i,\xi_i,\eta_i), \qquad Q_i=\det(y_i,\xi_{i+1},\eta_{i+1}),\\
    & T_i'(x) = \det(y_i,x,\eta_{i+1})\xi_{i+1} +\det(y_i,\xi_{i+1},x)\eta_{i+1}.
\end{align*}
Set $P=\prod_iP_i$, $Q=\prod_iQ_i$, and $R=\Tr(T_3'T_2'T_1')$. 
Choosing the chord to be $w_3b_1$, we have
\[
    D_G(z)=P+Rz+Qz^2,\qquad  \Delta_G=R^2-4PQ.
\]
For the sign of the constant term, contraction of the cut web gives $[W_{\a(0)}]=\pm P$. 
On the basis word $121323123123$ there is one consistent labeling, of sign $-1$, and $P=-1$.
This fixes the common sign of the displayed formula.
\end{example}

\medskip

Finally, we discuss the special case of the $\SL(3)$ four-cycle for which $\Theta(G) =2<3=m$.

\begin{proposition}\label[proposition]{prop:sl3-square-exception}
Let $G$ be a connected unicyclic $\SL(3)$-graph with a square cycle.
On a dense open set of boundary data the spectral monodromy has two distinct eigenlines, but exactly one of them gives a nondegenerate $m$-VRC.
Thus, $N'_G = 2$ and $N_G=1$. 
\end{proposition}

\begin{proof}
For general supports, $B_1,B_2$ are planes, $W_1,W_2$ are distinct lines transverse to both planes, and $P = W_1+W_2$ does not contain $L = B_1\cap B_2$. 
Equal cycle lines must both be $L$. 
The two transfer projections fix $L$ pointwise, giving the spectral root $z=-1$. 
At each white vertex the sum of the two cycle terms then belongs to $L\cap W_i=0$. 
Its single off-cycle contribution would have to vanish, which precludes a nondegenerate extension for general boundary data.

If the cycle lines are distinct, their span must contain both $W_1$ and $W_2$, and hence equals $P$. 
Thus, the only such tuple is $L_i=B_i\cap P$ for $i=1,2$. 
These lines are distinct since $L\not\subset P$, and each differs from both $W_j$. 
They satisfy the cycle equations with $K_i=W_i$. 
The two tuples give exactly two eigenlines of the monodromy, since the transfer projections are isomorphisms. 
For the distinct-line tuple the stabilizer argument following \eqref{eq:cycle-root-admissibility} gives admissibility for general attachment data with these supports and a unique nondegenerate lift. 
Finally, \cref{prop:naive-intersection} gives $N'_G=2$.
\end{proof}

\section{Clasped webs and VRCs}\label{sec:clasped}

In this section, we extend our results on web invariants and VRCs to clasped $\SL(m)$-webs.
Several of the results follow from their unclasped counterparts by identifying boundary vectors.
We only discuss the modifications needed in the clasped case.

A \emph{clasped web} is an $\SL(m)$-web $W$ where boundary vertices are allowed to have degree greater than one.  
We still require boundary edge multiplicities to be equal to one.  
We denote by $\tW$ the unclasping of $W$, obtained by making new boundary vertices so that all boundary vertices have degree 1. 
The web invariant $[W]$ of a clasped web is obtained from that of the unclasping $[\tW]$ by identifying clasped indices in the Pl\"ucker expression.

\begin{figure}[htbp]
\centering
\adjustbox{scale=0.76}{%
\begin{tikzpicture}[large graph=2.35]
\foreach \panel/\offset in {a/0,b/6.9}{
  \begin{scope}[xshift=\offset cm]
    \draw[diskedge] (0,0) circle (2.35);
    \coordinate (UL) at (-0.63,1.22);
    \coordinate (UR) at ( 0.63,1.22);
    \coordinate (ML) at (-0.63,0.02);
    \coordinate (MR) at ( 0.63,0.02);
    \coordinate (LL) at (-1.08,-0.79);
    \coordinate (LR) at ( 1.08,-0.79);
    \coordinate (C)  at ( 0.00,-0.98);
    \draw[webedge] (UL)--(ML)--(LL) (UR)--(MR)--(LR) (ML)--(C)--(MR);
    \ifdim\offset pt=0pt\relax
      \def\leaves{1/108/UL,2/72/UR,3/42/UR,4/-4/LR,5/-42/LR,
                   6/-90/C,7/-138/LL,8/-176/LL,9/138/UL}
    \else
      \def\leaves{1/90/UL,2/42/UR,3/-4/LR,4/-42/LR,
                   5/-90/C,6/-138/LL,7/-176/LL,8/138/UL}
      \draw[webedge] (90:2.35)--(UR);
    \fi
    \foreach \i/\angle/\neighbor in \leaves {
      \draw[webedge] (\angle:2.35)--(\neighbor);
      \node[boundary] at (\angle:2.35) {};
      \node[graph label] at (\angle:2.68) {$\i$};
    }
    \foreach \v in {ML,MR}{\node[blackv] at (\v) {};}
    \foreach \v in {UL,UR,LL,LR,C}{\node[whitev] at (\v) {};}
    \node at (0,-3.04) {(\panel)};
  \end{scope}
}
\begin{scope}[shift={(13.8,0)}]
\begin{scope}[rotate=-68]
\draw[diskedge] (0,0) circle (2.35);
\foreach \i/\a in {
  1/158,2/112,3/68,4/22,
  5/-22,6/-68,7/-112,8/-158
}{
  \coordinate (R\i) at (\a:2.35);
  \node[graph label]
    at (\a:2.68) {$\i$};
}
\coordinate (RBL) at (-1.25, 0.55);
\coordinate (RBU) at ( 0.46, 0.56);
\coordinate (RBB) at (-0.04,-0.79);
\coordinate (RWUL) at (-0.54, 1.12);
\coordinate (RWUR) at ( 1.13, 1.10);
\coordinate (RWLL) at (-1.12,-0.43);
\coordinate (RWLR) at ( 0.94,-0.39);
\coordinate (RWB)  at ( 0.00,-1.65);
\draw[webedge]
  (R1)--(RBL)
  (R2)--(RWUL)
  (R3)--(RWUR)
  (R4)--(RWUR)
  (R5)--(RWLR)
  (R6)--(RWB)
  (R7)--(RWB)
  (R8)--(RWLL);
\draw[webedge]
  (RBL)--(RWUL)
  (RBL)--(RWLL)
  (RBU)--(RWUL)
  (RBU)--(RWUR)
  (RBU)--(RWLR)
  (RBB)--(RWLL)
  (RBB)--(RWLR)
  (RBB)--(RWB);
\node[open boundary] at (R1) {};
\foreach \i in {2,...,8}{
  \node[boundary] at (R\i) {};
}
\foreach \v in {RBL,RBU,RBB}{
  \node[blackv] at (\v) {};
}
\foreach \v in {RWUL,RWUR,RWLL,RWLR,RWB}{
  \node[whitev] at (\v) {};
}
\end{scope}
\node at (0,-3.04) {(c)};
\end{scope}
\end{tikzpicture}
}
\caption{(a) The nine-leaf $\SL(3)$-tree.
(b) The clasped web obtained by identifying $1$ and $2$.
(c) The plabic graph representing the corresponding positroid, obtained by
pushing the clasped vertex into the interior.}
\label{fig:cubic-clasping}
\end{figure}
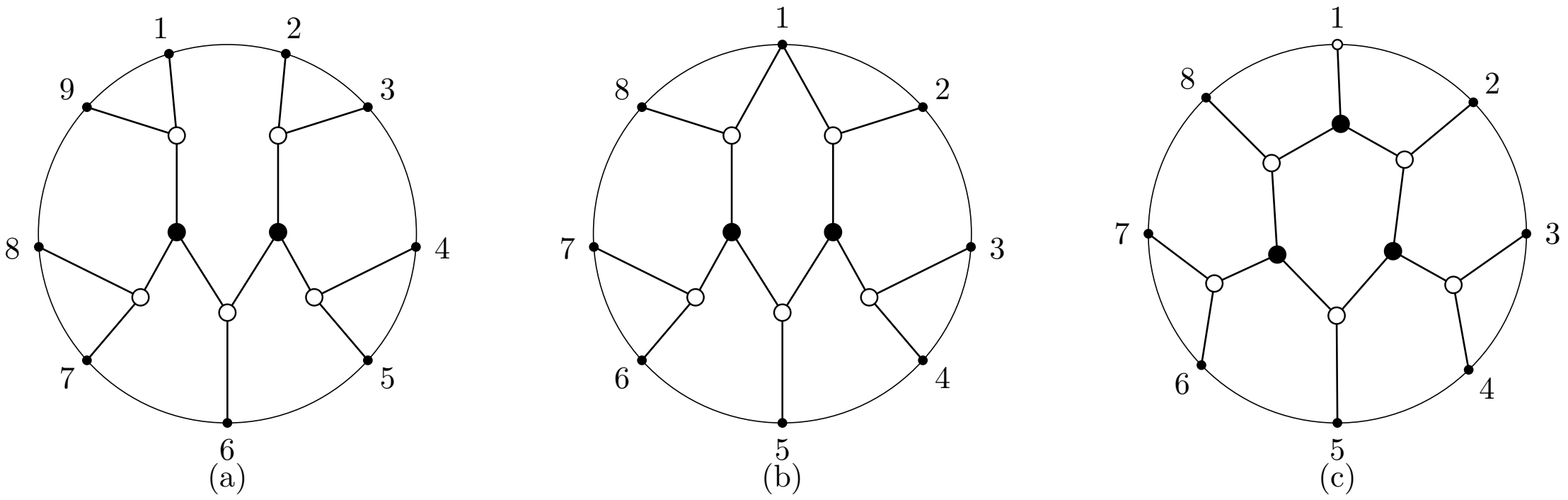

\begin{example}
Consider the $\SL(3)$-tree $\tW$ in~\Cref{fig:cubic-clasping}(a) and the clasped web $W$ in~\Cref{fig:cubic-clasping}(b) obtained by identifying the first two vertices.
The web invariant of the clasped web is obtained from that of $\tW$ by identifying the indices $1,2$ in the Pl\"ucker coordinates.
It is equal to one of the degree three cluster variable in $\Gr(3,8)$:
\begin{equation}\label{eq:cubic}
    [W] = \Delta_{134}\Delta_{258}\Delta_{167}-\Delta_{134}\Delta_{678}\Delta_{125}-\Delta_{158}\Delta_{234}\Delta_{167},
\end{equation}
\end{example}

\medskip
Erasing the edge multiplicities of a clasped web we obtain \emph{clasped $\SL(m)$-graphs}.  
Vector-relation configurations work for clasped $\SL(m)$-graphs by assigning one boundary vector to each clasped vertex and keeping one scalar coefficient for each incident edge.

Plabic graphs are usually required to have boundary vertices of degree one.  
Given a clasped $\SL(m)$-graph $G$, we let $G^+$ denote the plabic graph obtained by pushing all clasped boundary vertices $b$ into the interior, creating a new boundary vertex $w$ for each such boundary vertex $b$, and adding a new boundary edge $(b,w)$. 
See~\Cref{fig:cubic-clasping}(b) and (c) for an example showing this procedure.
Define $f_G:=f_{G^+}$ to be the bounded affine permutation associated to $G^+$, assuming that $G^+$ is reduced. 

Let $\widetilde G$ be the unclasping of $G$.
Assume that $\widetilde G$ is connected.
Clasping identifies boundary vertices and preserves the individual edges.
The flow equations of \cref{sec:flow} are therefore the same on both graphs.
Under the natural identification of edge coordinates, $\mP_G=\mP_{\widetilde G}$, with the same integer lattice.
We define $\mL_G(\z)$ from $\mL_{\widetilde G}(\z)$ by identifying the boundary vectors according to the clasping, while retaining a separate coefficient for each boundary edge.
We set $\beta=\beta(\widetilde G)$ for its Betti number.

\begin{proposition}\label{prop:kernelLclasped}
    Let $G$ be a clasped $\SL(m)$-graph.  
    There is a canonical bijection between gauge equivalence classes of $m$-VRCs on $G$ with the prescribed boundary vectors and all edge coefficients nonzero, and pairs $(\z,\ell)$ where $\z\in(\CC^*)^\beta$ and $\ell$ is a line in $\ker\mL_G(\z)$ whose nonzero vectors satisfy $\alpha_i\ne0$ for all $i$.
\end{proposition}

\begin{proof}
The proof is the same as that of \cref{prop:kernelL}, with the boundary vectors identified according to the clasping.
\end{proof}

\begin{theorem}\label{thm:maindetclasped}
    Let $G$ be a clasped $\SL(m)$-graph whose unclasping $\widetilde G$ is connected.
    There is a choice of edge signs $\sigma_e$ and an overall sign $\varepsilon\in\{1,-1\}$ such that
    \[
        \varepsilon\det\mL_G(\z) =: D_G(\z) =\sum_{\a\in\mP_{\widetilde G}(\ZZ)}[W_\a]\z^\a,
    \]
    where $\z^\a:=\prod_{i=1}^{\beta}z_i^{a_{c_i}}$.
\end{theorem}

\begin{proof}
The result follows from \cref{thm:maindet} by identifying the boundary vectors according to the clasping, since both the determinant and the web invariants specialize under this identification.
\end{proof}

Whenever the unclasped web is a tree, the Chow-Lam locus of the positroid variety corresponding to clasped web is contained in the vanishing of the corresponding clasped web invariant.
\begin{theorem}\label{thm:maintreeclasped}
Let $\Gamma$ be a clasped $\SL(m)$-graph with $N$ boundary vertices, where $m\geq3$, and suppose its unclasping $\tGamma$ is a tree with $n=dm$ leaves.
Assume that $\Gamma^+$ is reduced, and let $W(\Gamma)$ be the unique web supported on $\Gamma$.
Then $\Gamma^+$ has type $(d,N)$ and dimension $\dim\Pi_{\Gamma^+}=dm-1$.
The Chow--Lam locus satisfies
\[
    \mathcal{CL}(\Pi_\Gamma)\subseteq V([W(\Gamma)])\subseteq\Gr(m,N).
\]
If $\mathcal{CL}(\Pi_\Gamma)$ is a hypersurface and $[W(\Gamma)]$ is irreducible, then $I(\mathcal{CL}(\Pi_\Gamma))=([W(\Gamma)])$ and, up to a nonzero scalar, $\mathrm{CL}_{\Pi_\Gamma}=[W(\Gamma)]$.
\end{theorem}

\begin{proof}
In a perfect orientation, counting edges directed from black to white gives the number of sources as the number of interior white vertices minus the number of interior black vertices plus the number of white boundary leaves.
Each clasped vertex contributes one new interior black vertex and one new white boundary leaf in $\Gamma^+$. 
Thus $\Gamma^+$ has the same rank as $\tGamma$.
Identifying the $n$ leaves into $N$ boundary vertices creates $n-N$ independent cycles, and attaching the new pendant edges preserves this count.
After adjoining the $N$ boundary arcs, Euler's formula gives $n$ faces in the disk.
Since $\Gamma^+$ is reduced, $\dim\Pi_\Gamma=n-1=dm-1=km-1$, as required in\cref{def:prelim-chow-lam}.

The incidence argument in the proof of \cref{lem:tree-vrc-closure} applies to $\Gamma^+$.
Identifying the vectors at the new interior black vertices with the corresponding boundary vectors gives VRCs on $\Gamma$.
By \cref{thm:maindetclasped}, we have $\det\mL_\Gamma=\pm[W(\Gamma)]$.
It follows that $\mathcal{CL}(\Pi_\Gamma)\subseteq V([W(\Gamma)])$.
The remaining assertions follow from the irreducibility of $[W(\Gamma)]$ and the hypersurface assumption.
\end{proof}

\begin{corollary}\label{cor:clasped-tree-dual-canonical}
    Let $\Gamma$ be obtained by clasping consecutive leaves of an $\SL(m)$-tree $\tGamma$ with $dm$ leaves, where $m\ge3$ and either $d=2$ or $m\in\{3,4\}$.
    Then $[W(\Gamma)]$ is zero or dual canonical up to sign.
    Whenever \cref{thm:maintreeclasped} identifies $[W(\Gamma)]$ with the Chow--Lam form
    $\mathrm{CL}_{\Pi_\Gamma}$, that form is dual canonical up to scalar.
\end{corollary}

\begin{proof}
By \cref{thm:dual-canonical-sphericoid-tree}, $[W(\tGamma)]$ is dual canonical up to sign.
In the matrix realization by maximal minors, the Grassmannian dual canonical basis is a subset of the matrix dual canonical basis \cite[\S2.6, proof of Theorem~2]{Lam19}.
Number the leaves starting between clasped blocks, using cyclic symmetry \cite[Theorem~1(iv)]{Lam19}. 
Clasping then replaces the increasing column list of a Kazhdan--Lusztig immanant by a weakly increasing list with repetitions.
By \cite[eq.~(3.3)]{RS11}, the resulting immanant is zero or a matrix dual canonical basis element.
Since it is a polynomial in the maximal minors, in the nonzero case it belongs to the Grassmannian dual canonical basis in the same realization.
\end{proof}

\begin{remark}
Unlike in the unclasped case, the irreducibility of the web invariant need not be preserved under clasping.
It would be interesting to characterize the claspings for which the conclusions of \cref{thm:maintree} continue to hold.
\end{remark}

\begin{theorem}\label{thm:maincycleclasped}
Let $G$ be a clasped $\SL(m)$-graph whose unclasping $\widetilde G$ is connected and unicyclic. 
Let $\operatorname{cl}$ denote the identification of boundary indices, and set $D_G(z)=\operatorname{cl}(D_{\widetilde G}(z))$. 
Then
\[
    D_G(z)=\sum_{j=0}^r [W_j]z^j,
\]
where $W_j$ is obtained by clasping the diagram $W_{\a(j)}$ of $\widetilde G$.
If $[W_r]\ne0$, then $D_G$ still has degree $r$ and
\[
    \Disc_z D_G(z)=\operatorname{cl}\bigl(\Disc_z D_{\widetilde G}(z)\bigr).
\]
Suppose that $G^+$ is reduced and that $\Disc_z D_G(z)$ is nonzero and squarefree. 
Then $\Pi_G$ has intersection number $r$ and, up to a nonzero scalar, its Hurwitz-Lam form is
\[
    \mathrm{HL}_G=\Disc_z D_G(z)
    =\operatorname{cl}\bigl(\mathrm{HL}_{\widetilde G}\bigr).
\]
\end{theorem}

\begin{proof}
The first identity follows from \cref{thm:maindetclasped}.
Since the discriminant of a polynomial of fixed degree is a polynomial in its coefficients, it commutes with specialization whenever the degree is preserved.
\end{proof}

We illustrate Theorem~\ref{thm:maintreeclasped} with a clasped $\SL(3)$-graph whose unclasping is a tree.

\begin{example}
Let $G$ be the clasped web in \cref{fig:cubic-clasping}(b) and let $X=\rowspan(Z)\in\Gr(3,8)^\circ$, where $Z=(v_1\ \cdots\ v_8)$.
As in \cref{ex:vrc-tree-gr39}, the four outer white vertices determine the lines of the two interior black vectors:
\[
    \sp(v_1,v_8)\cap\sp(v_6,v_7)=\sp(x),\qquad \sp(v_1,v_2)\cap\sp(v_3,v_4)=\sp(y).
\]
The clasp accounts for the shared vector $v_1$. 
Taking $x=\Delta_{167}v_8-\Delta_{678}v_1$ and $y=\Delta_{134}v_2-\Delta_{234}v_1$, the relation at the middle white vertex requires $\det(x,y,v_5)=0$. 
Expanding gives
\[
    \det(x,y,v_5) =\Delta_{134}(\Delta_{167}\Delta_{258}-\Delta_{678}\Delta_{125})-\Delta_{158}\Delta_{234}\Delta_{167}.
\]
Thus the VRC condition gives the web invariant in \eqref{eq:cubic},
which is Scott's cubic cluster variable $A$ \cite[Theorem~8]{Scott06}.

On $\Gr(3,8)^\circ$ the vectors $x,y,v_5$ are pairwise nonproportional.
Thus, when the determinant vanishes, we can rescale $x,y$ and write all five
white vertex relations with $a_1,\ldots,a_9\in\CC^*$ as
\begin{equation}\label{eq:vrc}
\begin{aligned}
  -x &= a_1v_1+a_8v_8=a_6v_6+a_7v_7,\\
  -y &= a_9v_1+a_2v_2=a_3v_3+a_4v_4,\qquad x+y+a_5v_5=0.
\end{aligned}
\end{equation}
Eliminating $x,y$ gives relations supported on $1678$, $1234$, and $1258$.
Each is unique up to scale, so the candidate plane in $X^\perp$ is the row span of
\begin{equation}\label{eq:R}
 R=\begin{pmatrix}
 \Delta_{678}&0&0&0&0&-\Delta_{178}&\Delta_{168}&-\Delta_{167}\\
 \Delta_{234}&-\Delta_{134}&\Delta_{124}&-\Delta_{123}&0&0&0&0\\
 \Delta_{258}&-\Delta_{158}&0&0&\Delta_{128}&0&0&-\Delta_{125}
 \end{pmatrix}.
\end{equation}
Indeed, $RZ^{\mathsf T}=0$ by the four-column relations.
The triple $128$ is a nonbasis of the positroid in \cref{fig:cubic-clasping}(c),
and $\Delta_{128}(R)=-A(X)$. Thus the cubic is precisely the condition
that this minor vanish. For general $X$ on the cubic, the VRC gives
$\rowspan(R)\in\Pi_G$.
\end{example}

\section{Kasteleyn signs for VRCs}\label{sec:signs}

In this section, we prove~\cref{thm:maindet} and explicitly determine the edge signs.

Let $\mathsf{B}=\mathsf{B}^\circ\sqcup[n]$, $|\mathsf{B}^\circ|=N$, $|\mathsf{W}|=M=N+d$ with $n = md$ and let $V=\CC^m$, with ordered basis $e_1,\ldots,e_m$.  
Fix orderings
\[
    \mathsf{B}^\circ=(b_1,\ldots,b_N),\qquad \mathsf{B} = (b_1,\ldots,b_N,1,\ldots,n), \qquad \mathsf{W}=(w_1,\ldots,w_M).
\]
Give each edge a coefficient $k_e$, and form the scalar matrix $K$ with entries $K_{wb}=k_{w,b}$.
For $I\subset[n]$, $|I|=d$, write $K_I$ for the square submatrix whose columns are the interior black vertices, followed by $I$ in increasing order.  
Using the parameters $k_e$, we define
\[
    \mL_{G,k;\mathbf v}: \bigl(\bigoplus_{b\in \mathsf{B}^\circ}V\bigr)\oplus\mathbb C^n \to \bigoplus_{w\in \mathsf{W}}V, \qquad 
    (\mL_{G,k;\mathbf v}(\x,\alpha))_w = \sum_{b\in \mathsf{B}^\circ}K_{wb}x_b +\sum_{i=1}^nK_{wi}\alpha_i v_i.
\]
With the edge weights $k$ fixed, abbreviate this operator to $\mL_G(\mathbf v)$.
The rows are ordered by white vertex, then by coordinate $(w_1,1),\ldots,(w_1,m),(w_2,1),\ldots,(w_M,m)$.
The columns are ordered by interior black vertex, then coordinate, followed by the boundary scalar columns $(b_1,1),\ldots,(b_1,m),\ldots,(b_N,m),1,\ldots,n$.
Now specialize $v_i=e_{\omega_i}$ for $\omega=(\omega_1,\ldots,\omega_n)\in[m]^n$ and put $I_c=\{i:\omega_i=c\}$.
Recall that for a balanced word $\omega$,
\[
    \sign(\omega)=(-1)^{\inv(\omega)},\qquad \inv(\omega)=\#\{i<j:\omega_i>\omega_j\}.
\]
We shall show
\begin{equation}\label{eq:mainsign}
    \det\mL_G(e_{\omega_1},\ldots,e_{\omega_n}) = (-1)^{\binom m2\binom d2}\sign(\omega) \prod_{c=1}^m\det K_{I_c}
\end{equation}
when every $|I_c|=d$. If the word is not balanced in this way, the determinant is zero.
Here are all the signs appearing in \eqref{eq:mainsign}.
\begin{enumerate}[label= \arabic*.]
    \item Group the rows by color. 
    Change their order from $(w,c)$ to $(c,w)$. 
    An inversion occurs for each pair of distinct white vertices and each oppositely ordered pair of colors. 
    Thus, the row permutation has sign $(-1)^{\binom M2\binom m2}$.

    \item  Group the interior columns by color. 
    Change their order from $(b,c)$ to $(c,b)$, leaving the boundary columns at the end. This contributes $(-1)^{\binom N2\binom m2}$.

    \item Group the boundary columns by color, retaining increasing boundary order within each group:
    \[
    1,\ldots,n \longmapsto I_1,I_2,\ldots,I_m.
    \]
    Its sign is exactly $\operatorname{sign}(\omega)$.

    \item Interleave the two kinds of columns. 
    Let $B_c$ denote the $N$ interior columns of color $c$. 
    At this stage the column order is $B_1,\ldots,B_m,I_1,\ldots,I_m$.
    Change it to $B_1,I_1,B_2,I_2,\ldots,B_m,I_m$.
    The $d$ columns of $I_c$ cross the $N(m-c)$ interior columns of later colors. 
    This contributes $(-1)^{Nd\binom m2}$.
\end{enumerate}

The resulting matrix is $\operatorname{diag}(K_{I_1},\ldots,K_{I_m})$.
Multiplying the permutation signs gives
\[
    \det\mL_G(e_\omega) = (-1)^{\binom m2\left(\binom M2+\binom N2+Nd\right)}\sign(\omega) \prod_c\det K_{I_c}.
\]
Since $M=N+d$, $\binom M2+\binom N2+Nd=2\binom N2+2Nd+\binom d2$, which proves \eqref{eq:mainsign}.
For an unbalanced word, grouping by color gives a block with $M$ rows and $N+|I_c|$ columns for each $c$. 
Some color has fewer than $d$ boundary columns, so that block cannot have full row rank. 
This proves the vanishing assertion.
By multilinearity, the corresponding formula for arbitrary boundary vectors is
\begin{equation}\label{eq:mainsign2}
    \det\mL_G(\mathbf v) = (-1)^{\binom m2\binom d2} \sum_{\omega\ \mathrm{balanced}} \sign(\omega) \left(\prod_{c=1}^m\det K_{I_c}\right) \prod_{i=1}^n(v_i)_{\omega_i}.
\end{equation}
To see exactly what remains to be signed, write $k_e=\kappa_e t_e,\kappa_e=(-1)^{s_e}$.
The $t_e$’s serve only to distinguish terms and can subsequently be specialized.
An almost-perfect matching $\mathsf M$ with boundary set $I$ matches every white vertex and every interior black vertex, and exactly the boundary vertices in $I$. 
It determines a permutation $\pi_{\mathsf M}$: row $w_r$ is matched to column $\pi_{\mathsf M}(r)$ of $K_I$. 
Its term in $\det K_I$ is
\[
    (-1)^{\operatorname{inv}(\pi_{\mathsf M})} \prod_{e\in\mathsf M}\kappa_e t_e.
\]
Consequently, a tuple of colored matchings $(\mathsf M_1,\ldots,\mathsf M_m)$ with $\partial\mathsf M_c=I_c$, has sign in the full determinant
\begin{equation}\label{eq:longsign}
    (-1)^{\binom m2\binom d2 +\operatorname{inv}(\omega) +\sum_c\operatorname{inv}(\pi_{\mathsf M_c}) +\sum_e s_ea_e},
\end{equation}
where $a_e=\#\{c:e\in\mathsf M_c\}$.
To make each matching term in each scalar minor positive,
we require $\sum_{e\in\mathsf M}s_e \equiv \inv(\pi_{\mathsf M})\pmod 2$ simultaneously for all boundary sets and all their matchings.
By~\cite[Theorem~2]{Speyer} (see also~\cite[Section~7]{AGPR24}), with the colors of the vertices interchanged, such a signing exists.

With this choice, \eqref{eq:longsign} reduces to $(-1)^{\binom m2\binom d2}\operatorname{sign}(\omega)$, independently of the colored matching tuple.
Superimposing the matchings gives a multiplicity function $\a$ satisfying
\[
    \sum_{e\ni b}a_e=m\quad(b\in \mathsf{B}^\circ),\qquad
    \sum_{e\ni w}a_e=m\quad(w\in \mathsf{W}),\qquad
    \sum_{e\ni i}a_e=1\quad(i\in[n]).
\]
Conversely, a consistent labeling of this multiplicity graph determines exactly one colored matching tuple.
Every integer flow admits such a labeling. 
Replace each edge $e$ by $a_e$ parallel copies and apply K\"onig's edge-coloring theorem to the resulting bipartite multigraph of maximum degree $m$. 
The colors on the copies give a consistent labeling. 
For its boundary word, all labelings have the same sign, so $[W_\a]$ is nonzero, including at the endpoints of a flow interval.
If $A(a,\omega)$ counts these labelings, we therefore obtain
\[
    [t^a]\det\mL_G(e_\omega) = (-1)^{\binom m2\binom d2}\sign(\omega)A(a,\omega).
\]
By \cref{def:web} and multilinearity, we obtain
\[
    (-1)^{\binom m2\binom d2}\det\mL_G(\v) = \sum_{\a\in\mP_G(\ZZ)}[W_\a](\v)\,\mathbf t^\a,
\]
where $\mathbf t^\a=\prod_{e\in E(G)}t_e^{a_e}$.
Finally, setting $t_e=1$ for every edge of the chosen spanning tree and $t_{c_i}=z_i$ for each chord $c_i$, we obtain
\[
    (-1)^{\binom m2\binom d2}\det\mL_G(\z) = \sum_{\a\in\mP_G(\ZZ)}[W_\a]\z^\a.
\]
This proves \cref{thm:maindet}.

\section{Affine Stanley symmetric functions }\label{sec:affine-stanley}
In this section, we explain the relation between our work and symmetric function theory.

For a bounded affine permutation $f$, we have an \emph{affine Stanley symmetric function} $\tF_f$, defined in~\cite{LamAff}.  The monomial expansion of $\tF_f$ is a generating function of certain \emph{cyclically decreasing factorizations of $f$}.  Recall that the cohomology ring $H^*(\Gr(k,n))$ can be identified with a quotient of the ring of symmetric functions.  The Schubert classes $\sigma_\lambda$ are represented by the Schur functions $s_\lambda$.

\begin{theorem}[\cite{KLS13}]\label{thm:KLS}
    The cohomology class $[\Pi_f]$ of a positroid variety $\Pi_f$ is represented in $H^*(\Gr(k,n))$ by the affine Stanley symmetric function $\widetilde F_f$.
\end{theorem}

Let $\Pi_f$ be a positroid variety.  We say that $\Pi_f$, or $f$, is \emph{dominant} if for a general $Z:\CC^n \to \CC^{k+m}$ we have that $\dim Z_{\Gr}(\Pi_f) = km$.  Equivalently, the rational map
\begin{equation}\label{eq:ZGr}
Z_{\Gr}|_{\Pi_{f}}:\Pi_{f}\dashrightarrow\Gr(k,k+m)
\end{equation}
is dominant.

Let $G$ be a reduced connected $\SL(m)$-graph of type $(k,n)$ and cycle rank $\beta \ge 1$.  Then $\dim(\Pi_{f_G})=km+\beta-1$.  Let $\mathcal F_Y$ denote the closure of the general fiber of \eqref{eq:ZGr} in $\Gr(k,n)$.  If $f_G$ is dominant, then $\mathcal F_Y$ has dimension $\beta - 1$.

The following result follows from the techniques of~\cite{LamAS}.  
\begin{proposition}\label{prop:higher-cycle-affine-stanley-degree}
Let $G$ be a reduced connected $\SL(m)$-graph of type $(k,n)$ and cycle rank $\beta \ge1$.  Suppose that $f_G$ is dominant.  Then the Pl\"ucker degree of the general fiber $\mathcal F_Y$ is
\begin{equation}\label{eq:higher-cycle-affine-stanley-degree}
 \deg(\mathcal F_Y)
 =\int_{\Gr(k,n)}[\Pi_{f_G}]\,\sigma_{(m^k)}\,\sigma_1^{\beta-1}
 =[s_{((n-k)^k)}]
 \bigl(\widetilde F_{f_G}\,s_{(m^k)}s_1^{\beta-1}\bigr).
\end{equation}
For $\beta=1$ this degree equals
\begin{equation}\label{eq:higher-cycle-affine-stanley-g1}
 \deg(\mathcal F_Y)
 =[s_{((n-k-m)^k)}]\widetilde F_{f_G}.
\end{equation}
\end{proposition}

\begin{proof}
For a general point $Y\in\Gr(k,k+m)$, put $L=Z^{-1}(Y)$.  The closure of
$Z_{\Gr}^{-1}(Y)$ in $\Gr(k,n)$ is $\Gr(k,L)$, whose cohomology class is the
rectangular Schubert class $\sigma_{(m^k)}$.  Hence the closure of the
general fiber is the proper intersection of $\Pi_{f_G}$ with this
sub-Grassmannian.  Since its dimension is $\beta-1$, its Pl\"ucker degree is
obtained by intersecting with $\beta-1$ general Pl\"ucker hyperplanes, giving the
first expression in \eqref{eq:higher-cycle-affine-stanley-degree}.
The second equality follows from \cref{thm:KLS}.
\end{proof}

When $\beta = 1$ and $f_G$ is dominant, we have $\dim(\Pi_f) = km$.  Then the degree in \eqref{eq:higher-cycle-affine-stanley-g1} is equal to the intersection number in \cref{def:intersectionnumber}.  

\begin{corollary}\label{cor:trueStanley}
Let $G$ be a connected $\SL(m)$-graph of type $(k,n)$ and with a single cycle of length $2h \geq 4$ and cycle multiplicities $p_i,q_i$ as in \cref{sec:unicyclic-theory}.  If \eqref{eq:Theta} holds, then $G$ is reduced, $n=km$, and $\dim\Pi_G=km$, and its intersection number is given by 
$$[s_{((n-k-m)^k)}]\widetilde F_{f_G} =\min_i p_i + \min_i q_i.$$  In particular, this coefficient is equal to two if $p_i=1=q_i$ and either $m \geq 4$ or $h \geq 3$.
\end{corollary}
\begin{proof}
Standardness gives interior degree at least three, so
\Cref{prop:unicyclic-reducedness} shows that the underlying plabic graph
is reduced.  Since $G$ is connected and unicyclic, Euler's formula gives
$n+1$ faces after adjoining the boundary arcs, hence $\dim\Pi_G=n$. By~\Cref{prop:type-dn}, we have $n=km$ and $\dim\Pi_G=km$. By \cref{thm:boundary-avoidance}, we have $N_G=N'_G=\min_i p_i+\min_i q_i$.  As recalled after \cref{def:intersectionnumber}, the
intersection number $N_G$ coincides with the degree of
$Z|_{\Pi_G}$.  \Cref{prop:higher-cycle-affine-stanley-degree} says that this degree is equal to the rectangular
affine-Stanley coefficient $[s_{((n-k-m)^k)}]\widetilde F_{f_G}$. 
\end{proof}

\begin{example}\label[example]{ex:affine-stanley-minimal-square}
We consider the exceptional case $m = 3$ and $h = 2$.  The smallest such $G$ has $k=2$, $n=6$, $m=3$, and hence $\ell:=n-k-m=1$. The corresponding plabic graph is shown in~\Cref{fig:gr36-square-web} and its bounded affine permutation is $f=(2,4,6,5,7,9)\in B(2,6)$. 
\begin{figure}[htbp]
\centering
\adjustbox{scale=0.6}{
\begin{tikzpicture}[large graph=2.25]
\draw[diskedge] (0,0) circle (2.25);
\foreach \lab/\ang in {1/120,2/60,3/0,4/-60,5/-120,6/180}{
  \node[boundary,label={[graph label]\ang:$\lab$}]
       (b\lab) at (\ang:2.25) {};
}
\node[blackv] (cN) at ( 0.00, 1.00) {};
\node[whitev] (cE) at ( 1.00, 0.00) {};
\node[blackv] (cS) at ( 0.00,-1.00) {};
\node[whitev] (cW) at (-1.00, 0.00) {};
\node[whitev] (w12) at (0, 1.45) {};
\node[whitev] (w45) at (0,-1.45) {};
\draw[webedge] (cN)--(cE);
\draw[webedge] (cE)--(cS);
\draw[webedge] (cS)--(cW);
\draw[webedge] (cW)--(cN);
\draw[webedge] (b1)--(w12)--(b2);
\draw[webedge] (w12)--(cN);
\draw[webedge] (b3)--(cE);
\draw[webedge] (b4)--(w45)--(b5);
\draw[webedge] (w45)--(cS);
\draw[webedge] (b6)--(cW);
\end{tikzpicture}
}
\caption{The $\mathrm{SL}(3)$-square cycle.}
\label{fig:gr36-square-web}
\end{figure}
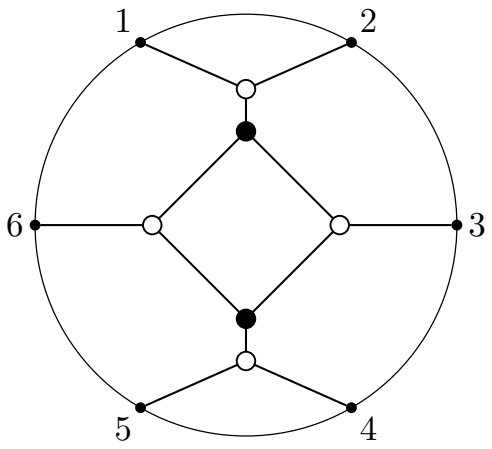

We have 
\[\widetilde F_{f} =m_{(2)}+2m_{(1,1)} =s_{(2)}+s_{(1,1)}.\]
The rectangular coefficient in \cref{prop:higher-cycle-affine-stanley-degree} is consequently $[s_{(\ell^k)}]\widetilde F_{f} =[s_{(1,1)}]\widetilde F_{f}=1$. 
Thus, the projection has degree one, in agreement with the exceptional nondegenerate VRC count. 
\end{example}

\begin{example}\label[example]{ex:sl5-hexagon-degree-three} 
Consider a unicyclic $\SL(5)$-graph whose hexagonal cycle has
alternating multiplicities $1,2,1,2,1,2$. After choosing the cyclic indexing so that $p_i=1, \, q_i=2 \, (i=1,2,3)$, one has $\alpha_i=3, \, \gamma_i=5-3=2, \, \Theta(G)=6\ge5$ in the notation of \cref{sec:unicyclic-theory}.  In this case, the intersection number is $N_G=N'_G=\min_i p_i+\min_i q_i=1+2=3$, and \cref{cor:trueStanley} gives $[s_{((n-k-5)^k)}]\widetilde F_{f_G} =3$. Thus, this non-multiplicity-one example already exhibits a generic three-sheeted positroid projection, and the same number is visible on
the affine-Stanley side.
\end{example}


\begin{thebibliography}{999999}

\bibitem[AGPR24]{AGPR24}
Niklas Affolter, Max Glick, Pavlo Pylyavskyy, and Sanjay Ramassamy.
\newblock Vector-relation configurations and plabic graphs.
\newblock \emph{Selecta Mathematica (N.S.)} \textbf{30} (2024), Paper No.~9.

\bibitem[ALS21]{ALS21}
Nima Arkani-Hamed, Thomas Lam, and Marcus Spradlin.
\newblock Non-perturbative geometries for planar $\mathcal N=4$ SYM amplitudes.
\newblock \emph{JHEP} \textbf{03} (2021), 065.

\bibitem[AT14]{AT14}
Nima Arkani-Hamed and Jaroslav Trnka. 
\newblock The amplituhedron.
\newblock \emph{JHEP} \textbf{10} (2014), 030.

\bibitem[BCG+26]{BCGMMW26}
Esther Banaian, Elise Catania, Christian Gaetz, Miranda Moore, Gregg Musiker, and Kayla Wright.
\newblock Twists, higher dimer covers, and web duality for Grassmannian cluster algebras.
\newblock \emph{Journal of Algebra} \textbf{699} (2026), 85--122.

\bibitem[CKM14]{CKM14}
Sabin Cautis, Joel Kamnitzer, and Scott Morrison.
\newblock Webs and quantum skew Howe duality.
\newblock \emph{Mathematische Annalen} \textbf{360} (2014), 351--390.

\bibitem[CDFL20]{CDFL20}
Wen Chang, Bing Duan, Chris Fraser, and Jian-Rong Li.
\newblock Quantum affine algebras and {G}rassmannians.
\newblock \emph{Mathematische Zeitschrift} \textbf{296} (2020), 1539--1583.

\bibitem[DGL]{DGL26}
James Drummond, {\"O}mer G{\"u}rdo{\u{g}}an, and Jian-Rong Li.
\newblock Tropical symmetries of cluster algebras.
\newblock Preprint, arXiv:2601.19779v4.

\bibitem[EPS+26]{EPS26}
Chaim Even-Zohar, Matteo Parisi, Melissa Sherman-Bennett, Ran Tessler, and
  Lauren~K. Williams.
\newblock Plabic tangles and cluster promotion maps.
\newblock \emph{Journal of Algebra} \textbf{695} (2026), 14--102.

\bibitem[FP16]{FP16}
Sergey Fomin and Pavlo Pylyavskyy.
\newblock Tensor diagrams and cluster algebras.
\newblock \emph{Advances in Mathematics} \textbf{300} (2016), 717--787.
\newblock Special volume honoring Andrei Zelevinsky.

\bibitem[Fra23]{Fra23}
Chris Fraser.
\newblock Webs and canonical bases in degree two.
\newblock \emph{Combinatorial Theory} \textbf{3} (2023), no.~3, Paper No.~11.

\bibitem[FLL19]{FLL19}
Chris Fraser, Thomas Lam, and Ian Le.
\newblock From dimers to webs.
\newblock \emph{Transactions of the American Mathematical Society} \textbf{371} (2019), 6087--6124.

\bibitem[Ful98]{Fulton1998}
William Fulton.
\newblock \emph{Intersection Theory}, second edition.
\newblock Ergebnisse der Mathematik und ihrer Grenzgebiete (3), vol.~2,
Springer-Verlag, Berlin, 1998.

\bibitem[GKZ94]{GKZ94}
Israel~M. Gelfand, Mikhail~M. Kapranov, and Andrei~V. Zelevinsky.
\newblock \emph{Discriminants, Resultants, and Multidimensional Determinants}.
\newblock Birkh{\"a}user, Boston, 1994.

\bibitem[GPP+25]{GPP25}
Christian Gaetz, Oliver Pechenik, Stephan Pfannerer, Jessica Striker, and
  Joshua~P. Swanson.
\newblock Web bases in degree two from hourglass plabic graphs.
\newblock \emph{International Mathematics Research Notices} \textbf{2025} (2025), no.~13, Paper No.~rnaf189.

\bibitem[Kar17]{Kar17}
Steven~N. Karp. 
\newblock Sign variation, the Grassmannian, and total positivity. 
\newblock \emph{Journal of Combinatorial Theory, Series A} \textbf{145} (2017), 308--339.

\bibitem[KKOP24]{KKOP24}
Masaki Kashiwara, Myungho Kim, Se-jin Oh, and Euiyong Park.
\newblock Monoidal categorification and quantum affine algebras II.
\newblock \emph{Inventiones Mathematicae} \textbf{236} (2024), 837--924.

\bibitem[KSVY]{KSVY26}
Dani Kaufman, Marcus Spradlin, Anastasia Volovich, and Kai Yan.
\newblock Cluster algebras, cube roots, and energy correlators in
  $\mathcal N=4$ super Yang--Mills theory.
\newblock \emph{Physical Review Letters}, accepted for publication, \href{https://doi.org/10.1103/clwl-p79q}{doi:10.1103/clwl-p79q}.

\bibitem[KO25]{KO}
Richard Kenyon and Nicholas Ovenhouse. 
\newblock Higher-rank dimer models.  
\newblock \emph{Transactions of the American Mathematical Society} \textbf{378} (2025), 7107--7136. 

\bibitem[KLS13]{KLS13}
Allen Knutson, Thomas Lam, and David~E. Speyer.
\newblock Positroid varieties: juggling and geometry.
\newblock \emph{Compositio Mathematica} \textbf{149} (2013), 1710--1752.

\bibitem[Kup96]{Kup}
Greg Kuperberg. 
\newblock Spiders for rank 2 Lie algebras.
\newblock \emph{Communications in Mathematical Physics} \textbf{180} (1996), 109--151.

\bibitem[Lam06]{LamAff}
Thomas Lam.
\newblock Affine Stanley symmetric functions.
\newblock \emph{American Journal of Mathematics} \textbf{128} (2006), 1553--1586.

\bibitem[Lam16a]{Lam16}
Thomas Lam.
\newblock Totally nonnegative {G}rassmannian and {G}rassmann polytopes.
\newblock \emph{Current Developments in Mathematics} \textbf{2014} (2016), 51--152.

\bibitem[Lam16b]{LamAS}
Thomas Lam.
\newblock Amplituhedron cells and Stanley symmetric functions.
\newblock \emph{Communications in Mathematical Physics} \textbf{343} (2016), 1025--1037.

\bibitem[Lam19]{Lam19}
Thomas Lam.
\newblock Cyclic Demazure modules and positroid varieties.
\newblock \emph{The Electronic Journal of Combinatorics} \textbf{26} (2019), no.~2, Paper No.~P2.28.

\bibitem[Lam20]{L20}
Lisa Lamberti. 
\newblock Tensor diagrams and Chebyshev polynomials.
\newblock \emph{International Mathematics Research Notices} \textbf{2020} (2020), no.~20, 7218--7278.

\bibitem[LOT]{LOT26}
Jian-Rong Li, Michael Oren Perlstein, and Ran Tessler.
\newblock Plabic promotions beyond cluster: quantum cluster structures and the dual canonical basis.
\newblock Preprint, arXiv:2610.31655.

\bibitem[Lus90]{Lus90}
George Lusztig.
\newblock Canonical bases arising from quantized enveloping algebras.
\newblock \emph{Journal of the American Mathematical Society} \textbf{3} (1990), 447--498.

\bibitem[Lus93]{Lusztig93}
George Lusztig.
\newblock \emph{Introduction to Quantum Groups}.
\newblock Progress in Mathematics, vol.~110,
Birkh{\"a}user, Boston, 1993.

\bibitem[LWW]{LWW26}
Jian-Rong Li, Chenglu Wang, and Lauren~K. Williams.
\newblock Grassmannian tree webs and cluster variables.
\newblock Preprint, arXiv:2609.38398.

\bibitem[MSSV20]{MSSV20}
Jorge Mago, Anders Schreiber, Marcus Spradlin, and Anastasia Volovich. 
\newblock Symbol alphabets from plabic graphs.
\newblock \emph{JHEP} \textbf{10} (2020), 128.

\bibitem[MS17]{MS17}
Greg Muller and David~E. Speyer.
\newblock The twist for positroid varieties.
\newblock \emph{Proceedings of the London Mathematical Society} \textbf{115} (2017), 1014--1071.

\bibitem[Paw18]{Paw18}
Brendan Pawlowski.
\newblock Cohomology classes of interval positroid varieties and a conjecture of Liu.
\newblock \emph{The Electronic Journal of Combinatorics} \textbf{25} (2018), no.~4, Paper No.~P4.4.

\bibitem[Pos]{Postnikov}
Alexander Postnikov.
\newblock Total positivity, {G}rassmannians, and networks.
\newblock Preprint, arXiv:math/0609764.

\bibitem[Pra]{PrattConormal}
E. Pratt, \emph{Conormal Rank of Subvarieties of Grassmannians}. Preprint, {arXiv:2609.24694}.

\bibitem[PS25]{PS}
Elizabeth Pratt and Bernd Sturmfels. 
\newblock The Chow--Lam form. 
\newblock \emph{Journal of Symbolic Computation} \textbf{131} (2025), Paper No.~102450.

\bibitem[Qin17]{Qin17}
Fan Qin.
\newblock Triangular bases in quantum cluster algebras and monoidal categorification conjectures.
\newblock \emph{Duke Mathematical Journal} \textbf{166} (2017), 2337--2442.

\bibitem[RSV21]{RSV21}
Lecheng Ren, Marcus Spradlin, and Anastasia Volovich.
\newblock Symbol alphabets from tensor diagrams.
\newblock \emph{JHEP} \textbf{12} (2021), 079.

\bibitem[RS11]{RS11}
Brendon Rhoades and Mark Skandera.
\newblock Bitableaux and zero sets of dual canonical basis elements.
\newblock \emph{Annals of Combinatorics} \textbf{15} (2011), 499--528.

\bibitem[Sco06]{Scott06}
Joshua~S. Scott.
\newblock Grassmannians and cluster algebras.
\newblock \emph{Proceedings of the London Mathematical Society} \textbf{92} (2006), 345--380.

\bibitem[Ser79]{SerreLocalFields}
J.-P. Serre, \emph{Local Fields},
translated by M. J. Greenberg,
Graduate Texts in Mathematics, vol.~67,
Springer-Verlag, New York, 1979.

\bibitem[Sot96]{Sot96}
Frank Sottile.
\newblock Pieri's formula for flag manifolds and {Schubert} polynomials.
\newblock \emph{Annales de l'Institut Fourier} \textbf{46} (1996), 89--110.

\bibitem[Spe16]{Speyer}
David~E. Speyer. 
\newblock Variations on a theme of Kasteleyn, with application to the totally nonnegative Grassmannian. 
\newblock \emph{The Electronic Journal of Combinatorics} \textbf{23} (2016), no.~2, Paper No.~P2.24.

\bibitem[Stu88]{S88}
Bernd Sturmfels. 
\newblock Neighborly polytopes and oriented matroids.
\newblock \emph{European Journal of Combinatorics} \textbf{9} (1988), 537--546.

\bibitem[TZ]{TZ}
Ran Tessler and Francesca Zaffalon.
\newblock Incidence geometry of the totally non-negative Grassmannian.
\newblock In preparation.
\end{thebibliography}
\end{document}